\documentclass[a4paper,12pt]{amsart}
\usepackage[utf8]{inputenc}
\usepackage[T1]{fontenc}
\usepackage{amsmath, amssymb, booktabs, float}
\usepackage[all,color]{xy}
\usepackage{hyperref}
	\hypersetup{colorlinks=true,linkcolor=blue}
\usepackage{manfnt}  				%-->  Contains Knuth symbols
	\newcommand*{\virage}{{\dbend \\ \indent\hskip1cm}}
	\numberwithin{equation}{section}
\makeindex
\theoremstyle{plain}%{plain,definition,remark}
	
	\newtheorem{conjecture}[equation]{Conjecture}
	
	\newtheorem{definition}[equation]{Definition}
	
	\newtheorem{expectation}[equation]{Expectation}
	\newtheorem{fact}[equation]{Fact}
	
	\newtheorem{lemma}[equation]{Lemma}
	
	\newtheorem{proposition}[equation]{Proposition}
	\newtheorem{question}[equation]{Question}
	\newtheorem{theorem}[equation]{Theorem}
\theoremstyle{remark}

  	\newtheorem{remark}[equation]{Remark}
  	
  	\newtheorem{notation}[equation]{Notation}
\newcommand\ra{\rightarrow}
 
\newcommand\iso{{\,\overset{\sim}{\longrightarrow}\,}\,}
\newcommand\lexp[2]{\kern\scriptspace\vphantom{#2}^{#1}\kern-\scriptspace#2}
\newcommand\inv{^{-1}}

\newcommand\scal[2]{{\langle{#1},{#2}\rangle}}
\newcommand\genby[1]{{\mathopen\langle#1\mathclose\rangle}}
\newcommand\normal{\vartriangleleft}
\newcommand\bul{$\bullet\,$}
\newcommand\indu[2]{{\uparrow^{#1}_{#2}}}
\newcommand\rest[2]{{\downarrow^{#1}_{#2}}}
\newcommand\Br{{\operatorname{Br}}}
\newcommand\OCF{{\operatorname{CF}}}
\newcommand\Cl{{\operatorname{Cl}}}
\newcommand\OF{{\operatorname{F}}}
\newcommand\Fix{{\operatorname{Fix}}}
\newcommand\Gal{{\operatorname{Gal}}}

\newcommand\Hom{{\operatorname{Hom}}}
\newcommand\Id{{\operatorname{Id}}}
\newcommand\Ind{{\operatorname{Ind}}}
\newcommand\Irr{{\operatorname{Irr}}}
\newcommand\pr{{\operatorname{pr}}}
\newcommand\PSL{{\operatorname{PSL}}}
\newcommand\Res{{\operatorname{Res}}}
\newcommand\SL{{\operatorname{SL}}}
\newcommand\Sec{{\operatorname{Sec}}}
\newcommand\Syl{{\operatorname{Syl}}}
\newcommand\Sz{{\operatorname{Sz}}}
\newcommand\St{{\operatorname{St}}}
\newcommand\tp{{\operatorname{tp}}}
\newcommand\Tr{{\operatorname{Tr}}}
\newcommand\BC{{ \mathbb C}}
\newcommand\BF{{ \mathbb F}}
\newcommand\BQ{{ \mathbb Q}}
\newcommand\BZ{{ \mathbb Z}}
\newcommand\fA{{\mathfrak A}}
\newcommand\fp{{\mathfrak p}}
\newcommand\fS{{\mathfrak S}}
\newcommand\CCD{{ \mathcal D}}
\newcommand\CO{{ \mathcal O}}
\newcommand\CS{{ \mathcal S}}
  \newcommand\al{{\alpha}}
  \newcommand\be{\beta}
  \newcommand\de{\delta}
  \newcommand\De{\Delta}
  \newcommand\e{\varepsilon}
  \newcommand\ep{\varepsilon}  %% Ne pas utiliser a cause de \ep#1#2

  \newcommand\ga{{\gamma}}
  
  \newcommand\io{\iota}  %% Attention : \i est deja defini
  \newcommand\la{{\lambda}}
  
  \newcommand\p{\phi}
  
  \newcommand\vp{\varphi}
  
  \newcommand\om{\omega}
  
  \newcommand\rh{\rho}
  
  \newcommand\si{\sigma}

  \renewcommand\th{\theta}

  \newcommand\ze{\zeta}
\title{Beyond perfect isometries}
\author{Michel Brou\'e}
\address{IMJ-PRG, Universit\'e Paris Cit\'e, Paris, France}
\email{michel.broue@imj-prg.fr}
\urladdr{https://webusers.imj-prg.fr/$\sim$michel.broue/}
\date{\today} 
\makeindex
\begin{document} 
%\begin{abstract}
%\end{abstract}
\maketitle
\setcounter{tocdepth}{2} %%For the precision of tableofcontents
\tableofcontents
%  MAIN MATTER

\section{Introduction and purposes}

	Let $G$ be a finite group, let  $P \in \Syl_p(G)$ be abelian and put $H := N_G(P)$. The abelian
	defect group conjecture predicts a derived equivalence between the principal $p$-blocks of $G$ and
	$H$ (see \cite{Broue90}) :
	there should exist a bounded complex of bimodules
	providing such a derived equivalence. We ask for a complex inducing such an
	equivalence to be defined over $\BQ_p$, or integrally over $\BZ_p$.	
	The resulting correspondences on character tables give a
	necessary test for descent.
	
	For example at $p=2$, through such a correspondence, two characters of 
	$\fA_5$ with values in $\BQ(\sqrt{5})$ 
	correspond to two characters of $\fA_4$ with values in $\BQ(\sqrt{-3})$, 
	and precisely we have
	$$
		\BQ_2(\sqrt{5}) = \BQ_2(\sqrt{-3})
		\,.
	$$
	For $p=3$, let $N=N_{\fA_6}(P)$ for $P\in\Syl_3(\fA_6)$.
	The two degree-eight characters of $\fA_6$ correspond to the
	two faithful linear characters of $N/P$, with the signs of
	Theorem \ref{theo:A5&A6}. Their complex character fields
	are $\BQ(\sqrt5)$ and $\BQ(i)$. Over $\BQ_3$ they give the same
	quadratic extension :
	$$
		\BQ_3(\sqrt{5}) = \BQ_3(\sqrt{-1})
		\,.
	$$
	
	This observation led us to examine cases with nonabelian
	Sylow subgroups. The principal blocks of $\Sz(2^{2m+1})$,
	$m\geq1$, and its Sylow $2$-normalizer are not derived equivalent
	over a splitting complete discrete valuation ring of residue
	characteristic $2$, since their centers over that ring are not
	isomorphic
	(\cite[Theorem~4.1]{Cliff00}, \cite[\S4.2]{Schwabrow16}).
	There we see that there are nice correspondences which are not perfect,
	between the principal $2$-blocks of $\Sz(q)$ 
	and of a normalizer of a Sylow $2$-subgroup, but which are indeed in particular
	\emph{$2$-rational signed isometries} in the sense of Definition \ref{def:rational-iso}.
	Moreover, these isometries have strong and nice properties ``resembling'' perfect isometries
	(see Section 5).
\smallskip

	This work has nontrivial intersections with the work of many people.
	
	First of all, the two small groups with abelian Sylow subgroups that we present here 
	are related to Bonnafé's cross-characteristic work on $\SL_2(\BF_q)$ \cite{Bonnafe26},
	and to Okuyama's defining characteristic work on $\SL_2(\BF_9)$ \cite{Okuyama00},
	since (see for example \cite[p.52]{Wilson09})
	$$
		\fA_5 \simeq \PSL_2(\BF_5)\,\text{ and }\,\fA_6 \simeq \PSL_2(\BF_9)\,.
	$$
	The explicit locally equivariant
	maps and their normalization are verified in Theorem \ref{theo:A5&A6}.
	
	One of our aims is to prove the rationality of our correspondences over $\BQ_p$ and this question
	is closely related to the McKay--Navarro conjecture \cite{Navarro04} and all the subsequent 
	work it has inspired.
	
	We focus on characters of groups with a nonabelian Sylow $p$-subgroup.
	This includes groups with nonabelian T.I. Sylow $p$-subgroups
	 (\cite{BlauMich90} and \cite{Moreto26}).
	
	Nevertheless, our main source of inspiration has been \cite{Narasaki09} and \cite{Uno10}
	where is formulated a definition
	which differs from the notion of perfect isometry. 
	We modify that definition a bit, to obtain nice character correspondences
	in many cases --- thanks to the ability of ChatGPT to compute with characters.
	This leads to Question \ref{ques:ques},
	for which neither I nor ChatGPT-Sol 6 were able to find a counterexample.
	
	As noted in  \cite{Narasaki09}, a first obvious problem with that definition is that, contrary to perfect isometries
	\cite{Broue90}, we do not have a categorical
 	interpretation of this notion of $Q$-special signed isometry.
	The examples motivate Question \ref{ques:ques}.
%\begin{question}
%	Let $p$ be a prime number, let $G$ be a finite group, let $H$ be a subgroup of $G$ which controls
%	$p$-fusion in $G$, and let $B_pG$ and $B_pH$ the corresponding principal $p$-blocks.
%	We consider characters with values in $\BQ_p(\!\!\sqrt[|G|]{1})$. 
%	
%	A signed isometry $I : \ze \mapsto \ep_\ze\chi_\ze$ (where $\ep_\ze = \pm 1$) 
%	between principal $p$-blocks
%	$B_pH$ and $B_pG$  is called $p$-rational special if
%	\begin{enumerate}
%		\item
%			$\forall \ze \in \Irr B_p H\,,\,\ep_\ze\chi_\ze(1)/\ze(1) \equiv 1 \bmod p$,	
%		\item
%			$I$ commutes with the action of $\Gal(\BQ_p(\!\!\sqrt[|G|]{1})/\BQ_p)$.
%		\end{enumerate}
%
%	Is there always a $p$-rational special isometry from $B_pH$ to $B_pG$ ?
%\end{question}
		
\section{Recollections on some correspondences of characters}

\subsection{Notation}\hfill
\smallskip

	Let $p$ be a prime number. Let $G$ be a finite group.
	For $g\in G$, write $g=g_p g_{p'}=g_{p'}g_p$
	for its unique commuting decomposition into a $p$-element
	and a $p'$-element.

	We call $p$-element an element whose order is a power of $p$, and $p'$-element an element 
	of order not divisible by $p$. 
	We denote by $G_p$ (resp. $G_{p'}$) the set of all $p$-elements (resp. $p'$-elements) of $G$.	
	By definition $1$ is a $p'$-element, and since $1$ is also a $p$-element, we have
	$
		G_p \cap G_{p'} = \{1\}
		\,.
	$
	
	For $x\in G_p$, 
	we call \emph{$p$-section of $x$ in $G$} and denote by $p$-$\Sec^x(G)$ the set of elements of $G$
	conjugate to an element $xx'$ where $x' \in C_G(x)_{p'}$ ; the $p$-section of $1$ is 
	$p$-$\Sec^1(G) = G_{p'}$.

	Choose $K$ a sufficiently large extension of $\BQ_p$ (a splitting field) for
	the groups under consideration, denote by $\CO$ its ring of integers, $\fp$ the maximal ideal
	of $\CO$ and $k := \CO/\fp$.
	Modules whose characters are used are finitely generated $\CO$-free lattices
	or finite-dimensional $K$-vector spaces. 
	
	Identify a function on $G$ with its $K$-linear extension to $KG$.
	We denote by $b$ a central idempotent of $\CO G$.
	For $B=\CO Gb$, put
	$$
	\begin{aligned}
		&F(B,K) :=\{f\in\Hom_K(KG,K)\,:\, f(KG(1-b))=0\} \\
		&\,\,\text{ and }\,\,
		\OCF(B,K) :=\OCF(G,K)\cap F(B,K) \,.
	\end{aligned}
	$$	
	For $R= K$ or $\CO$, we denote by
\begin{itemize}
	\item
		$\OF(G,R)$ the $R$-module of all functions from $G$ to $R$, 
	\item
		$\OCF(G,R)$ the $R$–module of all class functions from $G$ into $R$. 
\end{itemize}
	
	We use the scalar product defined on $\OCF(G,K)$ by
	$$
  		\langle f_1,f_2\rangle_G
  		:=\frac{1}{|G|}\sum_{g\in G} f_1(g)f_2(g^{-1})\,.
	$$

	Let $B$ be a $p$-block of $G$,
	that is, $B = \CO G b$ where $b$ is a primitive central idempotent of $\CO G$.
	For $f \in \OCF(G,K)$ (identified with its $K$-linear extension) we set 
	$(bf)(u) := f(bu)$ for $u\in KG$.
		
	Notice that  $\OCF(B,K)$ is the subspace of $\OCF(G,K)$
	consisting of functions which are linear combinations of characters of $KB$, and we set
	$\OCF(B,\CO) := \OCF(G,\CO) \cap \OCF(B,K)$. 
	
	We denote by $\OCF_{p'}(G,R)$ the submodule of $\OCF(G,R)$ consisting of all class functions
	on $G$ which vanish outside the set $G_{p'}$. We set
	$\OCF_{p'}(B,R) := \OCF_{p'}(G,R) \cap \OCF(B,R)$.
	
	More generally, given $x \in G_p$, we denote by $\OCF^x_{p'}(G,R)$ the submodule 
	of $\OCF(G,R)$ consisting 
	of all class functions on $G$ which vanish outside the $p$-section $p$-$\Sec^x(G)$. Thus 
	$\OCF^1_{p'}(G,R) = \OCF_{p'}(G,R)$.
	For $B = \CO G b$ a block, we set $\OCF^x_{p'}(B,R) := \OCF^x_{p'}(G,R) \cap \OCF(B,R)$.
	It results from Brauer's Second Main Theorem (see for example \cite[App. 2]{Broue78}) that
	$
		\OCF^x_{p'}(B,R) = b \,\OCF^x_{p'}(G,R)
		\,.
	$

	We denote by $\OCF^\pr_{p'}(G,\CO)$ the dual submodule of $\OCF_{p'}(G,\CO)$ in $\OCF_{p'}(G,K)$,
	consisting of all elements of $\OCF_{p'}(G,K)$ whose scalar product with the elements of
	$\OCF_{p'}(G,\CO)$ belongs to $\CO$.

	Let us denote by $\Cl_{p'}(G)$ the set of conjugacy classes of $p'$-elements of $G$, and
	for $C$ a conjugacy class of $G$ let us denote by $\ga_C\,$ its characteristic function.
	It is immediate that
	$$
	\left\{
	\begin{aligned}
		&\OCF_{p'}(G,\CO) = \bigoplus_{C \in \Cl_{p'}(G)} \CO \ga_C \,,\\
		&\OCF^\pr_{p'}(G,\CO) = \!\! \bigoplus_{C \in \Cl_{p'}(G)} \CO \dfrac{|G|}{|C|} \ga_C \,.
	\end{aligned}
	\right.
	$$

\begin{remark}\label{rem:BrChar}
	The Brauer character of a $kG$–module is usually defined as a class function
	on $G_{p'}$. Extending it by $0$ outside $G_{p'}$ , we shall make here the convention that the
	Brauer characters are elements of $\OCF_{p'}(G,\CO)$ (hence elements of $\OCF_{p'}(B,\CO)$ for the
	characters of $B$–modules). 
\end{remark}

	We set 
	$\OCF^\pr_{p'}(B,\CO) := \OCF^\pr_{p'}(G,\CO) \cap \OCF(B,K) = b\,\OCF^\pr_{p'}(G,\CO)$. 

\begin{lemma}\label{lem:basisp'block}		
	Whenever $\vp \in \Br\Irr(G)$, we denote by $\Phi_\vp$ the character of its projective
	cover \cite[Part 3]{Serre77}.
	We have
	$$
	\left\{
	\begin{aligned}
		&\OCF_{p'}(B,\CO) = \bigoplus_{\vp \in \Br\Irr(B)} \CO \vp \,,\\
		&\OCF^\pr_{p'}(B,\CO) = \!\! \bigoplus_{\vp \in \Br\Irr(B)} \CO  \Phi_\vp \,.
	\end{aligned}
	\right.
	$$
\end{lemma}

\begin{proof}
	For a $p$-regular class $C$ and $g_C\in C$, use
	$$
		 \gamma_C=\sum_{\varphi\in\operatorname{BrIrr}(G)}
		 \frac{|C|}{|G|}\Phi_\varphi(g_C^{-1})\varphi\,.
	$$
	The coefficients in the expansion are in $\CO$ because
	projective character values are divisible by $|C_G(g_C)|_p$.
	Thus the Brauer characters form an $\CO$-basis of the first
	lattice. Brauer character orthogonality makes the projective-cover
	characters the dual basis.
	Applying $b$ to both bases gives the asserted bases for $B$.
\end{proof}
	
	We denote by $B_pG$ the principal $p$-block of $G$, the indecomposable direct factor of 
	$\CO G$ through which the augmentation factors
	with algebra epimorphisms $\CO G \ra B_p(G) \ra \CO$ such that $\CO G \ra \CO$ is the			
	augmentation map. An irreducible character $\chi$ of $G$ belongs to $B_pG$ if and
	only if, for all $g\in G$,
	$$
		\dfrac{\chi(g)}{\chi(1)} \dfrac{|G|}{|C_G(g)|} \equiv  \dfrac{|G|}{|C_G(g)|} \bmod {\fp}
		\,,
	$$
	where $\fp$ denotes the maximal ideal of $\CO$.

\subsection{Signed isometries}\hfill
\smallskip

	From now on, \emph{$H$ is a subgroup of $G$}. 
	
	We shall soon assume that $H$ controls the $p$-fusion in $G$.
	
\begin{remark}
	We may assume (like \cite{Narasaki09}) that $H$ is not necessarily
	a subgroup of $G$ (in which case we may have \textsl{a priori\ } to
	enlarge the splitting field),
	and replace the control of fusion by the hypothesis
	that there is an isomorphism between chosen Sylow
	$p$-subgroups that transports the fusion system of $H$ to
	that of $G$. 
	We chose a more ``economical'' hypothesis : in the examples we take $H\leq G$.
\end{remark}

	A \emph{signed isometry} $I$ from $B_p(H)$ to $B_p(G)$ is a pair consisting of
\begin{itemize}
	\item
		a bijection 
		$$
			\Irr B_p(H) \ra \Irr B_p(G)\,\,,\,\,\ze \mapsto \chi_\ze
			\,,
		$$
	\item 
		a map 
		$$
			\e : \Irr B_p(H) \ra \{\pm 1\}\,\,,\,\, \ze \mapsto \e_\ze
			\,.
		$$
\end{itemize}
	We set
	$$
		I(\ze) := \e_\ze \chi_\ze
		\,.
	$$

	The inverse map of $I$ is a signed isometry from $B_p(G)$ to $B_p(H)$,
	denoted by $R$ and defined by
	$$
		R(\chi_\ze) = \e_\ze \ze
		\,.
	$$
	
	A signed isometry $I$ from $B_p(H)$ to $B_p(G)$ extends linearly to an isometry
	$$
		\OCF(B_p(H),K) \ra \OCF(B_p(G),K)
		\,,
	$$
	which we may define as follows.
	
	The generalized character of $G\times H$ attached to $I$ is by definition
	$$
		\mu_I := \sum_{\ze \in \Irr B_p(H)} I(\ze)\otimes \ze^*
		%\,,
	$$
	(where $\ze^*(h) := \ze(h\inv)$).
	Then, for every $\be \in \OCF(B_p(H),K)$, we have
	$$
		I(\be)(g) = \dfrac{1}{|H|} \sum_{h\in H} \mu_I(g,h)\,\be(h)
		\,.
	$$
	The proof of the next lemma is immediate.
	Here we extend $I$ to $\OCF(H,K)$ by setting $I(f)=I(b_Hf)$, where $b_H$ is the
  	principal-block projection.

\begin{lemma}\label{lem:CharFuncClass}
	Whenever $C$ is a conjugacy class of $H$ and $\ga_C^{(H)}$ denotes
	its characteristic function, we have (for $h_C \in C$)
	$$
		I(\ga_C^{(H)})(g) 
			=  \dfrac{ \mu_I(g,h_C)}{|C_H(h_C)|}
		\,.
	$$
\end{lemma}

\begin{proposition}\label{prop:integrality}\hfill
\begin{enumerate}
	\item
		The image by $I$ of the characteristic function of a conjugacy class
		$C$ of $H$ belongs to $\OCF(B_p(G),\CO)$ if and only if, 
		$$
			\text{ for h }\in C \text{ and for all }g \in G\,,\, 
			\dfrac{1}{|C_H(h)|} \mu_I(g,h) \in \CO
			\,.
		$$
	\item
		The signed isometry $I$ sends $\OCF(B_p(H),\CO)$ into $\OCF(B_p(G),\CO)$ if
		and only if, whenever $g \in G$ and $h\in H$,
		$$
			\dfrac{1}{|C_H(h)|} \mu_I(g,h) \in \CO
			\,.
		$$
\end{enumerate}
\end{proposition}

	A  \emph{perfect isometry} from $B_p(H)$ to $B_p(G)$ is defined in
	 \cite[Def. 1.1]{Broue90}. The two integrality conditions below are explained
	by Proposition \ref{prop:integrality} applied to $I$ and $I^{-1}$

\begin{definition}\label{def:perfect}
	A \emph{perfect isometry} from $B_p(H)$ to $B_p(G)$ is a signed isometry $I$
	satisfying the following two conditions (see \cite[Def. 1.1]{Broue90}, or \cite{Sambale20}) :
\begin{enumerate}
	\item
		for all $g\in G$, $h\in H$,
		$$
			 \dfrac{\mu_I(g,h)}{|C_G(g)|}\in\CO\,\,\text{ and }\,\,
			 \,\, \dfrac{\mu_I(g,h)}{|C_H(h)|}\in\CO,
		$$
	\item
		$
			 \mu_I(g,h)=0\,\text{ if exactly one of }\,g,h\text{ is }p\text{-regular}.
		$
\end{enumerate}
\end{definition}

\begin{remark}\label{rem:Rperfect}
	By the above definition \ref{def:perfect} we see that $I$ is perfect if and only if its inverse $R := I\inv$
	is a perfect isometry from $B_pG$ to $B_pH$.
\end{remark}

	The property (2) above is called \emph{the separation property} for $I$
	(resp. for $R$). It can be formulated by
	$$
	 	\text{for }g\in G_{p'}\,\text{ and }\, h\notin H_{p'}\,,
		\text{ or for }g\notin G_{p'}\,\text{ and }\, h\in H_{p'}\,,
		\text{ we have } \mu_I(g,h) = 0
		\,.
	$$

\begin{definition}\label{def:rational-iso}
	A signed isometry $I$ from $B_p(H)$ to $B_p(G)$ is called $p$-\emph{rational}
	if it commutes with the action of $\Gal(\BQ_p(\!\!\sqrt[|G|]{1})/\BQ_p)$, that is
	$$
		\text{for all }\ze\in\Irr B_p(H)\,\text{ and }\,\si \in \Gal(\BQ_p(\!\!\sqrt[|G|]{1})/\BQ_p)\,,\,\, 
		\si(I(\ze)) = I(\si(\ze))
		\,.
	$$
\end{definition}

\section{$Q$-perfect $p$-rational signed isometries}

\subsection{Some integers}\hfill
\smallskip

{\small{
	All the results of this subsection are suggested by \cite{Narasaki09} — 
	and part of them by
	\cite[Lem. 3.3, (ii)]{Robinson87}. We prove all of them, referring essentially to
	\cite{Broue76} (see also \cite{Uno10}).
}}

\subsubsection{The exponent $p^{e(P,Q)}$}\hfill
\smallskip

	Let $P$ be a finite $p$-group, and let
	$Q\trianglelefteq P$.  Define subgroups of the integral character
	lattice $\BZ\Irr(P)$ by
	\begin{align*}
 		Z(P,Q)&:=\{\theta\in\BZ\Irr(P)\,\mid\,\theta(g)=0
                    \text{ for every }g\in P\setminus Q\},\\
 		I(P,Q)&:=\BZ\text{-span}\{\Ind_Q^P\varphi\,\mid\,\varphi\in\Irr(Q)\}.
	\end{align*}

\begin{lemma}
	We have
	$$
		|P:Q| \bigl( Z(P,Q)/I(P,Q) \bigr) = \{0\}
	$$
	and in particular $Z(P,Q)/I(P,Q)$ is a finite $p$-group. 
\end{lemma}

\begin{proof}
	An induced class function $\Ind_Q^P\varphi$ vanishes on
	$P\setminus Q$, since $Q$ is normal.  Hence
	$I(P,Q)\subseteq Z(P,Q)$.

	Let $\theta\in Z(P,Q)$.
	Let us check that
	$ |P:Q| \th = \Ind_Q^P\Res_Q^P\theta $, hence $|P:Q| \th \in I(P,Q)$.
	
	For any $g\in P$, the character induction formula gives
	$$
		 \bigl(\Ind_Q^P\Res_Q^P\theta\bigr)(g)=\frac{1}{|Q|}
  		  \sum_{\substack{x\in P\\x^{-1}gx\in Q}} \theta(x^{-1}gx)\,.
	$$
	If $g\notin Q$, the sum is empty since $Q \trianglelefteq P$ .
	If $g\in Q$, since $\theta$ is a class
  	function on $P$, every summand equals $\theta(g)$.  Consequently,
	$$
		 |P:Q| \theta = \Ind_Q^P\Res_Q^P\theta\,.
	$$
\end{proof}

\begin{definition}\label{def:ePQ}
	We denote by $p^{e(P,Q)}$ the \emph{exponent of the finite group $Z(P,Q)/I(P,Q)$}.
\end{definition}
	
	Notice that $Z(P,\{1\}) = I(P,\{1\})$, hence $e(P,\{1\}) = 0$.
\smallskip

\subsubsection{A basis for the submodule of relative traces}\hfill
\smallskip

	Let $G$ be a finite group, let $Q$ be a $p$-subgroup of $G$. Whenever $X$ is an
	$\CO G$-module, we define
	$$
		\Tr_Q^G : \Fix^Q(X) \ra \Fix^G(X)
	$$
	by the usual relative trace map
	$\Tr_Q^G(x) = \sum_{g \in G/Q} g(x)\,.$
	
	We let $G$ act on $\CO G$ \textsl{via } its (left) conjugation action of $G$,
	and act on $\OF(G,\CO)$ \textsl{via } $(g.f)(g') := f(g\inv g'g)$ for $g,g'\in G$.
	We have
	$$
		\Tr_Q^G : \Fix^Q(\CO G) \ra Z\CO G
		\,\,\text{ and }\,\,
		\Tr_Q^G : \Fix^Q(\OF(G,\CO)) \ra \OCF(G,\CO)
		\,.
	$$	
	We denote by $(\CO G)_Q^G$ and $\OF(G,\CO)_Q^G$ the corresponding
	images of $\Tr_Q^G$.
	
	We shall describe bases for $(\CO G)_Q^G$ and $\OF(G,\CO)_Q^G$.

\begin{definition}\label{def:sQg}
	For $g \in G$, choose a Sylow $p$-subgroup $S$ of $C_G(g)$.
	We define the integer $s_Q(g) \in \BZ_{\geq 0}$ by
	$$
		p^{s_Q(g)} := \min\{| S:S\cap Q^x| \,\mid\, x\in G \}
		\,\,\text{ where }\,Q^x := x\inv Qx
		\,.
	$$
\end{definition}\

	Notice that
\begin{itemize}
	\item
		$s_Q(g)$ does not depend on the choice of the Sylow $p$-subgroup $S$ of $C_G(g)$,
	\item
		$s_Q \colon G \to \BZ_{\geq 0}$ is a class function,
	\item
		$p^{s_{\{1\}}(g)} = |C_G(g)|_p = |S|$.
\end{itemize}

	We denote by $\Cl(G)$ the set of all conjugacy classes of $G$.
	Whenever $C$ is a conjugacy class of $G$, we denote by 
\begin{itemize}
	\item
		$g_C$ an element of $C$, 
	\item
		$\ga_C \in \OCF(G,\CO)$ the characteristic function of $C$, 
	\item
		$\CS C := \sum_{g\in C} g \in Z\CO G$ the sum of elements of $C$.
\end{itemize}

	The next lemma is \cite[Prop. 1]{Broue76}.

\begin{lemma}\label{lem:bases}\hfill
 \begin{itemize}
	\item
		The family $(p^{s_Q(g_C)}\CS C)_{C\in\Cl(G)}$ is a basis of $(\CO G)_Q^G$,
	\item
		The family $(p^{s_Q(g_C)}\ga_C)_{C\in\Cl(G)}$ is a basis of $\OF(G,\CO)_Q^G$.
\end{itemize}
\end{lemma}
	
\begin{proposition}\label{prop:s&relproj}
	Let $X$ be an $\CO G$-module with character $\chi_X$.  
	If $X$ is relatively $Q$-projective, then 
\begin{enumerate}
	\item
		$\chi_X \in \OCF(G,\CO)_Q^G$,
	\item
		for all $g\in G$, $\chi_X(g)$ is divisible by $p^{s_Q(g)}$.
	\item
		If the $p$-component $g_p$ of an element $g\in G$ does not belong to any
		$G$-conjugate of $Q$, then $\chi_X(g) = 0$.
\end{enumerate}
\end{proposition}

\begin{proof}
	The first two assertions are \cite[Prop. 2]{Broue76} and its Corollary.
	The third one (a consequence of one of the main results in \cite{Green59})
	is the corollary of \cite[Prop. 6]{Broue76}.
\end{proof}

	Now we state what precedes when we replace in particular $G$ by $G\times H$.

\begin{definition}\label{def:sQgh}
	Assume now that $H$ is a subgroup
	of $G$ which controls $p$-fusion,
	$P$ is a Sylow $p$-subgroup of $H$, and $Q\normal P$.
	Set $\Delta(P)=\{(x,x):x\in P\}$.

	For $(g,h)\in G\times H$, we define $s_Q(g,h)$ by
	$$
		p^{s_Q(g,h)} := 
		\min	\{
			\bigm |\!\!
				  (S\times T):(S\times T)\cap ((Q\times Q)\Delta(P))^{(x,y)}
		\bigm |\!\!
		\,\,\mid (x,y)\in G \times H
		\}
		\,,
	$$
	where $S,T$ are $p$-Sylow subgroups of $C_G(g),C_H(h)$ respectively.
\end{definition}

\begin{remark}\label{rem:QDeP}
	We have
	$$
		(Q\times Q)\Delta(P) =\{(x,y) \in P\times P \mid xQ=yQ\}\,.
	$$
\end{remark}

	Lemma \ref{lem:bases} above implies the following result.

\begin{proposition}\label{prop:sQghGH}
	Assume that $P$ is a Sylow $p$-subgroup of $H$, and $H$ is a subgroup
	of $G$ which controls $p$-fusion, and $Q\normal P$.
	If $\Cl(G)$ (resp. $\Cl(H)$) denote the set of conjugacy classes of $G$ (resp. of $H$),
	and if $g_C$ (resp. $h_D$) denotes an element of $C\in \Cl(G)$ (resp. of $D\in \Cl(H)$),
	then the family
	$$
		p^{s_Q(g_C,h_D)}\ga_{C\times D}\,\text{ is a basis of }\,
		\OF(G\times H)_{(Q\times Q)\Delta(P)}^{G\times H}
		\,.
	$$
\end{proposition}
\smallskip

\subsection{Main definition}\hfill
\smallskip

	We introduce here a definition which is strongly inspired by 
	\cite{Narasaki09} and \cite{Uno10}.

	From now on, $G$ is a finite group, $H$ a subgroup of $G$ which controls $p$-fusion, 
	$P$ is a Sylow $p$-subgroup of $H$ and $Q$ is its derived group.
	
	The two lattices
 	$Z(P,Q)$ and $I(P,Q)$ have been defined previously, as well as the
	exponent $p^{e(P,Q)}$ of the finite $p$- group $Z(P,Q)/I(P,Q)$.
	
	For $(g,h)\in G\times H$, we defined previously $s_Q(g,h)$ by
	$$
		p^{s_Q(g,h)} := 
		\min	\{
			\bigm |\!\!
			  (S\times T):(S\times T)\cap ((Q\times Q)\Delta(P))^{(x,y)}
			\bigm |\!\!
			\,\,\mid (x,y)\in G \times H
			\}
		\,.
	$$
	where $S,T$ are $p$-Sylow subgroups of $C_G(g),C_H(h)$ respectively.
		
	The two conditions in (1) are the $Q$-perfectness
	conditions of \cite[Definition~5.3]{Uno10}.
		
\begin{definition}\label{def:pRQs}
	A \emph{$Q$-special isometry} from $B_pH$ to $B_pG$  is a signed isometry 
	$$
		I : \left\{
		\begin{aligned}
			&\BZ\Irr(B_pH) \ra \BZ\Irr(B_pG) \,, \\
			&\ze \in \Irr(B_pH) \mapsto \ep_\ze\chi_\ze
		\end{aligned}
		\right. \\
	$$ 
	such that
	\begin{enumerate}
		\item
			Conditions which hold for the generalized character
			$$
				\mu_I := \sum_{\ze \in \Irr B_p(H)} \ep_\ze\chi_\ze \otimes \ze^*\,
			$$
			(where $\ze^*(h) := \ze(h\inv)$) :
			\begin{enumerate}
				\item
					if $\mu_I(g,h) \neq 0$, then $(g_p,h_p) \in_{G\times H} (Q\times Q)\De(P)$,
				\item
					if $(g_p,h_p) \in_{G\times H} (Q\times Q)\De(P)$, then
					$p^{e(P,Q)}\mu_I(g,h)/p^{s_Q(g,h)} \in \CO$,
				\end{enumerate}
		\item
			For all $\ze \in \Irr B_pH$, we have $\ep_\ze\chi_\ze(1)/ \ze(1) \equiv 1 \mod p\CO$.
	\end{enumerate}
		Moreover, 
	\begin{itemize}
		\item
			$I$ is said to be \emph{normalized} if $I({\mathbf 1}_H) = {\mathbf 1}_G$,
		\item
			$I$ is called \emph{$p$-rational} if it commutes with the action of  
			$\Gal(\BQ_p(\!\!\sqrt[|G|]{1})/\BQ_p)$.
	\end{itemize}
\end{definition}		

	We have the feeling that the above
	Definition \ref{def:pRQs} is incomplete. In particular the condition (2) (which is
	not part of \cite{Narasaki09} nor \cite{Uno10}) should
	follow from an appropriate definition.
	The signed-degree condition is absent from the \emph{definition}
	in \cite{Narasaki09}, \cite{Uno10}.
	
%\virage
%	The definition of $Q$-perfect in \cite[Definition 5.3]{Uno10} differs from
%	the definition of $Q$-perfect in \cite[Definition 20]{Narasaki09}. Indeed, the divisibility
%	condition of Narasaki-Uno is apparently more demanding, since the above condition (1)(a)
%	is completed by
%	$$
%		\text{if } (g_p,h_p) \in_{G\times H} Q\times Q\,,\,\text{ then }
%					\mu_I(g,h)/p^{s_Q(g,h)} \in \CO\,.
%	$$
%	The reason is that they are interested in the case where $P$ is extraspecial,
%	which implies $e(P,[P,P] =0$.
\smallskip

\begin{remark}\hfill
\begin{enumerate}
	\item
		Condition (2) is absent from the old definitions given by Narasaki and Uno
		\cite{Narasaki09}. The example which follows Expectation \ref{prop:NaraUno}
		below explains why (2) is a separate condition for a general $Q$.
	\item
		Following Prop. \ref{prop:sQghGH}, 
		under condition (1)(a), we may replace condition (1)(b) by
	\begin{center}
		(b') $p^{e(P,Q)}\mu_I \in F(G\times H)_{(Q\times Q)\De(P)}^{G\times H}$.
	\end{center}	
	\item
		By Prop. \ref{prop:s&relproj}(2)--(3)
		applied to $G\times H$,
		if $p^{e(P,Q)}\mu_I$ is a $\BZ$-linear combination of characters of
		$\CO(G\times H)$-modules which are all relatively
		$(Q\times Q)\De(P)$-projective, then conditions (1) of Definition \ref{def:pRQs}
		are all satisfied.
		
		This motivates the tensor-product result in Appendix~C.2.
\end{enumerate}
\end{remark}

	Assuming $Q = \{1\}$ simplifies Definition \ref{def:pRQs}. Indeed, we use the next
	lemma (see \cite[p.~68, remark following Definition~5.2]{Uno10}).
	
\begin{lemma}\label{lem:ifQ=1}\hfill
\begin{enumerate}
	\item
		$e(P,\{1\}) = 0$, 
	\item
		$
			p^{s_1(g,h)} \geq \max\{|C_G(g)|_p,\,|C_H(h)|_p\} \,.
		$		
	\item
		Condition~\textup{(1)(a)} is equivalent to
		$\mu_I(g,h)\ne0\Longrightarrow g_p\sim_G h_p$.
	\item
		Under \textup{(1)(a)}, condition~\textup{(1)(b)} is equivalent
		to $\mu_I(g,h)\in p^{s_1(g,h)}\CO$ for all $g\in G,\ h\in H$.
\end{enumerate}	
\end{lemma}

\begin{proof}
	We only prove (2).
	The intersection with a conjugate of the diagonal projects
	injectively to each coordinate. More precisely, with
	$S\in\Syl_p(C_G(g))$ and $T\in\Syl_p(C_H(h))$, its largest possible
	order is $\max_{a\in G,b\in H}|\,P\cap S^a\cap T^b\,|$,
	where $S^a := a\inv Sa$ and $T^b := b\inv Tb$.
\end{proof}

\begin{remark}
	Let us give an example where the inequality is strict.
	For $p=3$, take $H=\fS_3\times \fS_3$ and $G=H\times C_2$,
	with common Sylow subgroup $P=C_3\times C_3$.
	For a transposition $\tau$ take
	$g=(\tau,1,1)$ and $h=(1,\tau)$. Both $3$-parts are trivial.
	The Sylow centralizers $S$ and $T$ are the two different
	order-three direct factors of $P$, each preserved by conjugation
	in its ambient group. Thus $S\times T$ intersects every conjugate
	of $\Delta(P)$ trivially, giving
	$$
 		3^{s_1(g,h)}=9\,\text{ and }\, |C_G(g)|_3=|C_H(h)|_3=3\,.
	$$
\end{remark}

\begin{proposition}\label{prop:1perfect}
	Every $\{1\}$-special isometry is perfect. The same map
	retains $p$-rationality and normalization whenever it has those
	properties.
\end{proposition}

\begin{proof}
	Lemma~3.11(2) and (4) imply
	$$
		 \mu_I(g,h)\in
		 |C_G(g)|_p\CO\cap |C_H(h)|_p\CO .
	$$
	The prime-to-$p$ factors of the two orders are units in $\CO$, giving
	Definition~ \ref{def:perfect} (1). By Lemma \ref{lem:ifQ=1}(3), nonzero kernel values require
	$g_p\sim_G h_p$, which gives separation. Both remaining adjectives
	describe the original map.
\end{proof}

\virage
	The converse need not hold, since a perfect isometry need
	not be $\{1\}$-special. Let us give a trivial example.
	
	Take $p=3$, $G=H=P=C_3=\langle g\rangle$, and let
	$I(\chi)=\chi^*$ for each linear character. This is a normalized $3$-rational 
	perfect isometry, and all degree ratios are $1$. But, with the dual-kernel
	convention,
	$$
		 \mu_I(g^a,g^b)=\sum_{j=0}^2\zeta_3^{-j(a+b)}
		 =\begin{cases}3,&a+b\equiv0\pmod3,\\0,&\text{otherwise}.
		 \end{cases}
	$$
	Thus $\mu_I(g,g^{-1})=3$, although $(g,g^{-1})\notin\Delta(P)$.	
\medskip

%	Nevertheless, we have the following property.
%	
%\begin{proposition}\label{prop:isotypyspecial}
%	An isotypy (see \cite{Broue90})
%	$I$ from $B_pH$ to $B_pG$ is a $\{1\}$-special isometry.
%\end{proposition}
%
%\begin{proof}
%	Let $I$ be an isotypy from $B_pH$ to$B_pG$. We have to check that
%	the conditions (1) and (2) of \ref{def:perfect} are satisfied. 
%	
%	Since $e(P,\{1\}) = 0$, condition (1)(b) follows from the fact that $I$ is perfect
%	and for the definition of a perfect isometry (\cite[Def. 1.1]{Broue90}).
%	Condition (2) is one of the properties of perfect isometries (\cite[Lem. 1.6]{Broue90}).
%	
%	Condition (1)(a) is a consequence of the fact that $I$ is an isotypy : see for
%	example \cite[sec. 2]{Broue95}.	
%\end{proof}	
			
	The rest of this paper will consist of various examples of 
	$p$-rational normalized $[P,P]$-special isometries from $B_pH$ to $B_pG$.
\smallskip

\bul Section 4 :

		The first series of examples of $p$-rational $[P,P]$-special isometries
		concerns the case where $P$ is abelian.
	
		In this case, motivated both by the McKay--Navarro conjectures \cite{Navarro04}
		and \cite{Navarro18}
		and the abelian defect group conjecture \cite{Broue90}, we 
		make the following conjecture.
\begin{conjecture}
	Let $p$ be a prime and $G$ be a finite group.
	Let $P$ be a Sylow $p$-subgroup of $G$, assumed to be abelian.
	Let $H := N_G(P)$.

	There is a normalized $p$-rational perfect isometry from $B_pH$ to $B_pG$.
\end{conjecture}

	The question of the existence of a normalized $p$-rational $\{1\}$-special isometry
	is \textsl{a priori } more demanding.
\smallskip

\bul Section 5 :

	Narasaki previously considered generalized isometries 
	when $p=2$, $G := \Sz(q)$ and $H :=N_G(P)$ 
	for $P$ a Sylow 2-subgroup of $G$.
	Section~5 constructs an explicit normalized
	$2$-rational $[P,P]$-special isometry and checks the signed-degree
	condition.
\smallskip

\bul Sections 6--8 :
		
	Sections~6 and~7 (with the help for computations of ChatGPT)
	construct normalized locally Galois-equivariant $[P,P]$-special isometries in two
	additional settings. Section~8 discusses what is known for
	extraspecial Sylow subgroups.This
	shows that normalized \emph{$p$-rational}
	$[P,P]$-special isometries exist in diverse cases.
\medskip

	Narasaki and Uno prove the following \cite{Narasaki09} and 
	\cite[Conjecture~3 and Theorem~5.6]{Uno10} :
		
\begin{theorem}\label{theo:NaUn}
	Let $H$ be a subgroup of $G$ which controls $p$-fusion, let $P$ be a Sylow
	$p$-subgroup of $H$.
	
	Assume $P$ is an extraspecial group $p_+^{1+2}$ of order $p^3$ and exponent $p$,
	and $p = 3$ or $5$. There is a $[P,P]$-perfect isometry from $B_pH$ to $B_pG$ in the sense 
	of Narasaki and Uno.
\end{theorem}
		
	This leads to the following question
	
\begin{question}\label{ques:ques}
	Is there a quadruple $(p,G,H,P)$ where 
	$p$ is a prime, $G$ is a finite group, $P$ is a Sylow $p$-subgroup of $G$,
	$H$ is a subgroup of $G$ which contains $P$ and controls $p$-fusion in $G$,
	so that there is no normalized
	$p$-rational $[P,P]$-special isometry from $B_pH$ to $B_pG$ ?
\end{question}

\section{The case where $P$ is abelian : the examples of $\fA_5$ and $\fA_6$}

\subsection{Characters of $\fA_5$}\hfill
\smallskip

{\footnotesize{
	Set $\ze := \ze_3$.
	The subfield of $\BC$ generated by character values 
\begin{itemize}
	\item
		is $\BQ(\ze) = \BQ(\sqrt{-3})$ for the group $\fA_4$ ,
	\item
		is $\BQ(\cos(2\pi/5))= \BQ(\sqrt{5})$ for the group $\fA_5$ .
\end{itemize}
}}
		
	The values of the two tables generate the same field over
	$\BQ_2$, namely $\BQ_2(\sqrt{-3})=\BQ_2(\sqrt5)$, by Appendix~A.
\smallskip
	
	The (complex) character tables of the principal 2--blocks of $\fA_5$ and $\fA_4$
	are as follows.

{\footnotesize{
\begin{center}
	\textbf{Complex character table of $B_2\fA_5$}
\smallskip

\begin{tabular}{|c|cccc|c|}
\hline
     & (1) & (2)  & (5) & (5') & (3) \\
\hline\hline
  1 & 1 & 1 & 1 & 1 & 1 \\
%  \hline
%  $\chi_4$ & 4 & 0 & 1 & -1 & -1\\
  \hline
  $\chi_5$ & 5 & 1 & 0 & 0 & -1  \\
  \hline
  $\chi_3$ & 3 & -1 & ${(1+\sqrt{5})}/{2}$ & ${(1-\sqrt{5})}/{2}$ & 0  \\
  \hline
  $\chi'_3$ & 3 & -1 & ${(1-\sqrt{5})}/{2}$ & ${(1+\sqrt{5})}/{2}$ & 0  \\
\hline
\end{tabular}

\end{center}
\bigskip

\begin{center}
	\textbf{Signed character table of $\fA_4$}
\smallskip

\begin{tabular}{|c|cccc|}
\hline
  & (1) & (2) & (3) & (3') \\
\hline\hline
  1 & 1 & 1 & 1 & 1 \\
  \hline
 $ -\alpha_3$ & -3 & 1 & 0 & 0 \\
  \hline
  $-\alpha_1$ & -1 & -1 & ${(1+\sqrt{-3})}/{2}$ & ${(1-\sqrt{-3})}/{2}$ \\
  \hline
  $-\alpha_1' $& -1 & -1 & ${(1-\sqrt{-3})}/{2}$ & ${(1+\sqrt{-3})}/{2}$ \\
 \hline
\end{tabular}
\end{center}
}}
\medskip

	The following
	tables display the values (over the field of character values) used in Theorem \ref{theo:A5&A6}.
\bigskip

\begin{center}
\begin{tabular}{|c|cccc|c|}
\hline
   $B_2(\fA_5)$  & (1) & (2)  & (5) & (5') & (3) \\
\hline\hline
  1 & 1 & 1 & 1 & 1 & 1 \\
  \hline
  $\chi_5$ & 5 & 1 & 0 & 0 & -1  \\
  \hline
  $\chi_3$ & 3 & -1 & $\vp$ & $\vp'$ & 0  \\
  \hline
  $\chi'_3$ & 3 & -1 & $\vp'$ & $\vp$ & 0  \\
\hline
\end{tabular}
\hskip0.8cm
\begin{tabular}{|c|cccc|}
\hline
  $\fA_4$& (1) & (2) & (3) & (3') \\
\hline\hline
  1 & 1 & 1 & 1 & 1 \\
  \hline
 $ -\alpha_3$ & -3 & 1 & 0 & 0 \\
  \hline
  $-\alpha_1$ & -1 & -1 & $\omega$ & $\omega'$ \\
  \hline
  $-\alpha_1' $& -1 & -1 & $\omega'$ & $\omega$ \\
 \hline
\end{tabular}
\end{center}
\smallskip

	where
	$
		\{\vp,\vp'\} = \{\frac{1\pm\sqrt{5}}{2}\}
	 	\,\,\text{ and }\,\,
		\{\omega,\omega'\}=\{\frac{1\pm\sqrt{-3}}{2}\}
		\,.
	$
	
\subsection{Characters of $\fA_6$}\hfill
\smallskip

{\footnotesize{	
	The subfield of $\BC$ generated by character values, 
\begin{itemize}
	\item
		is $\BQ(i)$ for the group
		$N := N_{\fA_6}(P)$ ($P$ a Sylow $3$-subgroup of $\fA_6$),	
	\item
		is $\BQ(\sqrt{5})$ for the group $\fA_6$.
\end{itemize}
}}

	We refer the reader to our appendix B for detailed proofs of very classical data.
	
	We display selected columns of the principal $3$-block of $\fA_6$ and of its Sylow
 	$3$-normalizer $N$, with the following conventions.
	We omit
\begin{itemize}
	\item		
		the involution class of $N$,
	\item
		the two nonidentity classes of 2-elements for the table concerning $\fA_6$. 
\end{itemize}
	Moreover,
\begin{itemize}
	\item
		the two order-five columns of $A_6$ and the two order-four
		columns of $N$ are displayed for comparison of the
		character fields,
	\item
		we include the signs corresponding to a perfect isometry which is implicitly described
		in the following tables.
\end{itemize}

	Let $K := \BQ_3(\sqrt{-1}) = \BQ_3(\sqrt{5})$. Then $K$	
	is the field generated over $\BQ_3$ by character values of both
	$N$ and $B_3\fA_6$.
\newpage

{\small{(Parenthetical subscripts in the headings of tables blow give class sizes)}}

\begin{center}
	\textbf{Characters of $N$}
\end{center}
\begin{center}
\begin{tabular}{|c|ccccc|}
	\hline
  	$N$			&$\Id$	&$((1,2,3))_{(4)}$ 	&$((1,2,3)(4,5,6))_{(4)}$ 	&$((1,4)(2,5,3,6))_{(9)}$ 	&$((1,4)(2,6,3,5))_{(9)}$	\\
	\hline\hline
	1 			&1 		&1 				&1 					&1 					&1 	\\
	\hline
  	$\ga$ 		&1		&1 				&1					&$i$ 					&$-i$	 \\
	\hline
	$\ga^3$ 		&1		&1 				&1					&$-i$ 				&$i$	 \\
	\hline
	$\ga^2$		&1		&1				&1 					&-1					&-1	\\
  	\hline
  	$(\al)$		&4		&-2 				&1 					&0					&0	\\
	\hline
	$(\al\be)$		&4		&1				&-2					&0					&0	\\
 	\hline\hline
\end{tabular}
\end{center}
\smallskip

\begin{center}
	\textbf{Signed characters of $B_3\fA_6$}	
\end{center}

\begin{center}
\begin{tabular}{|c|ccccc|}
	\hline
  	$\fA_6$	&$\Id$	&$((1,2,3))_{(40) }$ 	&$((1,2,3)(4,5,6))_{(40)}$	&$((1,2,3,4,5))_{(72)}\quad$&$((1,3,5,2,4))_{(72)}$	\\
	\hline\hline
	1 		&1 		&1 		&1 			&1 					&1 				\\
	\hline
  	$-\chi_8$ 	&-8		&1 		&1			&$-\frac{1+\sqrt{5}}{2}$ 	&$-\frac{1-\sqrt{5}}{2}$\\
  	\hline
	$-\chi_8'$	&-8		&1		&1 			&$-\frac{1-\sqrt{5}}{2}$	&$-\frac{1+\sqrt{5}}{2}$\\
	\hline
 	$\chi_{10}$&10		&1		&1 			&0					&0 				\\
  	\hline
  	$-\chi_5$	&-5		&-2 		&1 			&0					&0 				\\
	\hline
	$-\chi_5'$	&-5		&1		&-2			&0					&0				\\
 	\hline\hline
\end{tabular}
\end{center}
\medskip
	
\begin{theorem}\label{theo:A5&A6}
	For $p=2$ and $G=\fA_5$, and for $p=3$ and $G=\fA_6$, if $N$ is the normalizer in $G$
	of a Sylow $p$-subgroup of $G$, 
\begin{enumerate}
	\item
		$\Irr B_pN$ and $\,\Irr B_pG$ have the same ($p$-local) field of character values $K\supseteq \BQ_p$,
	\item
		there is a normalized $p$-rational $\{1\}$-special isometry from $B_pN$ to $B_pG$.
\end{enumerate}
\end{theorem}

\begin{proof}
	We use the full $\fA_6$ and normalizer tables in Appendix~B.
	
	We write the signed correspondence explicitly. In the row order of the
	tables it sends
	$$
	\begin{aligned}
		(1,\alpha_3,\alpha_1,\alpha'_1) &\longmapsto (1,-\chi_5,-\chi_3,-\chi'_3),\\
		(1,\gamma,\gamma^3,\gamma^2,(\alpha),(\alpha\beta))
 		  &\longmapsto (1,-\chi_8,-\chi'_8,\chi_{10},-\chi_5,-\chi'_5).
	\end{aligned}
	$$
	The nontrivial local Galois automorphism interchanges the indicated
	quadratic pair on each side and fixes every other row, proving
	$p$-rationality. 
	
	The degree congruences for the two signed lists are
	$$
		 (1,-5,-3,-3)\equiv(1,3,1,1)\bmod4
		 \,\,\,,\,
		 (1,-8,-8,10,-5,-5)\equiv(1,1,1,1,4,4)\bmod9.
	$$
	
	At each nonidentity $p$-element, the signed target column
	agrees with the ordinary source column in the displayed row
	matching.
	The fusion of elements of the common
	abelian Sylow subgroup $P$ is the same in $G$ and $N_G(P)$, by
	Burnside's fusion lemma
	The centralizer
	of each such element is $P$ in both groups, so each
	$p$-singular element is a $p$-element. By column orthogonality,
	the kernel on a pair with one nonidentity $p$-element is zero
	unless the other element is in the matched $p$-class, in which
	case it has value $|P|$. 
	
	The omitted defect-zero character
	vanishes on those classes. If an argument is the identity, use
	the degree congruences and column orthogonality modulo $|P|$.
	In $G$, the omitted defect-zero character has degree divisible
	by $|P|$. 
	
	On remaining pairs the centralizers have $p'$-order.

	This proves both integrality conditions, separation and diagonal
	support. 
	
	For the full $Q=1$ integrality, whenever a
	centralizer has nontrivial $p$-part it has Sylow subgroup of
	order $|P|$, and the possible Sylow centralizers are $1$ and
	$P$ up to conjugacy, so $p^{s_1(g,h)}$ is $1$ or $|P|$.
	When both Sylow centralizers are conjugate
	to $P$, one can independently conjugate the two factors so that they
	intersect the diagonal in $\Delta(P)$.
	The congruences of the degrees imply Definition \ref{def:pRQs}(2), since
	the displayed unsigned source degrees are $p$-units.
	
	Both maps send $1_N$ to $1_G$ by the displayed pairings.
\end{proof}

\section{The principal 2-block of $\Sz(q)$ and the normalizer of a Sylow 2-subgroup}

	Our main references for this section are \cite{Suzuki61}, \cite{Narasaki09}, 
	\cite{Schwabrow16} --- see also, among others, \cite{DoJo14} and \cite{Ghaffar18}.

	Let $m\geq1$ be an integer. We set
	$$
	\begin{aligned}
		&q := 2^{2m+1}\,\,,\,\, r := 2^{m+1}\,,\,\text{ hence }qr = 2^{3m+2}\,,\\
		&G :=\Sz(q)\,,\\
		&n_+ := q+r+1\,,\,\, n_- := q-r+1\,,\,\, n_\pm := n_+\text{ or } n_-
		\,.
	\end{aligned}
	$$
	We have
	$$
		n_+n_- = q^2+1
		\,.
	$$
	
\subsection{The normalizer of a Sylow 2-subgroup of $\Sz(q)$}\hfill
\smallskip

	Let $P$ be a Sylow 2-subgroup of $\Sz(q)$, which has order $q^2$.
	
	Let us denote by $N$ its normalizer. It is a Frobenius group of order $q^2(q-1)$ :
	$$
		N = P \rtimes A
	$$
	where $A$ is a cyclic group of order $q-1$. 
	
	Let us denote by $Q$ the derived group of $P$, which equals its center and has order $q$.
	Both $Q$ and $P/Q$ are isomorphic to the additive group of $\BF_q$. The group
	$A$ acts regularly on the sets of non-identity elements of both $Q$ and $P/Q$.
	All elements of $Q\setminus\{1\}$ have order 2 and all elements of $P$ not in $Q$ have order 4.
\smallskip

\subsubsection{Conjugacy classes}
\hfill\smallskip

	The $q+1$ nontrivial conjugacy classes of $N$ may be described as follows :
\begin{itemize}
	\item
		There is a unique class of elements of order 2, represented by $\si$, consisting of the
		nontrivial elements of $Q$. That class has $q-1$ elements.
	\item
		There are $2$ classes of elements of order 4, represented by $\rh\,,\,\rh\inv\,$,
		consisting of the elements of P outside $Q$. Each of these classes
		has $q(q-1)/2$ elements.
	\item
		There are $q-2$ classes of elements of odd order, each being the class of
		a nontrivial element of $A$ and consisting of $q^2$ elements.
\end{itemize}
	Hence the total number of conjugacy classes of $N$ is
	$$
		1 + 1 + 2 + (q-2) = q+2
		\,.
	$$

\subsubsection{Characters and field of values}
\hfill\smallskip

	The irreducible characters of $A$ define $q-1$ linear characters of $N$
	denoted $\vp_0,\dots,\vp_{q-2}$, described in the table below (we have $\vp_0 = 1_N$)
	--- where $\{\pm i\}$ denotes the set of roots of $-1$. We denote by $\al$ a generator
	of $A$, and the elements of $A$ are $\{\al^n\}_{0\leq n\leq q-2}$.
	
	The non-trivial irreducible characters of $P$ form 3 $A$-orbits, and by induction they define
	3 irreducible characters of $N$
	denoted $\chi_1,\chi_2,\chi_3$, of degrees respectively $q-1$, $r(q-1)/2$, $r(q-1)/2$.
\bigskip

\begin{center}
\begin{tabular}{|c|c|c||c|c|c|c|}
\hline
  	Characters			 &Number	&Degree  		&$\si$	&$\rh$	&$\rh\inv$	
	&$\al^n\,$\scriptsize{$(1\leq n\leq q-2)$}	\\
\hline\hline
  	$1_N$				 &1	  	&1			&1		&1		&1		&1		\\
\hline
  	$(\vp_\ell)_{1\leq\ell\leq q-2}$&$q-2$	&1 			&1		&1		&1		&$\ze_{q-1}^{\ell n}$	\\
  \hline	
	$\chi_1$				 &1		&$q-1$ 		&$q-1$	&$-1$	&$-1$	&0		\\
  \hline
	$\chi_2$				 &1		&$r(q-1)/2$ 	&$-r/2$	&$ri/2$	&$-ri/2$	&0		\\
  \hline
	$\chi_3$				 &1		&$r(q-1)/2$ 	&$-r/2$	&$-ri/2$	&$ri/2$	&0		\\
 \hline\hline
\end{tabular}
\end{center}
\bigskip

	The following proposition is now immediate.

\begin{proposition}\label{prop:fieldofN}
	The full local character field of $N$ is $\BQ_2(\ze_{q-1},i)$.
\end{proposition}
	
	The extension $\BQ_2(\ze_{q-1})/\BQ_2$ is unramified of degree $2m+1$, with cyclic Galois group generated 
	by $F : \ze_{q-1} \mapsto \ze_{q-1}^2$. 
	The extension $\BQ_2(i)/\BQ_2$ is ramified quadratic.
	Write 
	$\Gal(\BQ_2(\ze_{q-1},i)/\BQ_2) = \genby{F} \times \genby\ga$ where $F$ fixes $i$ while
	$\ga$ swaps $i$ and $-i$ and fixes $\BQ_2(\ze_{q-1})$.
	
	The characters fixed by $F$ are $1_N,\chi_1,\chi_2,\chi_3$.
	The characters fixed by the full group
	$\Gal(\BQ_2(\zeta_{q-1},i)/\BQ_2)$ are exactly $1_N$ and $\chi_1$:
	the ramified involution exchanges $\chi_2$ and $\chi_3$.
%	Indeed, for $a = 1,\dots,q-2$, the character $\vp_a$ is changed by $F$ to $\vp_{2a}$, so it is not fixed
%	by $\Gal(\BQ_2(\ze_{q-1})/\BQ_2)$ since $2a \not\equiv a \mod{q-1}$.
\smallskip

\subsection{The principal 2-block of $\Sz(q)$}\hfill
\smallskip

	We have $|\Sz(q)| = q^2(q^2+1)(q-1)$.
	
	The group $Sz(q)$ has 3 classes of maximal tori $T_0,T_+,T_-$, of respective orders
	$$
		q-1\,\,,\,\,n_+ := q +r+1\,\,,\,\,n_- := q-r+1\,.
	$$
	Each torus is cyclic.
	
	Note that $n_+n_- = (q +r+1)(q -r+1) = q^2+1$.
	We shall denote by $\pi_\al$ ($\al=0,+,-$) an element of $T_\al\setminus\{1\}$.
	
	To describe the characters of $\Sz(q)$, a finite reductive group of type $^2B_2(q)$,
	we use Deligne--Lusztig theory (see for example \cite{DigneMichelBook20}).
	The reader may also refer
	to \cite[pp. 141, 142]{Suzuki61}.
	
\subsubsection{Nonunipotent characters}
\hfill\smallskip
	
\begin{itemize}
	\item	
		The normalizer $N_G(T_0)$ of the split torus $T_0$ is a dihedral group of order $2(q-1)$
		where a generator of the order 2 complement
		acts on the torus by inversion. Hence the relative Weyl group
		$W_G(T_0)$ has order 2 and acts by $\th \mapsto \th^{\inv}$ on the set of nontrivial
		characters of $T_0$. 
		
		Since $q-1$ is odd, each of these characters has an orbit of size
		2. Hence by Deligne--Lusztig induction we get
		$(q-2)/2$ irreducible characters $X := R_{T_0}^G(\th)$, each of degree $q^2+1$.
		
		For each of these characters, denoted $X$, we have
		$$
			X(\si) = X(\rh) = X(\rh\inv) = 1
			\,\text{ and }\,
			X(\pi_+) = X(\pi_-) = 0
			\,.
		$$
		Choose a generator $t_0$ of $T_0$.
		
		We set
		$$
			J := ((\BZ/(q-1)\BZ)\setminus\{0\})/\langle-1\rangle\,,
		$$
		so $|J| = (q-2)/2$.
		Each of these characters can be described
		as follows.
		
		For $j \in J$, we denote by $\e_{0,j}$ the function on $T_0$
		(a character of $T_0$) defined (for $a = 0,1,\cdots,q-2$) by
		$$
			\e_{0,j}(t_0^a) = \ze_{q-1}^{ja} + \ze_{q-1}^{-ja} 
			\,.
		$$
		so that we have
		$$
			X_j(\pi_0) = \e_{0,j}(\pi_0) \,\,(\pi_0 \neq 1)
			\,.
		$$
		In particular, we get :
		
\begin{lemma}\label{lem:fieldXj}
	The field of values of the characters $(X_j)_{(j\in J)}$ is contained in the field $\BQ_2(\ze_{q-1})$.
\end{lemma}

	\item
		The normalizer $N_G(T_\pm)$ is the semidirect product
		$T_\pm\rtimes C_4$, where a generator of $C_4$ acts on $T_\pm$ by
		$x\mapsto x^q$. Hence the relative Weyl group
		$W_G(T_\pm)$ has order 4.
		
		Each nontrivial character of $T_\pm$ has an orbit of length 4 under $W_G(T_\pm)$.
		By Deligne--Lusztig we get 
		$(q\pm r)/4$ irreducible (up to sign) characters $R_{T_\pm}^G(\th)$, each of degree 
		$(q-1)(q\mp r +1)$.
		
		Here we refer the reader to \cite[pp.~141--142, (44)--(45)]{Suzuki61}.
		
		For each of these characters, which we denote here by $Y_\pm$, we have
		$$
		\begin{aligned}
			&Y_\pm(1) = (q\mp r +1)(q-1)\,,\\
			&Y_\pm(\si) = \pm r-1 \,,\\
			&Y_\pm(\rh) = Y_\pm(\rh\inv) = -1\,,\\
			&Y_\pm(\pi_{\mp}) = Y_\pm(\pi_0) = 0\,.
		\end{aligned}
		$$
		
		Let us set
		$$
			K_\pm=((\BZ/n_\pm\BZ)\setminus\{0\})/\langle q\rangle\,.
		$$
		Choose a generator
		$t_\pm$ of each $T_\pm$. For $[k]\in K_\pm$, use any residue
		representative $k$ in the following formula, and
		define the function $\e_{\pm,k}$ on $T_\pm$ (a character of $T_\pm$) by
		$$
			\e_{\pm,k}(t_\pm^a) = \ze_{n_\pm}^{ka} + \ze_{n_\pm}^{kaq}  + 
						\ze_{n_\pm}^{-ka} + \ze_{n_\pm}^{-kaq} 
			\,.
		$$	
		We then have $(q \pm r)/4$ characters $Y_{\pm,k}$, sharing properties of characters $Y_\pm$
		above, and defined by
		$$
		\begin{aligned}
			&Y_{\pm,k}(\pi_{\mp}) = 0   \text{ if } \pi_{\mp} \neq 1\,,\\\
			&Y_{\pm,k}(\pi_\pm) = -\e_{\pm,k}(\pi_\pm) \text{ for } k \in K_\pm 
			\,.
		\end{aligned}
		$$
\end{itemize}
	
\subsubsection{Field of characters}
\hfill\smallskip
	
	The field $\BQ_2(\ze_{q-1})$ is an unramified extension of $\BQ_2$
	whose degree is the multiplicative order of 2 modulo $q-1$. 
	
	We have $2^{2m+1} = q$, and for $0<d<2m+1$, one has $0<2^d-1<q-1$, so $q-1$
	cannot divide $2^d-1$, hence 
	that multiplicative order is $2m+1$. Thus
	$$
		[\BQ_2(\ze_{q-1}):\BQ_2] = 2m+1
		\,.
	$$
		
	Since $n_+ n_- = q^2+1$, we have
	$
		q^2 \equiv -1 \mod n_\pm
		\,.
	$
	
	Let us denote by $F_\pm$ the Frobenius automorphism of $\BQ_2(\ze_{n_\pm})/\BQ_2$,
	defined by 
	$$
		F_\pm(\ze_{n_\pm}) = \ze_{n_\pm}^2
		\,.
	$$
	Since $2^{2m+1} = q$, we have
	$$
		F_\pm^{2m+1}(\ze_{n_\pm}) = \ze_{n_\pm}^q
	$$

\begin{lemma}\label{lem:Yinfield}
	The values appearing in the character entries for characters $Y_\pm$
	belong to $\BQ_2(\ze_{q-1})$. 
\end{lemma}

\begin{proof}
	The values that may lie outside $\BZ$ are, up to sign, the orbit sums
	$$
		\la_{\pm,a} := \ze_{n_\pm}^{a} + \ze_{n_\pm}^{aq}  + 
					\ze_{n_\pm}^{-a} + \ze_{n_\pm}^{-aq} 
		\,.
	$$
	We see that 
	$$
		F_\pm^{2m+1}(\la_{\pm,a}) =  \ze_{n_\pm}^{aq} + \ze_{n_\pm}^{aq^2}  + 
					\ze_{n_\pm}^{-aq} + \ze_{n_\pm}^{-aq^2} 
		\,,
	$$
	and since $q^2\equiv -1 \mod n_\pm$, we get
	$$
		F_\pm^{2m+1}(\la_{\pm,a})  = \la_{\pm,a}
		\,.
	$$
	Thus $\la_{\pm,a}$ is fixed under $F_\pm^{2m+1}$, hence
	belongs to the fixed field of $F_\pm^{\,2m+1}$, whose degree over $\BQ_2$ is
	$\gcd([\BQ_2(\zeta_{n_\pm}):\BQ_2],2m+1)$. The fixed field has degree dividing $2m+1$, 
	which gives the desired containment. 
\end{proof}
\smallskip

\subsubsection{Unipotent characters}
\hfill\smallskip

	There are 4 unipotent characters $\{1_G,\St_G,W,W'\}$, whose degrees are respectively
	$\{1,q^2,r(q-1)/2,r(q-1)/2\}$.
	
	They appear in $R_{T_\pm}^G(1)$ as
	$$
		R_{T_\pm}^G(1) = 1_G-\St_G\pm (W+W')
		\,.
	$$
	
	Choose $i$ such that $i^2=-1$ and label $W,W'$ by $W(\rho)=ri/2$.
	The values of $W$ and $W'$ are :
	$$
	\begin{aligned}
		&W(\si) = W'(\si) = -r/2 \,,  \\
		&\{W(\rho),W(\rho\inv)\} = \{-W'(\rho),-W'(\rho\inv)\} = \{ri/2, -ri/2\}\,, \\
		&W(\pi_\pm) = W'(\pi_\pm) = \pm 1 \,,\\
		&W(\pi_0) = W'(\pi_0) = 0
		\,.
	\end{aligned}
	$$

\begin{lemma}\label{lem:fieldunipo}
	The field of values of the unipotent characters of $\Sz(q)$ is $\BQ_2(i)$.
\end{lemma}
%\smallskip

\subsubsection{Table of characters of the principal 2-block of $\Sz(q)$}
\hfill\smallskip

	We have a first description of the irreducible characters of the principal 2-block of $\Sz(q)$
	through the following table, where 
\begin{itemize}
	\item
		the first column contains the names of characters in the principal block 
		(all characters except the Steinberg character \cite[Proposition~6.3]{BlauMich90}),
	\item
		the second column contains their number,
	\item
		the third column contains the degrees of such characters,
\end{itemize}
\smallskip

\begin{center}
	\textbf{Principal $2$-block of $\Sz(q)$}
\end{center}
\smallskip

{\footnotesize{
\begin{center}
\begin{tabular}{|c|c||c|c|c|c|c|c|c|}
\hline
  		 Characters			& Number			& Degree  				&$\si	$	&$\rh$	&$\rh\inv$			&$\pi_0$				&$\pi_+$			&$\pi_-$ 			\\
\hline\hline
 		 $1_G$				&$1$		&$1$  				&1		&1		&1
		 &1					&1				&1				\\
  \hline
  		 $X_j\,_{(j\in J)}$		&$q/2 -1$	&$q^2+1$  			&1		&1		&1
		 &$\e_{0,j}(\pi_0)$		&0				&0		\\
  \hline
		 $Y_{+,k}\,_{(k\in K_+)}$	&$(q + r)/4$ 	&$(q- r+1)(q-1)$		& r-1		&-1		&-1
		 &0					&$-\e_{+,k}(\pi_+)$	&0		\\
  \hline
		 $Y_{-,l}\,_{(l\in K_-)}$	&$(q-r)/4$   	& $(q+r+1)(q-1)$ 	&-r-1		&-1		&-1
		 &0					&0				&$-\e_{-,l}(\pi_-)$	\\
  \hline
  		 $W$					&1				&$r(q-1)/2$			&-r/2		&$ri/2$	&$-ri/2$
		 &0					&1				&-1				\\
  \hline
  		 $W'$				&1				&$r(q-1)/2$			&-r/2		&$-ri/2$	&$ri/2$
		 &0					&1				&-1				\\
 \hline\hline
\end{tabular}
\end{center}
}}
\smallskip

	In particular there are $q+2$ characters in the principal 2-block of $\Sz(q)$.

\subsection{Action of the Galois group on characters $Y_+$ and $Y_-$}
\hfill\smallskip

	Let us recall our notation, and introduce some more.
	We denote by $m\geq 1$ an integer, and
	$$
	\begin{aligned}
		&q := 2^{2m+1}\,\,,\,\, r := 2^{m+1}\,,\,\text{ hence }qr = 2^{3m+2}\,,\\
		&n_+ := q+r+1\,,\,\, n_- := q-r+1\,,\,\, n_\pm := n_+\text{ or } n_-
		\,.
	\end{aligned}
	$$
	We have
	$
		n_+n_- = q^2+1
		\,.
	$

	We study
	$$
 		 K_\pm=\bigl((\BZ/n_\pm\BZ)\setminus\{0\}\bigr)/\langle q\rangle.
	$$
	Here $\langle q\rangle$ acts by multiplication, and $[x] \in K_\pm$ denotes the
	orbit of $x \in (\BZ/n_\pm\BZ)\setminus\{0\}$ in the corresponding $K_\pm$. Since
	$n_+n_-=q^2+1$, the group $\langle q\rangle$ consists of
	$1,-1,q,-q$ modulo either $n_+$ or $n_-$.

	Let $	F : \BQ_2(\ze_{q-1}) \rightarrow \BQ_2(\ze_{q-1})\,\,,\,\,\ze_{q-1} \mapsto \ze_{q-1}^2$ 
	be the arithmetic Frobenius.
	The action	 of $F$ on $K_\pm$ is
	$
		  F([x])=[2x]\,.
	$
	It satisfies $F^{2m+1}([x])=[qx]=[x]$. 
	
	The action of $F$ defined on $K_\pm$ corresponds to the action of Galois on
	characters $Y_\pm$ indexed by $K_\pm$. Indeed, all values are integers 
	except possibly on conjugates of nonidentity elements
	of $T_\pm$.
	Write $[k]$ for the orbit of a nonzero residue $k$ modulo $n_\pm$. 
	In the formula below, the value is independent of the chosen representative :
	$$
		Y_{\pm,k}(t_\pm^a) = -(\ze_{n_\pm}^{ka} + \ze_{n_\pm}^{kaq}  + 
						\ze_{n_\pm}^{-ka} + \ze_{n_\pm}^{-kaq})
		\,\,\text{ for }\,a\not\equiv0\pmod{n_\pm}
		\,.
	$$
	The arithmetic Frobenius on the compositum of
	$\BQ_2(\zeta_{q-1})$, $\BQ_2(\zeta_{n_+})$, and $\BQ_2(\zeta_{n_-})$ 
	squares each indicated root of unity. 
	By Lemma \ref{lem:Yinfield} its action on the orbit sums restricts to that of $F$ on
 	$\BQ_2(\zeta_{q-1})$. This gives $F(Y_{\pm,k})=Y_{\pm,2k}$.
	
\begin{theorem}\label{theo:fixedpoints}
	Let $d\mid 2m+1$.
	We set
	$$
		e := \dfrac{2m+1}d\,\,\text{ and }\,\,\ep_d := (-1)^{(e^2-1)/8} = \big(\dfrac2e\big)
		\,.
	$$
\begin{enumerate}
	\item 
		The fixed-point counts on $K_+$ and $K_-$ under $F^d$ are
		$$
 		 \bigl|K_\pm^{F^d}\bigr|  =\frac{2^d\pm\ep_d\,2^{(d+1)/2}}{4}.
		$$
	\item 
			The number of fixed points of $K_+$ and $K_-$ under the action of the Galois group
		is
		$$
		\begin{aligned}
			&|K_+^{F}| =  1
			\,\text{ and }\,
			|K_-^{F}| =  0
			\iff
			m \equiv 0,3\pmod4
			\iff 5 \mid n_+
			\,,
			\\
			&|K_+^{F}| =  0
			\,\text{ and }\,
			|K_-^{F}| =  1
			\iff
			m \equiv 1,2\pmod4
			\iff 5 \mid n_-
			\,.
		\end{aligned}
		$$
	\item 
		If $5\mid n_\pm$, the unique fixed point of $K_\pm$ is
		$[n_\pm/5]$. Its four representatives modulo $n_\pm$ are
		$$
			  \{n_\pm/5,-n_\pm/5,qn_\pm/5,-qn_\pm/5\}.
		$$
\end{enumerate}
\end{theorem}

\begin{proof}\hfill

	(1)
	Write $a:=2^d$, $b:=2^{(d+1)/2}$. Notice that
	$$
		d\,,\,e \text{ are odd}\,,\,b^2=2a\,\-,\, 2b = 2^{(d+3)/2}\,,\,q = a^{e}\,.
	$$	
	Write $A_\eta=a+\eta b+1$ for $\eta\in\{1,-1\}$, thus
	$A_\eta A_{-\eta} = a^2+1$.
\smallskip

	\bul\,
	We first show that
\begin{equation}
  \gcd(n_\pm,a^2+1)=A_{\pm\ep_d}.
  \tag{gcd}
\end{equation}
	The odd integers $A_+$ and $A_-$ have product $a^2+1$
	and differ by $2b$, a power of~$2$. They are therefore coprime.
	Likewise $n_+$ and $n_-$ are coprime, since they are odd and differ by
	$2r$, a power of $2$.

	We have $q=a^e$ and $r=ba^{(e-1)/2}$. Modulo $A_\eta$, substitute
	$a^2\equiv-1$ and $b\equiv-\eta(a+1)$ into
	$n_+=a^e+ba^{(e-1)/2}+1$. The resulting residues are
	$$
	\begin{array}{c|cccc}
  		 e\bmod 8 & 1 & 3 & 5 & 7\\ \hline
   		 n_+\bmod A_\eta & (1-\eta)(1+a) & (1+\eta)(1-a)
                    & (1+\eta)(1+a) & (1-\eta)(1-a)\\
  		  \ep_d & 1 & -1 & -1 & 1
	 \end{array}
	$$
	
	Taking $\eta=\ep_d$, we get $A_{\ep_d}\mid n_+$. 
	Since  $A_{\ep_d}\mid a^2+1$, we see that  $A_{\ep_d}\mid \gcd(n_+,a^2+1)$.
	To prove (gcd), since $a^2+1 = A_{\ep_d}A_{-\ep_d}$,
	we must now prove in particular that $\gcd(n_+,A_{-\ep_d})=1$. 
	
	Taking $\eta=-\ep_d$
	gives $n_+\equiv 2(1\pm a)\pmod{A_{-\ep_d}}$, with the sign
	given by the table. Any prime dividing both $n_+$ and
	$A_{-\ep_d}$ would be odd and would give both
	$a^2\equiv 1$ and $a^2\equiv-1$ modulo that prime, which is impossible.
	 Hence $\gcd(n_+,A_{-\ep_d})=1$. 
	 
	 It remains to prove that $\gcd(n_-,a^2+1) = A_{-\ep_d}$.	  
	 As $e$ is odd, $a^2+1$ divides $a^{2e}+1=n_+n_-$. 
	 Since $A_{-\ep_d}\mid a^2+1$, it follows that
	$A_{-\ep_d}\mid n_-$, while $\gcd(n_-,A_{\ep_d})=1$
	by the coprimality of $n_+$ and $n_-$. This proves $ \gcd(n_-,a^2+1)=A_{-\ep_d}$,
	hence completes the proof of (gcd).
\smallskip

	\bul\,
	Now fix one sign and set $n:=n_\pm$. If a nonzero residue $x$ modulo $n$
	has additive order ${n'}$, then ${n'}>1$ is a divisor of $n$.
	The orbit $[x]$ consists of the residues $hx$ with
	$h\in\{1,-1,q,-q\}$. Since $F^d([x])=[ax]$, the orbit is fixed
	precisely when $ax$ is one of these residues. 
	Equivalently,
	$$
		  F^d([x])=[x]
		  \iff a\equiv h\pmod {{n'}}\text{ for some }h\in\{1,-1,q,-q\}.
	$$
	
	The cases $h=\pm1$ would give $q^2=a^{2e}\equiv1\pmod {n'}$, whereas
	$q^2\equiv-1\pmod {n'}$, hence
	$+1\equiv-1\pmod {n'}$, which is impossible since $n'$ is odd.
	
	The cases $h\equiv\pm q$ imply $a^2\equiv-1\pmod {n'}$
	since $q^2 \equiv -1 \pmod{n'}$.
	Conversely, if $a^2\equiv-1\pmod {n'}$, then
	$$
		  q=a^e = (a^2)^{(e-1)/2}a \equiv(-1)^{(e-1)/2}a\pmod {n'},
	$$
	so $F^d([x])=[x]$. 
	
	The union of the fixed orbits is therefore the set
	of nonzero residues killed by $a^2+1$. There are $\gcd(n,a^2+1)-1$
	such residues. The action of $\langle q\rangle$ is free on nonzero residues.
	Indeed, multiplication by $-1$ fixes only $0$ because $n$ is odd, and
	the square of multiplication by either $q$ or $-q$ is multiplication
	by $-1$. Dividing the residue count by four and applying (gcd)
	gives part~(1).
\smallskip

	(2)
	For $d=1$, (gcd) gives
	$\gcd(n_\pm,5)=3\pm2\ep_1$. We have $\ep_1=1$
	exactly when $2m+1 \equiv1,7\pmod8$, or equivalently when
	$m\equiv0,3\pmod4$. This proves part~(2).
\smallskip

	(3) In the family for which
	$5\mid n_\pm$, the four nonzero residues killed by $5$ are the
	nonzero elements of the subgroup generated by $n_\pm/5$. They form one
	$\langle q\rangle$-orbit and give the fixed point in part~(3).
\end{proof}

\begin{remark}
	The orbit formulas also hold for $m=0$. Then $q=2$, $n_+=5$ and
	$n_-=1$, so $K_+$ is a singleton, $K_-$ is empty and $F$ acts trivially.
\end{remark}

\subsection{Construction of a $p$-rational isometry}
\hfill\smallskip
	
	Let us recall that
\begin{itemize}
	\item
		$J := ((\BZ/(q-1)\BZ)\setminus\{0\})/\langle-1\rangle$,
	\item
		$K_\pm=((\BZ/n_\pm\BZ)\setminus\{0\})/\langle q\rangle\,.$
\end{itemize}

	For each sign, the class $[k]\in K_\pm$ is the orbit of $k$
	modulo $n_\pm$ under $\langle -1,q\rangle$. Frobenius acts by
	$$
		  F([k])=[2k]\qquad\text{in }K_\pm.
	$$
	(The point is that $K_+$ uses modulus $n_+=q+r+1$, and $K_-$ uses modulus $n_-=q-r+1$).
	Frobenius permutes the four-element orbits $\{k,-k,kq,-kq\}$ by
	doubling their representatives.
	
	We set
	 \begin{itemize}
	 	\item 
			$K_+^* = K_+ \setminus \{k_0\}$ if $m\equiv 0 \text{ or }3 \!\!\pmod4$
			 where $k_0$ is the unique fixed point of $K_+$ under $\Gal(\BQ_2(\zeta_{q-1})/\BQ_2))$ ,
			 \\
			 $K_+^* = K_+$ if $m\equiv 1 \text{ or }2 \!\!\pmod 4$ ,
		\item 
			$K_-^* = K_- \setminus \{k_0\}$ if $m\equiv 1 \text{ or }2 \!\!\pmod 4$
			where $k_0$ is the unique fixed point of $K_-$ under $\Gal(\BQ_2(\zeta_{q-1})/\BQ_2))$ ,
			\\
			$K_-^* = K_- $ if $m\equiv 0 \text{ or }3 \!\!\pmod 4$.	
	\end{itemize}

\begin{proposition}
	There exists a bijection
	$$
		\io : I:= (\BZ/(q-1)\BZ)\setminus\{0\} \xrightarrow{\sim} J\sqcup K_+^* \sqcup K_-^*
	$$
	equivariant for the action of
	$
		\Gal\bigl(\BQ_2(\zeta_{q-1})/\BQ_2\bigr)\,,
	$
	that is, $\iota(2x)=2\iota(x)$ for all $x$.
\end{proposition}

\begin{proof}
	Since $F$ denotes the Frobenius $x\mapsto 2x$, 
	the Galois group is cyclic with order $2m+1$, generated by $F$. 
	To prove that sets with an action of $\genby F$ are isomorphic, 
	it is enough (see for example \cite[Prop. 5.2.11]{Broue24})
	to prove the following proposition.
	
\begin{proposition}\label{prop:samefixed}
	The sets $I := (\BZ/(q-1)\BZ)\setminus\{0\}$  and $J\sqcup K_+^* \sqcup K_-^*$ 
	have the same number of fixed points 
	under $F^d$ for all $d\mid 2m+1$.
\end{proposition}

\begin{proof}[Proof of Prop. \ref{prop:samefixed}]
	For
	$
		x \in I=\BZ/(q-1)\BZ\setminus\{0\} = \{1,\ldots,q-2\}\,,
	$
	we have
	$$
		F^d(x)=x \iff (2^d-1)x\equiv 0 \!\!\pmod{2^{2m+1}-1}
		\,.
	$$
	Since
	$
		\gcd(2^d-1,2^{2m+1}-1)=2^d-1,
	$
	there are $2^d-1$ solutions in $\BZ/(q-1)\BZ$, including $0$. Hence
	$$
		|I^{F^d}|=2^d-2
		\,.
	$$
	
	Take a nonzero residue $x$ modulo $q-1$ and its inversion orbit $[x]\in J$.
	Then
	$F^d([x])=[x]$ if and only if $2^dx\equiv\pm x\bmod(q-1)$.
	Since $(2m+1)/d$ is odd, we have
	$
		\gcd(2^d+1,2^{2m+1}-1)=1.
	$
	The condition $2^dx\equiv-x$ implies $x=0$.
	There are  $2^d-2$ nonzero solutions of $2^dx=x$ grouped by pairs
	${x,-x}$. So
	$$
		|J^{F^d}|=2^{d-1}-1.
	$$

	Let us now consider the sets $K_+$ and $K_-$.

	For $d\mid 2m+1$, we have by Theorem \ref{theo:fixedpoints}
	$$
		|K_+^{F^d}| = 
		\dfrac{2^d+\e_d 2^{(d+1)/2}}{4}
		\,\,,\,\,
		|K_-^{F^d}| =
		\dfrac{2^d-\e_d 2^{(d+1)/2}}{4}
		\,,
	$$	
	where we have set $e=(2m+1)/d$ and
	$
		\e_d=(-1)^{(e^2-1)/8}
		\,.
	$

	Recall that
	$$
	\begin{cases}
		K_+ \text{ has a fixed point } \iff &m\equiv0,3\!\!\pmod4,\\ %$1mm)
		K_- \text{ has a fixed point } \iff &m\equiv1,2\!\!\pmod4.
	\end{cases}
	$$
	That point $k_0$  is fixed by $F^d$ for all $d\mid 2m+1$, and we have
	$$
		|(K_+^*)^{F^d}|+|(K_-^*)^{F^d}| = 2^{d-1}-1.
	$$
	Adding up the contribution of $J$, we get
	$$
	\begin{aligned}
		\left| \left(J\sqcup K_+^*\sqcup K_-^* \right)^{F^d} \right|
			&=(2^{d-1}-1)+(2^{d-1}-1)\\
			&=2^d-2\\
			&=|I^{F^d}|.
	\end{aligned}
	$$
\end{proof}
\end{proof}

\begin{notation}
	We denote by $k_0$ the unique fixed point of $K_+\sqcup K_-$ under the Galois group,
	and we define
\begin{itemize}
	\item
		$\de := + $\,\text{ if } $m \equiv 0\text{ or }3 \bmod 4\,,$
	\item
		$\de := - $\,\text{ if } $m \equiv 1\text{ or }2 \bmod 4\,.$
\end{itemize}
	Thus the character $Y_{\de,k_0}$ takes its values in $\BQ_2$.
\end{notation}

\subsubsection{A $p$-rational signed isometry}\hfill
\smallskip

	 We have
	$
 		C_G(\sigma)=P\,\,,\,\,C_G(\rho)
		= C_P(\rho)=\langle\rho\rangle Q\,\,,\,\,|\langle\rho\rangle Q|=2q\,\,,
	$
	and the last subgroup is abelian since $Q\le Z(P)$.

	The character table of the principal block of $\Sz(q)$ is as follows :
\medskip

{\scriptsize{
\begin{center}
\begin{tabular}{|c|c||c|c|c|c|c|c|c|}
\hline
  		 Characters	& Number			& Degree  				&$\si	$	&$\rh$	&$\rh\inv$		&$\pi_0$
		 			&$\pi_+$			&$\pi_-$ 	\\
\hline\hline
  		 $1_G$		&$1_{\,\,(1)}$		&$1_{\,\,(1)}$  				&1		&1		&1			&1
		 			&1				&1				\\
  \hline
  		 $X_j$		&$q/2 -1_{\,\,(3)}$	&$q^2+1_{\,\,(65)}$  			&1		&1		&1			&$\e_0^j(\pi_0)$		&0				&0				\\
  \hline
		 $Y_{+,k}$		&$(q+r)/4_{\,\,(3)}$ 	&$(q-r+1)(q-1)_{\,\,(35)}$		&$r-1$	&-1		&-1			&0
					&$-\e_+^k(\pi_+)$	&0				\\
  \hline
		 $Y_{-,l}$		&$(q-r)/4_{\,\,(1)}$   	&$(q+r+1)(q-1)_{\,\,(91)}$ 		&$-r-1$	&-1		&-1			&0		
		 			&0				&$-\e_-^l(\pi_-)$	\\
  \hline
  		 $W$			&1				&$r(q-1)/2_{\,\,(14)}$			&$-r/2$	&$ri/2$ 	&$-ri/2$		&0
		 			&1				&-1				\\
 \hline
  		 $W'$		&1				& $r(q-1)/2_{\,\,(14)}$		&$-r/2$	&$-ri/2$ 	&$ri/2$		&0
		 			&1				&-1				\\
 \hline\hline		
\end{tabular}
\end{center}
}}
(The numbers in parentheses are for $q=8$).
\medskip

{\small{
	Notice that $\Irr(N) = \Irr(B_2N)$. 
	Indeed the normal Sylow $P$ lies in every defect
	group, so the Brauer images at $P$ of all block idempotents
	are nonzero. They are pairwise orthogonal in $kC_N(P)=kQ$,
	which is local. Here $C_N(P)=Q$ follows from the faithful
	action on $P/Q$ and $Z(P)=Q$. Thus there is one block.
}}

\begin{definition}\label{def:TheDef}
	We define the signed isometry $I$ as follows\,:
	$$
	\begin{aligned}
		&I(\vp_0)	=1_G\,,\text{ and for } a\neq 0\,,\,
		\left\{
			\begin{aligned}
	 			&I(\vp_a)	= X_j \,\,\, \text{ if }\io(a) = j \in J\,,\\
				&I(\vp_a) 	= -Y_{+,k} \text{ if } \io(a) = k\in K_+^*\,,\\
 				&I(\vp_a) 	= -Y_{-,l} \text{ if } \io(a) = l \in K_-^*\,,
			\end{aligned}
		\right.\\
 		&I(\chi_1)	=Y_{\de,k_0}\,,\,I(\chi_2)=W\,\text{ and }\,I(\chi_3) =W'\,.	
	\end{aligned}
	$$
\end{definition}
	
\begin{proposition}\label{prop:galoisstable}
	The signed isometry $I$ commutes with the Galois action.
\end{proposition}

\begin{proof}
	We recall that the (local) field of values of characters for both $\Sz(q)$ and $N$
	is contained in $\BQ_2(\ze_{q-1},i)$ 
	(see Prop. \ref{prop:fieldofN} as well as Lemmas \ref{lem:fieldXj}--\ref{lem:fieldunipo}).

	Extending $F$ to $\BQ_2(\ze_{q-1},i)$ to fix $i$, we see that
	$$
	\begin{aligned}
		&F : 
		\left\{
		\begin{aligned}
			&\vp_a \mapsto \vp_{2a} \\
			&X_j \mapsto X_{2j} \\
			&Y_{\pm,k} \mapsto Y_{\pm,2k}
		\end{aligned}
		\right. \\
		&F \,\text{ fixes }\, \chi_1,\chi_2,\chi_3,W,W',Y_{\de,k_0}
	\end{aligned}
	$$
	so $I$ commutes with $F$.

	The other factor of $\Gal(\BQ_2(\ze_{q-1},i)/\BQ_2)$	swaps $(\chi_2,\chi_3)$ as well as $(W,W')$
	and fixes the other characters.
\end{proof}

	We draw the corresponding tables :
\medskip
	
\begin{center}
	\textbf{The correspondence}
\end{center}
\smallskip

(Here $k\in K^*_+$ and $l \in K^*_-$)

{\footnotesize{
\begin{center}
\begin{tabular}{|c|c|c|c|c|c|c|}
\hline
Characters	&Degree		&$\leftrightarrow$	&Characters	&\small{Signed Degree}&\footnotesize{$I(\ze)(1)/\ze(1)\bmod 2$}	&Number		\\
\hline\hline
1 			&1			&$\leftrightarrow$ 	&1 			&1				&1	&1		\\
\hline
$\vp_{\io\inv(j)}$&1			&$\leftrightarrow$	&$X_j$		&$q^2+1$			&1	&$q/2-1$	\\
\hline
$\vp_{\io\inv(k)}$&1			&$\leftrightarrow$	&$-Y_{+,k}$	&$(q-r+1)(1-q)$		&1	&$\frac{q+r}{4}-1_{\{\delta=+\}}$	\\
\hline
$\vp_{\io\inv(l)}$&1			&$\leftrightarrow$	&$-Y_{-,l}$	&$(q+r+1)(1-q)$	&1	&$\frac{q-r}{4}-1_{\{\delta=-\}}$	\\
\hline
$\chi_1$		&$q-1$		&$\leftrightarrow$	&$Y_{\de,k_0}$	&$(q-\de r+1)(q-1)$	&1	&1 			\\
\hline
$\chi_2$		&$r(q-1)/2$	&$\leftrightarrow$	&$W$		&$r(q-1)/2$		&1	&1			\\
\hline
$\chi_3$		&$r(q-1)/2$	&$\leftrightarrow$	&$W'$		&$r(q-1)/2$		&1	&1			\\
\hline\hline
\end{tabular}
\end{center}		
}}
\newpage
	
\begin{center}
	\textbf{Values of characters of $N$}
\end{center}
\smallskip

\begin{center}
\begin{tabular}{|c|c|c|c|c|}
\hline
  	Characters			&$\si$	&$\rh$	&$\rh\inv$	&$\alpha^n$\ \scriptsize{$(1\leq n\leq q-2)$}	\\
\hline\hline
  	$1_N$				&1		&1		&1		&1				\\
\hline
  	$(\vp_j)_{j=1,\dots,q-2}$	&1		&1		&1		&$\ze_{q-1}^{jn}$	\\
  \hline	
	$\chi_1$				&$q-1$	&$-1$	&$-1$	&0				\\
  \hline
	$\chi_2$				&$-r/2$	&$ri/2$	&$-ri/2$	&0				\\
  \hline
	$\chi_3$				&$-r/2$	&$-ri/2$	&$ri/2$	&0				\\
 \hline\hline			
\end{tabular}
\end{center}
\medskip

	In the table below we use the following convention :
	$$
	\left\{
	\begin{aligned}
		&e_{\de,k_0} (\pi_\de) = -\ep_{\de,k_0}(\pi_\de)\,,\\
		&e_{\de,k_0} (\pi_{-\de}) = 0 \,.
	\end{aligned}
	\right.
	$$
	
\begin{center}
	\textbf{Values of signed characters of $\Sz(q)$}
\end{center}
\smallskip

\begin{center}
\begin{tabular}{|c|c|c|c|c|c|c|}
\hline
  		 Characters			&$\si	$	&$\rh$	&$\rh\inv$	&$\pi_0$			&$\pi_+$			&$\pi_-$ 	\\
\hline\hline
 		 $1_G$				&1		&1		&1	 	&1				&1				&1		\\
  \hline
  		 $X_j\,_{(j\in J)}$		&1		&1		&1 		&$\e_{0,j}(\pi_0)$	&0				&0		\\
  \hline
		 $-Y_{+,k}\,_{(k\in K^*_+)}$&-r+1	&1		&1		&0				&$\e_{+,k}(\pi_+)$	&0		\\
  \hline
		 $-Y_{-,l}\,_{(l\in K^*_-)}$	&r+1		&1		 &1		&0				&0				&$\e_{-,l}(\pi_-)$	\\
\hline
  		 $Y_{\de,k_0}$			&$\de r-1$	&$-1$	&$-1$	&0				&$e_{\de,k_0}(\pi_+)$&$e_{\de,k_0}(\pi_-)$ \\
  \hline
  		 $W$					&-r/2		&$ri/2$	&$-ri/2$	&0				&1				&-1		\\
  \hline
  		 $W'$				&-r/2		&$-ri/2$	&$ri/2$	&0				&1				&-1		\\
 \hline\hline
\end{tabular}
\end{center}
%}}
\medskip

	The following theorem follows from Proposition \ref{prop:galoisstable}, the displayed tables and the
	field calculation below.

\begin{theorem}\label{theo:special}
	Let $p = 2$, $G := \Sz(q)$ (where $m\geq1$ and $q = 2^{2m+1}$), $P$ a Sylow $p$-subgroup of $G$,
	$N := N_{\Sz(q)}(P)$.
\begin{enumerate}
	\item
		The sets $\Irr B_pN$ and $\Irr B_pG$ have the same field of values $\BQ_2(\ze_{q-1},i)$.
	\item
		There exists a signed isometry 
		$$
			I : \BZ\Irr(B_pN) \ra \BZ\Irr(B_pG)\,,\,\, \ze \mapsto \ep_\ze\chi_\ze
		$$
		with the following properties
		\begin{enumerate}
			\item
				$I$ is $p$-rational, that is, $I$ commutes with the action of 
				$\Gal(\BQ_2(\ze_{q-1},i)/\BQ_2)$.
			\item
				for all $\ze \in \Irr B_pN$, we have $I(\ze)(1)/\ze(1) \equiv 1 \bmod p\CO$.
		\end{enumerate}
	\item
		Moreover, for every $p$-element $x \in P$ and $\ze \in \Irr B_pN$, we have 
		$\ze(x) \neq 0$ and $I(\ze)(x)/\ze(x) \equiv 1 \bmod p\CO$ (where $\CO$ is the ring
		of integers of $\BQ_2(\ze_{q-1},i)$).
\end{enumerate}
\end{theorem}

\begin{proof}
	(1) needs a short argument, which we give here.
	The irreducible character $X_1$ has value
	$X_1(t_0)=\zeta_{q-1}+\zeta_{q-1}^{-1}$, by the split-torus
	formula in \S5.2.1.
	Its Frobenius stabilizer requires
	$2^d\equiv\pm1\pmod{q-1}$. Since the order of $2$ modulo $q-1$ is the
	odd integer $2m+1$, the minus sign cannot occur. Hence this value generates
	the unramified extension of degree $2m+1$. A value $ri/2$ of $W$ then
	supplies $i$. This proves the claimed equality.
	
	(3)
	The table gives	nonzero source values on $1,\sigma,\rho,\rho^{-1}$, which cover
	the $2$-elements up to conjugacy. The signed target and ordinary source
	values agree exactly at $\rho^{\pm1}$. At $1,\sigma$
	they agree modulo $r\CO\subseteq2\CO$.
	The source values there are odd for the rows $\varphi_a,\chi_1$,
	so division preserves the congruence, and for $\chi_2,\chi_3$ the
	values agree exactly.
\end{proof}

	Finally we prove our main goal.

\begin{theorem}\label{theo:pspecialSz}
	Let $p = 2$, $G := \Sz(q)$ (where $m\geq1$ and $q = 2^{2m+1}$), $P$ a Sylow $p$-subgroup of $G$,
	$N := N_{\Sz(q)}(P)$.
	
	Then the isometry $I$ defined in \ref{def:TheDef}
	is a normalized $2$-rational $[P,P]$-special signed isometry from $B_2N$ to $B_2\Sz(q)$.	
\end{theorem}

\begin{proof}
	Let $Q:=[P,P]$ and $H:=N$.

	By Theorem \ref{theo:special}, we have only to verify Definition~3.9(1)(a)--(b),
	that is, conditions related to the 
	generalized character of $G\times H$ defined by
	$$
		\mu_I := \sum_{\ze \in \Irr(B_pH)} \ep_\ze\chi_\ze \otimes \ze^*\,
	$$
	(where $\ze^*(h) := \ze(h\inv)$), namely :
	\begin{enumerate}
		\item[(a)]
			if $\mu_I(g,h) \neq 0$, then $(g_p,h_p) \in_{G\times H} (Q\times Q)\De(P)$,
		\item[(b)]
			if $(g_p,h_p) \in_{G\times H} (Q\times Q)\De(P)$, then
			$2^{e(P,Q)}\mu_I(g,h)/2^{s_Q(g,h)} \in \CO$.
	\end{enumerate}
	
	For normalization we cite $I(\varphi_0)=1_G$ in Definition \ref{def:TheDef}.
	
\begin{lemma}\label{lem:ePQ}
	We have $e(P,Q) = m$.
\end{lemma}

\begin{proof}[Proof of Lemma \ref{lem:ePQ}]

	For $\nu\in\Irr(P)$, since $Q$ is central in $P$, Schur's lemma gives a unique
	$\xi_\nu\in\Irr(Q)$ such that $\Res^P_Q(\nu) = \nu(1)\xi_\nu$. 
	For each $\xi\in\Irr(Q)$, 
	Frobenius reciprocity gives
	\begin{equation*}
 		\scal{\Ind_Q^P(\xi)}{\nu}_P
		 =\scal{\xi}{\Res^P_Q(\nu)}_Q
		 =\begin{cases}
  			 \nu(1)&\text{ if }\xi=\xi_\nu\,,\\
 			  0&\text{ if }\xi\ne\xi_\nu.
 		 \end{cases}
	\tag{$\nu$}
	\end{equation*}
	The characters over $1_Q$ factor through the abelian group $P/Q$,
	so these are the $q$ linear characters of $P$.

	For a nontrivial $\xi\in\Irr(Q)$, we now show that there are two characters over
	$\xi$, each of degree $r/2$.
	We recall a coordinate model of $P$ and $N$, following
	essentially \cite[\S 2.1--2.2]{DoJo14}
\begin{itemize}
	\item
		The group $P$ may be viewed as the set of
		$(a,b) \in\BF_q\times\BF_q $, with
		$$
			(a,b)(c,d) := (a+c,b+d+ac^r)
		$$
		(see for example \cite[def. 3.1]{BrGrTao11}, or \cite[\S 2.1--2.2.]{DoJo14})\,
	\item
		 the group $A = \BF_q^\times$ acts on $P$ by
		$t\inv (a,b)t := (ta,t^{1+r}b)$,
	\item
		one has $Z(P) = Q=\{(0,b):b\in\BF_q\}$.
\end{itemize}

	Since $r^2=2q$, $1+r$ and $q-1$ are relatively prime : indeed, any common divisor 
	of $1+r$ and $q-1$ would give $1\equiv r^2\equiv 2$ modulo that divisor. 
	
	Hence
	$t\mapsto t^{1+r}$ permutes $\BF_q^{\times}$. In particular,
	$A$ acts regularly on $Q\setminus\{1\}$ and on
	$(P/Q)\setminus\{1\}$. 
	
	It also acts regularly on
	$\Irr(Q)\setminus\{1_Q\}$. Indeed, the nontrivial characters of the
	additive group of $\BF_q$ are parametrized by the nonzero $c$ via
	$b\mapsto(-1)^{\operatorname{Tr}_{\BF_q/\BF_2}(cb)}$, and multiplication
	by $t^{1+r}$ on $b$ acts by multiplication by the same scalar or
	its inverse on $c$, according to the action convention.

	If $\xi_\nu\ne 1_Q$, then the stabilizer of $\nu$ in $A$
	is trivial, because it is contained in the stabilizer of
	$\xi_\nu$. As $P$ is normal, restricting the induced character
	and applying Frobenius reciprocity gives
	$$
	 	\Res^N_P\Ind_P^N(\nu) =\sum_{a\in A}\nu^a
		\,\,\text{ and }\,\,
		 \scal{\Ind_P^N(\nu)}{\Ind_P^N(\nu)}_N
		 =\sum_{a\in A}\scal{\nu}{\nu^a}_P=1.
	$$
	Thus the induced character is irreducible.
	Two irreducible characters of $P$ induce to the same character precisely when
 	they lie in the same $A$-orbit,
	as is seen by restricting the induced characters back to
	$P$. The degree of the induced character is $(q-1)\nu(1)>q-1$,
	because $\nu$ is nonlinear. From the degrees of the irreducibles
	of $N$ (see above, or \cite[\S2]{Eaton08}), the only possibilities are $\chi_2$ and
	$\chi_3$, of degree $(q-1)r/2$. Thus every nonlinear irreducible character of
	$P$ has degree $r/2$. The sum of their squared degrees is $q^2-q$,
	after subtracting the contribution of the $q$ linear characters from
	$|P|$. Each orbit accounts for $(q-1)(r/2)^2$ of this sum, so there
	are $(q^2-q)/((q-1)(r/2)^2)=2$ such orbits. On each orbit the map
	$\nu\mapsto\xi_\nu$ is an equivariant bijection onto the
	nontrivial characters of $Q$, because both sets are regular
	$A$-sets. Write $\nu_{\xi,1},\nu_{\xi,2}$ for the two
	characters over a given nontrivial $\xi$.

	This also gives the columns in the character table of $N$. 
	The irreducible
	character $\chi_1$ is induced from a nontrivial linear character of
	$P/Q$, inflated to $P$, because its $A$-orbit is free and induction
	has degree $q-1$. Its restriction to $P$ is the sum of the nontrivial
	linear characters of $P/Q$, with value $q-1$ on $Q$ and $-1$
	elsewhere. The restrictions of $\chi_2,\chi_3$ to $Q$ are each
	$(r/2)\sum_{\xi\ne 1_Q}\xi$, of value $-r/2$ at $\sigma$. Put
	$z_j=\chi_j(\rho)$ for $j=2,3$. The regular character of $N$
	vanishes at $\rho$, and the linear contributions cancel the
	$\chi_1$-contribution, giving $z_2+z_3=0$. Orthogonality of the
	distinct columns $\rho$ and $\rho^{-1}$ gives $q+z_2^2+z_3^2=0$,
	since the conjugate of a character value at $\rho^{-1}$ equals its
	value at $\rho$. Thus $z_2,z_3$ are $(r/2)i,-(r/2)i$ in some order, and
	we label them as in the character table of $N$.

	Let $Z(P,Q)$ be the lattice of generalized characters of $P$ that
	vanish outside $Q$, and $I(P,Q)$ the lattice generated by the
	$\Ind_Q^P(\xi)$. Define
	$$
		 R :=\sum_{\xi_\nu=1_Q}\nu
		 \,\,\text{ and }\,\,
		 T_\xi :=  \nu_{\xi,1} + \nu_{\xi,2} \,\, (\xi\ne 1_Q).
	$$
	By equality ($\nu$),
	$\Ind_Q^P({1_Q})=R$ and $\Ind_Q^P(\xi) = (r/2)T_\xi$ for
	$\xi\ne 1_Q$. The induction formula gives
	$$
 		\Ind_Q^P(\xi)(x)=
 		\begin{cases}
 			 [P:Q]\xi(x)&\text{for }x\in Q,\\
 			 0		&\text{for }x\in P\setminus Q,
 		\end{cases}
	$$
	since $Q$ is central. Thus the $\Ind_Q^P(\xi)$ form a basis of the
	complex space of class functions supported on $Q$. Indeed, each
	element of $Q$ is a singleton $P$-class and the $\xi$'s form a
	basis of the functions on $Q$. The same space has basis
	$R,T_\xi\ (\xi\ne 1_Q)$. In the irreducible character basis of
	$P$, these vectors have pairwise disjoint supports and all their
	nonzero coefficients are $1$. Consequently, a linear combination
	of these vectors is a generalized character exactly when each scalar
	coefficient is an integer. It follows that
	$$
	\left\{
	\begin{aligned}
		 Z(P,Q)&=\BZ R\oplus\bigoplus_{\xi\ne 1_Q}\BZ T_\xi\,,\\
		 I(P,Q)&=\BZ R\oplus\bigoplus_{\xi\ne 1_Q}(r/2)\BZ T_\xi\,,
	\end{aligned}
	\right.
	\,\,\text{ hence }\,\,Z(P,Q)/I(P,Q) \cong (\BZ/(r/2)\BZ)^{q-1}.
	$$
	By definition $2^{e(P,Q)}$ is the exponent of this quotient.
	Hence $2^{e(P,Q)}=r/2$ and $e(P,Q)=m$.
\end{proof}

	Now we prove (a).
	
	Write $g_2,h_2$ for the $2$-parts
	of $g,h$. The support condition (a) asserts that if
	$$
		 \mu_I(g,h) = \sum_{\zeta\in\Irr(N)} I(\zeta)(g){\zeta(h\inv)}
	$$
	is nonzero, then $(g_2,h_2)$ is $G\times N$-conjugate to an element
	of $(Q\times Q)\Delta(P)$, where $\Delta(P) :=\{(x,x)\mid x\in P\}$.

	The group $P$ centralizes $\sigma$, and for $u\in P$ of order four
	$\langle u\rangle Q$ centralizes $u$. The latter subgroup has
	order $2q$, since $u^2\in Q$ and $u\notin Q$.
	These orders are the full centralizer orders in $G$
	\cite[Table~4.2.2]{Schwabrow16}. Hence
	\begin{equation*}
 		C_G(\sigma)=C_N(\sigma)=P,\qquad	
 		C_G(u)=C_N(u)=\langle u\rangle Q,\qquad|\langle u\rangle Q|=2q.
	\end{equation*}
	These formulas apply up to conjugacy to every nonidentity
	$2$-element in each group. An element of even order is a $2$-element,
	because
	its odd part commutes with its nonidentity $2$-part and lies in the
	latter's $2$-group centralizer. Also, a nonidentity element of odd
	order has a centralizer of odd order (otherwise an involution in its
	centralizer would have that odd-order element in its own centralizer).

	By the character tables of $G$ and $N$, for both
	$u=\rho$ and $u=\rho^{-1}$ we have
	\begin{equation*}
		 I(\zeta)(u)=\zeta(u)\qquad(\forall \zeta\in\Irr(N)).
	\end{equation*}
	Write $x\sim_H y$
	when $x,y$ are conjugate in $H$. 
	
	With $u$ in the first argument,
	substituting the above equality and applying ordinary column
	orthogonality in $N$ gives
	$$
		 \mu_I(u,h)=\sum_{\zeta\in\Irr(N)}\zeta(u){\zeta(h\inv)}
    	       =2q\,{1}_{h\,\sim_N\,u}.
	$$
	
	With $u$ in the second argument, substituting in the dual character factor gives
	\begin{align*}
 		\mu_I(g,u)
		&=\sum_{\zeta\in\Irr(N)} I(\zeta)(g){I(\zeta)(u\inv)}\\
 		&=\sum_{\chi\in\Irr(B_2G)}\chi(g){\chi(u\inv)}
 			 =2q\,{1}_{g\,\sim_G\,u}.
	\end{align*}
	Each product contains the same sign in both
	factors, so the signs cancel.
	The term for the Steinberg character $\St$ is zero at $u$
	and may be included to apply ordinary column orthogonality in $G$.

	If one argument has order four and $\mu_I(g,h)$ is nonzero, these
	identities show that the two arguments can be conjugated independently
	to the same representative $u$. The resulting pair is $(u,u)\in (Q\times Q)\Delta(P)$.
	In every other case with nonzero $\mu_I(g,h)$, the two $2$-parts have order
	at most two. Each can be conjugated into $Q$, giving a pair in
	$Q\times Q\subseteq (Q\times Q)\Delta(P)$. This proves the support condition.
\smallskip

	It remains to prove (b).
	
\begin{lemma}\label{lem:sQgh}
	For $S\in\Syl_2(C_G(g))$ and $T\in\Syl_2(C_N(h))$, recall that
	$$
 		2^{s_Q(g,h)}
		 =\min_{(a,b)\in G\times N}  [S\times T:(S\times T)\cap ((Q\times Q)\Delta(P))^{(a,b)}].
	$$
	Then
	$$
		2^{s_Q(g,h)}=
		\begin{cases}
			q&\text{if }|g|\in\{1,2\}\text{ or }|h|\in\{1,2\},\\
			2&\text{if neither order is }1\text{ or }2    \text{ and at least one is }4,\\
			1&\text{if both have odd order greater than }1.
		\end{cases}
	$$
\end{lemma}

\begin{proof}
	By conjugating $S,T$ separately into $P$ and varying these
	conjugates, we can compute candidate indices by intersecting with
	$(Q\times Q)\Delta(P)$ itself. For such choices write $\overline S:=SQ/Q$ and
	$\overline T:=TQ/Q$. A pair $(x,y)\in P\times P$ belongs to
	$(Q\times Q)\Delta(P)$ exactly when $xQ=yQ$. Under the map
	$S\times T\to\overline S\times\overline T$, the intersection with
	$(Q\times Q)\Delta(P)$ is therefore the preimage of the diagonal copy of
	$\overline S\cap\overline T$, and we have
	\begin{equation*}
 		[S\times T:(S\times T)\cap (Q\times Q)\Delta(P)]
		 =\frac{|\overline S|\,|\overline T|}
  	      {|\overline S\cap\overline T|}.
	      \tag{idx}
	\end{equation*}
	The possible subgroups and image orders for each factor are
	$$
	\begin{array}{l|c|c}
		 \text{Element type}&\text{Sylow $2$-subgroup}&\text{Image order}\\ \hline
		 1\text{ or involution}&P&q\\
		 u\text{ of order four}&\langle u\rangle Q&2\\
		 \text{Nonidentity odd order}&1&1
	\end{array}
	$$
	Here the Sylow subgroups of the centralizers are taken up to
	conjugacy, by description of the centralizers and the odd-centralizer property.
	If one image is full, the intersection in (idx) is the
	smaller image and the index is $q$. If both images are proper and
	at least one has order two, the index can be made $2$. When both have order
	2, conjugate one factor by an element of $A$ so that the two images
	coincide. Such a conjugation exists since $A$ is transitive on the
	nonidentity elements of $P/Q$, and each subgroup of order 2 has
	one nonidentity element. If both images are trivial, the index is $1$.

	To see that these candidate indices are minimal, consider the
	intersection $M=(S\times T)\cap ((Q\times Q)\Delta(P))^{(a,b)}$ for an arbitrary
	$(a,b)$. The kernel of its projection to $T$ is contained in
	$Q^a\times 1$, since $(Q\times Q)\Delta(P)\cap(P\times 1)=Q\times 1$.
	Thus $|M|\leq q|T|$. Projection to $S$ likewise gives
	$|M|\leq q|S|$, so every index is at least
	$\max\{1,|S|/q,|T|/q\}$. This lower bound equals the index attained
	above in each of the three cases. In particular, the minimum is $q$
	if either argument is the identity or an involution, $2$ if neither
	is of this type and at least one has order four, and $1$ otherwise.
\end{proof}

	At $x=1,\sigma$, we have
	\begin{equation*}
		 I(\zeta)(x)\equiv\zeta(x)\pmod{r\CO}
 		\qquad(\forall\zeta\in\Irr(N)).
		\tag{$\equiv$}
	\end{equation*}
	Indeed :
\begin{itemize}
	\item
		For $\varphi_0,\chi_2,\chi_3$ the entries agree exactly. 
	\item
		For $\varphi_a$ matched with $X_j$, the target values are $q^2+1,1$,
		both congruent to $1$ since $r\mid q$. 
	\item
		When $\varphi_a$ is matched with $-Y_{\eta,k}$, its two target values reduce as follows
		(recall that $\eta\in\{\pm 1\}$) :
		$$
 			-(q-\eta r+1)(q-1)\equiv -(1)(-1)=1\pmod{r\CO},\qquad
			 1-\eta r\equiv 1\pmod{r\CO}.
		$$
	\item
		Finally, for $\chi_1$ (recall that $\de\in\{\pm\}$)  the signed image is $Y_{\delta,k_0}$ and
		the two target values reduce to
		$$
			 (q-\delta r+1)(q-1)\equiv q-1\pmod{r\CO},\qquad
			 \delta r-1\equiv -1\equiv q-1\pmod{r\CO}.
		$$
\end{itemize}

	Assume that either $g$ or $h$ is the identity or an involution.
	All character values are algebraic integers, so we may substitute
	($\equiv$) term by term :
\begin{itemize}
	\item
		If $g\sim_G x$ with $x=1$ or $\sigma$,
		$$
			 \mu_I(g,h)\equiv
			 \sum_{\zeta\in\Irr(N)}\zeta(x){\zeta(h\inv)}
			 =|C_N(x)|\,\mathbf{1}_{h\,\sim_N\, x}\pmod{r\CO}.
		$$
	\item
		If $h\sim_N x$ with $x=1$ or $\sigma$, the entries at $x$
		are real integers, so ($\equiv)$ also holds for the values
		in the dual factor. 	
		Cancelling the signs as before gives
		\begin{align*}
 			\mu_I(g,h)
			 &\equiv\sum_{\zeta\in\Irr(N)}I(\zeta)(g){I(\zeta)(x\inv)}
			 =\sum_{\chi\in\Irr(B)}\chi(g){\chi(x\inv)}
			 \pmod{r\CO},\displaybreak[0]\\
			 &\text{with }\,
			 \sum_{\chi\in\Irr(B_2G)}\chi(g){\chi(x\inv)}
			 =|C_G(x)|\,\mathbf{1}_{g\,\sim_G\, x}-\St(g){\St(x\inv)}.
		\end{align*}
		In the last identity column orthogonality uses the complete character
		table, so the omitted Steinberg contribution is subtracted. Here
		$\St(1)=q^2$ and $\St(\sigma)=0$, so that contribution is in
		$r\CO$ in either case. 
\end{itemize}
	The centralizer orders appearing in both
	calculations are multiples of $q^2$, since their Sylow
	$2$-subgroup is $P$. 
	
	Whenever
	one of the two centralizer images is full, we obtain 
	$\mu_I(g,h)\in r\CO$. Since $(r/2)r=q$, this gives
	$$
		 2^{e(P,Q)}\mu_I(g,h)=(r/2)\mu_I(g,h)\in q\CO
 		=2^{s_Q(g,h)}\CO.
	$$
	
	When both images are proper, $2^{s_Q(g,h)}$ divides $2^m$, and
	$\mu_I(g,h)$ is integral as a sum of products of character values.

	Combining the two cases gives
	$$
		 \frac{2^{e(P,Q)}\mu_I(g,h)}{2^{s_Q(g,h)}}\in\CO
 		\qquad(g\in G,\ h\in N).
	$$
	In particular this holds whenever $(g_2,h_2)$ is conjugate into $(Q\times Q)\De(P)$,
	as required for the $Q$-special divisibility condition.
\end{proof}	

\virage	
	The following values show that separation fails on pairs with one identity argument.
	
	Let $G := \Sz(q)$ for $q=8$, and let $N$ be the normalizer of a Sylow 2-subgroup
	of $G$, a group of order $q^2(q-1) = 64\times 7$.
	For an involution $\sigma$, one has
	$$
		 \mu_I(\sigma,1_N)=-96,\qquad \mu_I(1_G,\sigma)=672.
	$$
	Consequently $I$ does not satisfy the separation property. For every
	order-four element $u\in P\setminus Q$, however, $\mu_I(u,1_N)=\mu_I(1_G,u)=0$.
	
\section{The principal $3$-block of $^{2}G_2(q)$ and the normalizer of a Sylow 3-subgroup}

	Let $m\geq 1$ be an integer and let $G := ^2G_2(q)$ where $q := 3^{2m+1}$, the 
	Ree group of order $q^3(q^3+1)(q-1)$.
	Let $P$ be a Sylow $3$-subgroup of $G$, which has order $q^3$. 
	Write $Q=[P,P]$, $Z=Z(P)$, and $A=P/Q$.
	Let $H :=N_G(P)$, a group of order $q^3(q-1)$.
	
	In the following computations, we shall set 
	$$
		t=3^m\,,\,\text{ so }\, q=3t^2\,,\text{ as well as }\,s := 3t = 3^{m+1}\,.
	$$

\subsection{Structure of Sylow $3$-subgroups and computation of $e(P,Q)$ and $s_Q(g,h)$}\hfill
\smallskip

	We use the Ree coordinates of \cite[\S2]{BroSchw17}. 
	
	Let $\sigma$ act on
	$\BF_q$ by $a^\sigma := a^{3^{m+1}}$, so $\si$ is the $(m+1)$-fold iterate of the
	cube map. Since $a^{3^{2m+1}}=a$, we have $a^{\sigma^2}=a^3$
	since $3^{2m+2} = 3\cdot 3^{2m+1}$.
	Thus the fixed
	field of $\sigma$ is $\BF_3$, since a $\si$-fixed element is also fixed by the cube map 
	and $\si$ fixes every element of $\BF_3$.
	
	In a field monomial we write, for example,
	$a^{\sigma+2}=a^\sigma a^2$. 
	
	The elements $x(a,b,c)$ of $P$, with
	$a,b,c\in\BF_q$, multiply as
\begin{equation}
	x(a,b,c)x(d,e,f) 
 	=x(a+d, b+e-ad^\sigma, c+f-db+ad^{\sigma+1}-a^2d^\sigma).
	\tag{product}
\end{equation}
	The normalizer is $H = P\rtimes\{h(w):w\in\BF_q^\times\}$, with action
\begin{equation}
	 h(w)x(a,b,c)h(w)^{-1} = x(w^{2-\sigma}a,w^{\sigma-1}b,wc).
	\tag{action}
\end{equation}
	Here the complement acts by all nonzero scalars on the first
	coordinate. Indeed, with $s=3^{m+1}$ one has $s^2\equiv 3\pmod{q-1}$,
	so $(2-s)(2+s)\equiv1\pmod{q-1}$. Also
	$\gcd(s-1,q-1)=2$, since $\gcd(m+1,2m+1)=1$.

\begin{lemma}\label{lem:ZandQ}\hfill
\begin{enumerate}
	\item
		We have $Z \cong (\BF_q,+)$,
	\item
		 $Z$ is contained in the derived group $Q$ which is abelian and has order $q^2$,
	\item
		$P/Q \cong (\BF_q,+)$.
	\item
		Moreover, $Q$ consists of all elements of $P$ of order dividing $3$, while all
		the elements of $P\setminus Q$ have order $9$.
\end{enumerate}
\end{lemma}

\begin{proof}
	Let 
	$$
		Z_0:=\{x(0,0,c)\}_{c\in \BF_q}\,\,\text{ and }\,\,Q_0:=\{x(0,b,c)\}_{b,c\in \BF_q}
		\,.
	$$
	We shall prove that $Z_0=Z$ and $Q_0 = Q$.
	
	Equation~(product)
	shows that $Q_0$ is abelian, $Z_0$ is central, and
	$$
		x(a,b,c)x(0,u,v)=x(0,u,v)x(a,b,c)x(0,0,au).
	$$
	It follows that $Z_0=Z$ and $Z\leq [P,P]\leq Q_0$. Modulo $Z$, the
	commutator $[x,y] = xyx^{-1}y^{-1}$
	of elements with first coordinates $a,d$ has second
	coordinate $da^\sigma-ad^\sigma$ .
	Let $\ze_3$ be a primitive cube root of unity in characteristic zero.
	For $b\in\BF_q$,
	define $\lambda_b(x(0,u,v))=\ze_3^{\Tr(bu)}$, where the trace is from
	$\BF_q$ to $\BF_3$. These are precisely the linear characters of $Q_0$
	trivial on $Z$. For $b\ne0$, the alternating form on the additive group
	of $\BF_q$ given by
\begin{equation*}
 	 B_b(a,d)=\Tr\bigl(b(da^\sigma-ad^\sigma)\bigr)
\end{equation*}
	has radical of order $3$. In fact, invariance of the trace under
	$\sigma$ and nondegeneracy of the trace pairing give
\begin{equation*}
	 a\in\operatorname{rad}(B_b)
	 \iff b a^\sigma=(ba)^{\sigma^{-1}}
	 \iff a=0\text{ or }a^2=b/b^\sigma.
	 \tag{radical}
\end{equation*}
	The ratio $b/b^\sigma=b^{1-s}$ is a square in $\BF_q^\times$,
	and  its two square roots and zero
	are precisely the three elements of the radical.
	Since $q>3$, no nontrivial $\lambda_b$ annihilates every commutator.
	The trace pairing now gives $[P,P]/Z=Q_0/Z$, so $Q=Q_0$ and
	$P/Q\cong(\BF_q,+)$. Cubing using (product) gives
	$x(a,b,c)^3=x(0,0,-a^{\sigma+2})$. Thus $Q$ consists of the elements of
	order dividing $3$, and the elements of $P\setminus Q$ have order $9$.
\end{proof}

\begin{lemma}\label{lem:e(PQ)}
	We have $e(P,Q) = m$.
\end{lemma}

\begin{proof}
	To compute $e(P,Q)$, first take $b\ne0$ and let $\theta\in\Irr(P)$ lie
	above $\lambda_b$. The character $\lambda_b$ is $P$-invariant, so $Q$
	acts by the scalars $\lambda_b$ and $Z$ acts trivially in a
	representation affording $\theta$. If $x$ has first coordinate $a$,
	conjugating its matrix by the matrix of an element with first
	coordinate $d$ multiplies it by the scalar $\ze_3^{-B_b(a,d)}$.
	When $a$ lies outside the radical, some such scalar is different from
	$1$, so $\theta(x)=0$. When $a$ lies in the radical, the matrix of $x$
	commutes with the representation and is scalar by Schur's lemma. Its
	trace then has absolute value $\theta(1)$. Row orthogonality gives
	$$
		1=\frac{3|Q|}{|P|}\theta(1)^2\,,\,
		\text{ hence }\,\,
		\theta(1)=\sqrt{q/3}=t.
	$$
	By Frobenius reciprocity,
	$\Ind_Q^P\lambda_b=t\sum_{\theta\,\mathrm{above}\,\lambda_b}\theta$.
	For $1_Q$, the induced character is the sum of the linears of $P/Q$.
	If a linear character $\lambda$ of $Q$ is nontrivial on $Z$, its inertia
	group in $P$ is $Q$, by the commutator $x(0,0,au)$ above. In that case
	$\Ind_Q^P\lambda$ is irreducible. Indeed, its restriction to $Q$ is the
	sum of the distinct $P/Q$-conjugates of $\lambda$, so its norm is $1$
	by reciprocity.

	Taking one $\lambda$ from each $P$-orbit in $\Irr(Q)$ yields induced
	characters with disjoint supports in the irreducible basis, by Clifford
	theory. They span the rational vector space of rational linear
	combinations of irreducible characters supported on $Q$ as class
	functions. For any such function $f$, the identity
	$\Ind_Q^P\Res_Q^P f=[P:Q]f$ proves the spanning assertion. The primitive
	generator on each of the disjoint supports is the sum of the
	irreducibles there. Consequently $Z(P,Q)/I(P,Q)$ is a direct sum of
	cyclic groups with orders the coefficients computed above, namely $1$
	and $t$. Nonzero $b$ exist, so its exponent is $t$ and $e(P,Q)=m$.
\end{proof}
\smallskip

\begin{lemma}\label{lem:ti}
	The Sylow $3$-subgroups of $G$ are T.I.
\end{lemma}

\begin{proof}
	Ward's class data give $|G|=q^3(q^3+1)(q-1)$ and six classes of
	nonidentity $3$-elements \cite[pp.~85--88]{Ward66}. Their centralizer
	orders are $q^3$ for the class $X$ of $Z\setminus\{1\}$, $2q^2$ for
	each of the two classes of $Q\setminus Z$, and $3q$ for each of the
	three classes of order $9$. The transitivity on $Z\setminus\{1\}$ also
	follows from (action). We also write $X$ for a common
	representative in $Z\setminus\{1\}$. The number of nonidentity
	$3$-elements is
	$$
		 |G|\left(\frac{1}{q^3}+\frac{2}{2q^2}+\frac{3}{3q}\right)
		 =(q^3+1)(q^3-1)=[G:H](|P|-1).
	$$
	Every nonidentity $3$-element therefore belongs to a unique Sylow
	$3$-subgroup. Any conjugation taking a nontrivial subgroup of $P$ into
	$P$ normalizes $P$. This proves that $H$ controls $3$-fusion, and also
	that $C_G(x)\leq H$ for $1\ne x\in P$.
\end{proof}

\begin{lemma}\label{lem:compuofindices}\hfill
\begin{enumerate}
	\item
		If both $g$ and $h$ have order $9$, then $s_Q(g,h)\leq 1$.	
	\item
		Suppose both $3$-parts of $g$ and $h$ can be conjugated into $Q$ and 
		neither element is the identity or belongs to the class of
 		$X$ in its respective group. Then $s_Q(g,h)=0$.
	\item
		In all cases $s_Q(g,h)\leq 2m+1$.
\end{enumerate}
\end{lemma}

\begin{proof}
	The group $(Q\times Q)\Delta(P)$ consists of pairs in $P\times P$ with equal image in $P/Q$.
	By fusion control, an element of $P\setminus Q$ has no conjugate in
	$Q$. The action of $H$ on $P/Q$ is transitive on nonzero vectors, by
	(action). Thus $(g_3,h_3)$ is conjugate into ($Q\times Q)\Delta(P)$ exactly when
	both $3$-parts can be conjugated into $Q$, or both have order $9$. 
	Let $L\in\{G,H\}$.
	An element $y$ whose $3$-part has order $9$ has
	order $9$ itself. To see this, since
	$y\in C_L(y_3)\leq H$ by Lemma \ref{lem:ti}, place $y_3$ in $P$ and hence $y$ in $H$.
	The $3'$-part of $y$ centralizes $y_3$ and must act trivially on its
	nonzero image in $P/Q$. The scalar action of $H/P$ is faithful, so
	this $3'$-part lies in $P$ and is trivial. Similarly, when $y_3$ is in
	$X$, $y$ is in $X$ because (action) and fusion control give
	$C_G(x)=C_H(x)=P$ for $x\in Z\setminus\{1\}$.

	For computing the indices, conjugate the two Sylow centralizers
	independently into $P$, and denote their images in $A=P/Q$ by $S_0$
	and $T_0$. The index for this choice obtained for the chosen
	conjugates is
	\begin{equation}
		 \bigl|(S_0\times T_0):\{(a,a):a\in S_0\cap T_0\}\bigr|
		 =|S_0+T_0|.
	\tag{index}
	\end{equation}
	We will use the following bounds.
\begin{enumerate}
	\item
		If both elements have order $9$, then $s_Q(g,h)\leq 1$.
		In fact, for $y=x(a,b,c)$ with $a\ne0$, the second coordinate in
		(product) shows that a commuting element of $P$ with first
		coordinate $d$ satisfies $da^\sigma=ad^\sigma$. Thus the image of
		$C_P(y)$ in $A$ is $a\BF_3$, since this is the set of possible first
		coordinates and the powers of $y$ realize them. The Sylow centralizer
		in either group is $C_P(y)$ because $C_G(y)\leq H$ and $P\lhd H$.
		Conjugate so that the two lines in $A$ coincide and apply
	(index).
	\item
		 Suppose both $3$-parts can be conjugated into $Q$ and neither
		element lies in the identity class or $X$. Then $s_Q(g,h)=0$. For an
		element with nontrivial $3$-part, put that part in $Q\setminus Z$.
		Its centralizer in $P$ is $Q$ by the commutator $x(0,0,au)$, so the
		Sylow centralizer of the element lies in $Q$. For a nonidentity
		$3'$-element $y$, take a Sylow centralizer $S$ and, if $S\ne1$, place
		it in $P$. The element $y$ centralizes some $1\ne x\in S$, hence lies
		in $H$. Its image in $H/P$ is nontrivial and acts on $A$ by a
		nonidentity scalar. Since $y$ centralizes $S$, the image of $S$ in $A$
		is zero. Equation~(index) now gives the assertion.
	\item 
		In all cases $s_Q(g,h)\leq 2m+1$, by conjugating both Sylow
		centralizers into $P$ and using $|S_0+T_0|\leq|A|=q$.
\end{enumerate}
\end{proof}

\subsection{Character tables}\hfill
\smallskip

\begin{proposition}\label{prop:tables}
	Tables~1 and~2 below give the needed columns.
\end{proposition}

\begin{proof}
	The ordinary irreducibles of the principal $3$-blocks of $H$ and $G$ are
	$\Irr(H)$ and $\Irr(G)\setminus\{\mathrm{St}\}$, respectively, 
	where the Steinberg character $\St=\xi_3$ has degree $q^3$ 
	\cite[Introduction and \S3]{BroSchw17}.
	Here $H$ is solvable with $O_{3'}(H)=1$. A normal $3'$-subgroup of
	$H$ centralizes $P$, as the commutator lies in the intersection, and
	the faithful scalar action on $A$ forces it into $P$. The usual
	one-block criterion for solvable groups now applies as in
	\cite[Introduction]{BroSchw17}. The block assertion for $G$ is also
	\cite[Proposition~6.2(b)]{BlauMich90}.

	Put $a_q:=q^2-q+1$ and $u_\pm:=q+1\pm3t$. In the two tables below,
	the final column is a tuple on the three classes of order $9$, and
	$$
		 \mathbf 1=(1,1,1),\qquad
 		v_+:=(1,\ze_3,\ze_3^{-1}),\qquad v_-:=(1,\ze_3^{-1},\zeta_3).
	$$
	Choose representatives of the three order-nine classes in $P$
	and use the same order in both tables. Lemma \ref{lem:ti} identifies
	the $G$- and $H$-fusion on $P$. Start with $Y$, the
	inverse-stable order-nine class, and then choose the order of the
	two classes interchanged by inversion. Choose the superscripts
	$\tau$ from the resulting tuples. Enumerate the two characters
	with tuple $tv_+$ as $\mu_1^+,\mu_2^+$, and put
	$\mu_j^-=(\mu_j^+)^*$ for $j=1,2$.
	In the row $U_\pm^\tau$, the subscript denotes a
	choice of degree and $\tau\in\{+,-\}$ denotes the choice of $v_\tau$.
	The same convention for $\tau$ applies to the other pairs. We write
	$\eta_\ell,\eta'_\ell$ for Ward's families $\eta_t,\eta'_t$.
\smallskip
	
\begin{table}[htbp]
\caption{The columns of Ward's table used here}
\centering
\begin{tabular}{@{}lrrc@{}}
\toprule
	$G$-characters & Degree & Value at $X$ & Order-$9$ values \\
\midrule
	$\xi_1$ & $1$ & $1$ & $\mathbf 1$ \\
	$\xi_2$ & $a_q$ & $1-q$ & $\mathbf 1$ \\
	$\eta_r,\eta'_r$ & $q^3+1$ & $1$ & $\mathbf 1$ \\
	$\eta_\ell,\eta'_\ell$ & $(q-1)a_q$ & $2q-1$ & $-\mathbf 1$ \\
	$\eta_i^{\mp}$ & $(q^2-1)u_\pm$ & $-u_\pm$ & $-\mathbf 1$ \\
	$\xi_4$ & $qa_q$ & $q$ & $0$ \\
	$U_+^\tau\ (\xi_5,\xi_7)$ & $t(q-1)u_+/2$ & $-(q+t)/2$ & $t v_\tau$ \\
	$U_-^\tau\ (\xi_6,\xi_8)$ & $t(q-1)u_-/2$ & $(q-t)/2$ & $t v_\tau$ \\
	$V^\tau\ (\xi_9,\xi_{10})$ & $t(q^2-1)$ & $-t$ & $-t v_\tau$ \\
	$\St=\xi_3$ & $q^3$ & $0$ & $0$ \\
\bottomrule
\end{tabular}
\end{table}
\begin{table}[htbp]
\caption{The corresponding normalizer columns}
\centering
\begin{tabular}{@{}lrrc@{}}
\toprule
	$H$-characters & Degree & Value at $X$ & Order-$9$ values \\
\midrule
	$\alpha_j$ ($0\le j\le q-2$) & $1$ & $1$ & $\mathbf 1$ \\
	$\lambda$ & $q-1$ & $q-1$ & $-\mathbf 1$ \\
	$\psi$ & $q(q-1)$ & $-q$ & $0$ \\
	$\mu_j^\tau$ ($j=1,2$) & $t(q-1)/2$ & $t(q-1)/2$ & $t v_\tau$ \\
	$\kappa^\tau$ & $t(q-1)$ & $t(q-1)$ & $-t v_\tau$ \\
\bottomrule
\end{tabular}
\end{table}

	The entries in Table 1 are from Ward
	\cite[pp.~85--88]{Ward66}. For the normalizer, see
	\cite[p.~173]{Waall79}, \cite[p.~88]{LandrockMichler80} and the table in the
	preprint of \cite[arXiv:1607.02000v2, Table~2, p.~9]{BroSchw17}.  
	In \cite[Theorem~2.6]{BroSchw17}, the
	$\kappa^\pm$ pair is denoted by $\chi,\overline{\chi}$.
	The order-nine entries are $\varepsilon t v_\tau$ for the
	$\kappa^\tau$ rows and $-\varepsilon t v_\tau$ for the
	$\mu_j^\tau$ rows. The choice $\varepsilon=-1$ gives the
	signs in Table~2.  It agrees with the comparison in
	\cite[Table~3 and Proposition~4.4]{Malle25}. It can also be checked from
	(radical), as follows.

	For a normalizer character $\mu=\mu_j^\tau$, its degree equals its
	value at $X$, so $Z$ is in its kernel. The $Q$-weights form one
	$H$-orbit. The trivial weight would make $\mu$ a character of $H/Q$.
	The latter group has $q-1$ linear characters and one character of
	degree $q-1$. Indeed, induction from any nontrivial linear character
	of $P/Q$ gives an irreducible of degree $q-1$ because its inertia
	group is $P/Q$, and the squares of these degrees sum to $q(q-1)$.
	Thus the orbit for $\mu$ consists of nontrivial $\lambda_b$. By
	(action) and $\gcd(s-1,q-1)=2$, the two such orbits are the
	two square classes of $b\in\BF_q^\times$. Each weight space in $\mu$
	has dimension $t$, the degree divided by the orbit size $(q-1)/2$.
	Since $P$ fixes $\lambda_b$, this space is $P$-stable and irreducible
	by the degree calculation above.

	Fix $x(a,\cdot,\cdot)$ of order $9$. For this $a\ne0$, the nonzero
	$b$ with $a\in\operatorname{rad}(B_b)$ are the two solutions of
	$b^{s-1}=a^{-2}$, where 
	 $a^{-2}$ is a square. Thus the image of
	$b\mapsto b^{s-1}$ is the square subgroup of $\BF_q^\times$, since
	$\gcd(s-1,q-1)=2$. It follows that the two solutions differ by the
	nontrivial element of the kernel, $-1$,
	and lie in distinct square
	classes, since $q\equiv3\pmod4$. Exactly one weight of $\mu$ contributes
	to its value there, and on that weight space the matrix is scalar
	with cube $1$ because $x(a,\cdot,\cdot)^3\in Z$. Hence the value is
	$t$ times a cube root of unity. In particular, the real entry
	$-\varepsilon t$ at $Y$ must be $t$, giving $\varepsilon=-1$.
\end{proof}

\begin{lemma}\label{lem:equivariance}
	There is a $\Gal(\BQ_3(\ze_{|G|})/\BQ_3)$-equivariant
	bijection
	$\beta\colon\Irr_{3'}(H)\iso\Irr_{3'}(G)$ 
	such that $\beta(\alpha_0)=\xi_1$ and $\beta(\lambda)=\xi_2$.
\end{lemma}
	
\begin{proof}
	Johansson's
	equivariant McKay correspondence supplies a $\Gal(\BQ_3(\ze_{|G|})/\BQ_3)$-equi\-variant
	bijection
	$\beta_0\colon\Irr_{3'}(H)\iso\Irr_{3'}(G)$ \cite[Proposition~3.4 and Theorem~3.8]{Johansson22}.
	To check the form of equivariance used here, every element of
	$\Gal(\BQ_3(\ze_{|G|})/\BQ_3)$ acts on roots of order prime to $3$ dividing $|G|$ by a
	single power of cubing. This is the unramified part of the local
	cyclotomic extension. Its exponent on the $3$-power roots is a unit
	modulo $|G|_3$. Choose a $3$-adic unit lifting that exponent, and use
	the chosen power of $3$ at every prime other than $3$ to define an
	element of $\Gal(\BQ^{\mathrm{ab}}/\BQ)\cong\widehat{\BZ}^{\,\times}$.
	It lies in Johansson's Galois group and induces the given action on
	the character values.

	The characters $\alpha_0=1_H,\lambda,\xi_1,\xi_2$ are rational-valued.
	Modify $\beta_0$ by permutations of fixed points in the target to obtain
	$\be$ such that
	$\beta(\alpha_0)=\xi_1$ and $\beta(\lambda)=\xi_2$. Explicitly, first swap
	the image of $\alpha_0$ with $\xi_1$, then swap the resulting image of
	$\lambda$ with $\xi_2$, omitting a swap when its two entries agree.
	Both swaps commute with $\Gal(\BQ_3(\ze_{|G|})/\BQ_3)$. 
	The remaining $\alpha_j$ are thereby
	matched with the $\eta$ families in Ward's table above.
\end{proof}

\begin{definition}\label{def:Iree}
	The map $I$ is defined on the ordinary irreducible basis of the principal block by
	$$
	\begin{aligned}
	 	&I(\lambda) =-\xi_2\,\,, 			I(\psi)=-\xi_4\,,			\\
		&I(\mu_1^\tau) =U_+^\tau\,\,, 		I(\mu_2^\tau)	=U_-^\tau\,,\\
 		&I(\kappa^\tau)	=V^\tau\,,	\\
		&I(\alpha_j)=\ep_j\beta(\alpha_j)	\text{ where }\ep_j=
				\begin{cases}
 					+1 \text{ if }\beta(\alpha_j)\in\{\xi_1\}\cup\{\eta_r,\eta'_r\}\,,\\
 					-1 \text{ if }\beta(\alpha_j)\in\{\eta_\ell,\eta'_\ell,\eta_i^\pm\}\,.
				 \end{cases}
	\end{aligned}
	$$
\end{definition}

	The family notation includes all indices of each
	displayed type. 

\begin{theorem}\label{theo:IspecialRee}
	The signed isometry $I$ is a normalized $3$-rational $Q$-special isometry.
\end{theorem}

\begin{proof}
	It is normalized since $\beta(\alpha_0)=\xi_1$ and the sign of $\xi_1$ is positive.

	We check the degree congruence, local Galois equivariance,
	support and divisibility.
\smallskip

\emph{Signed degrees and local Galois action}
\smallskip

	For a linear $\alpha_j$, the signed degree is $1$ modulo $3$.
	The degree of each positive target for an $\alpha_j$ is
	$1$ modulo $3$, and that of each negative target is
	$-1$ modulo $3$, by Table 1
	\cite[arXiv:1607.02000v2, Table~8, p.~22]{BroSchw17}.
	
	The signed degree ratios for $\lambda,\psi$ are both $-a_q/(q-1)$.
	Those for $\mu_1^\tau,\mu_2^\tau,\kappa^\tau$ are respectively
	$u_+,u_-,q+1$. Each of these ratios is $1$ modulo $3\CO$. This proves
	condition~(2).

	For the $3'$-degree characters, $\beta$ is $\Gal(\BQ_3(\ze_{|G|})/\BQ_3)$-equivariant and
	the signs of the $\alpha_j$ depend only on the target degree modulo $3$.
	The characters $\psi,\xi_4$ are rational-valued. The three remaining
	pairs on each side have all their values in $\BQ(\ze_3)$, as is
	seen in the same full character tables. Complex conjugation interchanges
	the two entries of each pair, as witnessed by their order-$9$ tuples.
	The maps on these pairs preserve their two labels $\tau$, so commute
	with the restriction of $\Gal(\BQ_3(\ze_{|G|})/\BQ_3)$ to $\BQ(\ze_3)$. 
	Thus $I$ is $3$-rational.
\smallskip

\emph{Support}
\smallskip

	Let $\mu_I(g,h)=\sum_{\zeta\in\Irr(H)}I(\zeta)(g)\zeta(h^{-1})$.
	Tables for $G$ and $H$ above, with the signs in
	\ref{def:Iree}, give equality of the three order-$9$ columns
	entry by entry in the matched bases. If $g$ has order $9$, then
	$\mu_I(g,h)$ is the full column scalar product in $H$ of the matched
	order-$9$ column with the column of $h$. It vanishes when $h$ has
	another order. If $h$ has order $9$, we can instead compute the column
	scalar product in $G$, since $\St$ vanishes at the matched order-$9$
	column. This vanishes when $g$ has another order. By the description of
	$(Q\times Q)\Delta(P)$ above, this is condition~(1)(a).
\smallskip

\emph{Integrality}
\smallskip

	Every value of $\mu_I$ lies in $\CO$. If both elements have order $9$,
	we have $s_Q(g,h)\leq1\leq e(P,Q)$. If both $3$-parts can be conjugated
	into $Q$ and neither element lies in the identity class or $X$, then
	$s_Q(g,h)=0$. These two cases immediately give (1)(b).

	For the remaining allowed pairs, $s_Q(g,h)\leq2m+1$ and $e(P,Q)=m$.
	We therefore need divisibility by at most $3^{m+1}=3t$. For each
	$x\in\{1,X\}$ the signed $G$ column and the $H$ column are congruent
	entry by entry modulo $3t\CO$. For completeness, in the order of the
	rows in \ref{def:Iree} the signed $G$ value minus the $H$ value is
	given by
\begin{equation*}
\begin{array}{@{}lcc@{}}
\toprule
	H\text{-character or target for }\alpha_j & 1 & X\\
\midrule
	\lambda & -q^2 & 0\\
	\psi & -q^3 & 0\\
	\mu_1^\tau & q(q-1)(t+1)/2 & -q(1+t)/2\\
	\mu_2^\tau & q(q-1)(t-1)/2 & q(1-t)/2\\
	\kappa^\tau & tq(q-1) & -tq\\
	\xi_1 & 0 & 0\\
	\eta_r,\eta'_r & q^3 & 0\\
	\eta_\ell,\eta'_\ell & -q(q^2-2q+2) & -2q\\
	\eta_i^{\mp} & q\pm3t-q^2u_\pm & q\pm3t\\
\bottomrule
\end{array}
\end{equation*}
	All entries are in $3t\CO$, since $q=3t^2$ and $2$ is a unit.

	If $g$ is conjugate in $G$
	to $x\in\{1,X\}$, replace the signed $G$ column of $x$
	by the $H$ column modulo $3t\CO$. The resulting sum is a full column
	scalar product in $H$. It is $0$ if $h$ is not
	$H$-conjugate to $x$, and
	$|C_H(x)|$ otherwise, divisible by $3t$ since the two centralizer
	orders are $q^3(q-1)$ and $q^3$. 
	
	If $h$ is $H$-conjugate to $x\in\{1,X\}$, replace
	the $H$ column at $h^{-1}$ by the signed $G$ column
	at $x^{-1}$ modulo $3t\CO$. Here $X^{-1}$ belongs to
	the class of $X$, so the table applies to both inverse columns.
	Thus
	$$
		  \mu_I(g,h)
  		 \equiv \sum_{\zeta\in\Irr(H)} I(\zeta)(g) I(\zeta)(x^{-1})
   		=\sum_{\chi\in\Irr(B_3(G))}\chi(g)\chi(x^{-1})
    		\pmod{3t\CO}.
	$$
	The two signs in each product cancel. 
	The full scalar product is zero unless $g$ is $G$-conjugate to $x$, when it equals
	$|C_G(x)|\in\{|G|,q^3\}$. Adding and subtracting the
	Steinberg term gives the full $G$-column scalar product minus
	$\mathrm{St}(g)\mathrm{St}(x^{-1})$.
 	The full scalar product is divisible by $3t$
	by orthogonality and the centralizer orders $|G|$ and $q^3$. Its
	Steinberg term lies in $3t\CO$ as well, since $\St(1)=q^3$ and
	$\St(X)=0$. Thus $\mu_I(g,h)\in3t\CO$ in every remaining case.
	It follows that $3^{e(P,Q)-s_Q(g,h)}\mu_I(g,h)\in\CO$ whenever
	$(g_3,h_3)$ is conjugate into $(Q\times Q)\Delta(P)$. This proves (1)(b) and completes
	the construction.
\end{proof}

\section{An unusual case : $p=3$, $G = \fA_{11}$, $H=\fS_9$}

	We shall prove that, for $Q$ the derived subgroup of a Sylow $3$-subgroup $P$
	of $\fS_9$, there exists a normalized $3$-rational $Q$-special signed isometry from $B_3\fS_{9}$
	to $B_3\fA_{11}$.

\subsection{Description of $P$ and $Q$}\hfill
\smallskip

	Write $F=\{10,11\}$. The embedding sends $h\in \fS_9$ to
	$h(10\,11)^{(1-\operatorname{sgn}(h))/2}$. Its image is the 
	setwise stabilizer of $F$ in $A_{11}$.
	Construct $P$ using three disjoint triples on the first nine points. Let
	$V\cong (C_3)^3$ be generated by the three cycles within the triples,
	and let $\tau$ of order $3$ cyclically permute the triples, respecting
	the positions within them. Then $P=V\rtimes\langle\tau\rangle$ has
	order $3^4$, which is the $3$-part of both $9!$ and $11!/2$.

\begin{lemma}\label{lem:fusion}
	The group $H=\fS_9$ controls the $3$-fusion in $G=\fA_{11}$.
\end{lemma}

\begin{proof}
	To verify fusion control, let $U\leq P$ and suppose $gUg^{-1}\leq P$
	for $g\in G$. The two sets $g(F)$ and $F$ consist of points fixed by
	$gUg^{-1}$. A permutation of its fixed points can send $g(F)$ to $F$.
	Extend it by the identity on the other points. If it is odd,
	compose it on the left with $(10\,11)$ to obtain an even permutation
	$c$. Then $c$ centralizes $gUg^{-1}$, and $cg\in H$ induces the
	same conjugation on $U$ as $g$. This proves control of the full
	$3$-fusion category.
\end{proof}

\begin{remark}
	For $p$ any odd prime, one can prove that $\fS_{p^2}$ 
	(embedded in $\fA_{p^2+2}$ by using the sign to determine its action on the two
	reserved points) controls $p$-fusion in $\fA_{p^2+2}$.
\end{remark}

	Identify $V$ with $\BF_3^3$ additively. The image $(\tau-1)V$ has
	dimension two and consists of the vectors of coordinate sum zero,
	since the fixed space of $\tau$ is the diagonal line. As both $V$
	and $P/V$ are abelian, we get
	$$
		 Q=(\tau-1)V=\{(a,b,c):a+b+c=0\},\qquad P/Q\cong C_3^2.
	$$
	The rank of $\tau-1$ on $Q$ is one. Its image is the diagonal line
	$Z=\{(a,a,a):a\in\BF_3\}$, as is seen by applying it to $(1,-1,0)$.
	Thus the three $\tau$-fixed linear characters of $Q$ are the
	characters trivial on $Z$.

\begin{proposition}\label{prop:eA11S9}
	We have
	$$
		Z(P,Q)/I(P,Q)\cong C_3^2\,\,\text{ and }\,\,e(P,Q)=1\,.
	$$
\end{proposition}

\begin{proof}
	For a linear character $\nu$ of $Q$, its three extensions to $V$
	are precisely the constituents of $\Ind_Q^V\nu$, each with
	multiplicity one. There are three induction cases.
	\begin{itemize}
		\item 
			For $\nu=1_Q$, $\Ind_Q^P\nu$ is the inflated regular
			character of the abelian group $P/Q$, so all coefficients are one.
		\item 
			For $\nu\ne1_Q$ fixed by $\tau$, none of its extensions to $V$
			is $\tau$-fixed, since a fixed linear character of $V$ is trivial
			on $(\tau-1)V=Q$. The three extensions thus form one orbit and
			induce the same irreducible character of $P$. Consequently
			$\Ind_Q^P\nu$ is three times that character.
		\item 
			For $\nu$ moved by $\tau$, the three extensions have distinct
			$\tau$-orbits, since a nontrivial power of $\tau$ changes their restrictions
			to $Q$, so $\Ind_Q^P\nu$ is the sum of the three distinct irreducible
			characters of $P$ induced from the three extensions to $V$.
	\end{itemize}
	
	The irreducibility and orbit assertions used here follow by
	restricting an induction from $V$ back to $V$ and applying
	Frobenius reciprocity. For an extension with orbit of size three,
	the restricted induction is the sum of its three distinct
	conjugates, and two such inductions have inner product one or zero
	according as the orbits agree or differ.

	Take one $\nu$ in each $P$-orbit of $\Irr(Q)$. The induced characters
	have disjoint supports in the irreducible basis of $P$, by Clifford
	theory. They span the rational character space supported on $Q$,
	since for every $f\in\BQ\Irr(P)$ supported on $Q$ one has
	$\Ind_Q^P\Res_Q^P f=[P:Q]f$. Dividing each induced character by its
	common coefficient gives the primitive generator on its support in
	the saturated lattice $Z(P,Q)$. Hence there is one cyclic factor
	of order three in $Z(P,Q)/I(P,Q)$ for each of the two nontrivial
	$\tau$-fixed characters of $Q$, and all other factors are trivial.
	In particular,
	$$
		Z(P,Q)/I(P,Q)\cong C_3^2\,\,\text{ and }\,\,e(P,Q)=1.
	$$
\end{proof}

\subsection{The signed map}\hfill
\smallskip

	Write $\chi^\lambda$ for the irreducible character of a symmetric
	group indexed by a partition $\lambda$. The principal $3$-blocks
	of $\fS_9$ and $\fS_{11}$ have cores $\varnothing$ and $(2)$,
	respectively, by the core classification of blocks. Both have
	weight $3$. The block of $\fA_{11}$ covered by the block of $\fS_{11}$
	with core $(2)$
	is principal, since it contains the restriction of
	$\chi^{(11)}$. Its ordinary irreducibles are exactly the restrictions
	of the characters in that symmetric-group block. Indeed, $(2)$ and
	its conjugate $(1,1)$ are distinct cores, and the two symmetric-group
	blocks cover one alternating-group block. No partition with core
	$(2)$ is self-conjugate. Clifford theory gives irreducible
	restrictions and identifies two labels only when they are conjugate
	partitions, which here have different cores \cite[Theorem~2.5.7]{JamesKerber81}.
	For the block descriptions, see \cite[Theorem~6.1.21]{JamesKerber81} and
	\cite[\S3.2]{BruGra17}.
	Write $\rho^\lambda=\Res_{\fA_{11}}^{\fS_{11}}\chi^\lambda$ for a
	label of core $(2)$.

	We use $12$ beads to label the $3$-quotients. For a partition
	$\lambda$ padded with zeroes, let $B(\lambda)=
	\{\lambda_i+12-i:1\leq i\leq12\}$. On runner $r\in\{0,1,2\}$ use
	the positions $(b-r)/3$ for the beads $b\equiv r\pmod3$. Their
	beta-set partition is the quotient component $\lambda^{[r]}$.
	These conventions give bead counts $(4,4,4)$ for the empty core
	and $(4,5,3)$ for the core $(2)$. For each $\lambda$ of size $9$
	with empty core, let $\Phi(\lambda)$ be the partition of size $11$
	with core $(2)$ and ordered quotient
	$$
		 \bigl(\lambda^{[0]},\lambda^{[2]},\lambda^{[1]}\bigr).
	$$
	The core and quotient determine the partition, by placing on each
	runner the beta set of the prescribed component with the bead
	count for that core. This defines a bijection. Write
	$\delta_3(\lambda)$ for the product of the signs $(-1)^\ell$ of the
	successive rim $3$-hooks removed to reach its $3$-core, with $\ell$
	the leg length. The independence of the removal sequence also
	follows from the abacus calculation below. 
	
	We define the signed isometry $I$ as follows.
	
\begin{definition}\label{def:IA11}
	For any partition $\lambda$ of $9$ with empty $3$-core, 
	using the notation $\de_3(\la)$
	and $\Phi(\la)$ just defined, we set
	\begin{equation*}
		I(\chi^\lambda)
 		 =\ep_\lambda\,\rho^{\Phi(\lambda)}\,\,
		 \text{ where }\,\,
		 \ep_\lambda=\delta_3(\lambda)\delta_3(\Phi(\lambda)).
	\end{equation*}
\end{definition}
\vskip-0.8cm
\begin{table}[H]
\centering
\caption{The signed map of Definition \ref{def:IA11}}
\medskip
\begin{tabular}{|llc|llc|}
\hline
$\lambda$ & $\Phi(\lambda)$ & $\epsilon_\lambda$ &
$\lambda$ & $\Phi(\lambda)$ & $\epsilon_\lambda$ \\
\hline
$(9)$       & $(11)$          & $+$ & $(4,1^5)$   & $(4,3,1^4)$   & $+$ \\
$(8,1)$     & $(6,3,1^2)$    & $+$ & $(3^3)$     & $(5,2^3)$     & $+$ \\
$(7,1^2)$   & $(7,3,1)$      & $+$ & $(3^2,2,1)$ & $(5,3,2,1)$   & $+$ \\
$(6,3)$     & $(8,1^3)$      & $+$ & $(3^2,1^3)$ & $(5,1^6)$     & $+$ \\
$(6,2,1)$   & $(8,2,1)$      & $+$ & $(3,2^3)$   & $(5,3^2)$     & $+$ \\
$(6,1^3)$   & $(8,3)$        & $+$ & $(3,2,1^4)$ & $(5,2,1^4)$   & $+$ \\
$(5,4)$     & $(5,4,1^2)$    & $-$ & $(3,1^6)$   & $(5,3,1^3)$   & $+$ \\
$(5,2^2)$   & $(3^3,2)$      & $+$ & $(2^4,1)$   & $(2^4,1^3)$   & $-$ \\
$(5,1^4)$   & $(3^2,1^5)$    & $+$ & $(2^3,1^3)$ & $(2^5,1)$     & $-$ \\
$(4^2,1)$   & $(5^2,1)$      & $-$ & $(2,1^7)$   & $(2,1^9)$     & $-$ \\
$(4,3,2)$   & $(4,3,2^2)$    & $+$ & $(1^9)$     & $(2^2,1^7)$   & $-$ \\
\hline
\end{tabular}
\end{table}

	It is an isometry of the integral character lattices because it
	is a signed bijection on the irreducible bases. The full list
	is given in Table~3. For example, $(9)$ has quotient
	$(\varnothing,\varnothing,(3))$, while $(11)$ has quotient
	$(\varnothing,(3),\varnothing)$. 
	
	Both signs $\delta_3$ are
	positive, hence $I(1_H)=1_G$.

\begin{proposition}\label{prop:supportA11}
	The map $\mu_I$ satisfies conditions (1)(a) and (1)(b)
	of definition \ref{def:pRQs}.
\end{proposition}

\begin{proof}
	First apply the same formula to the symmetric groups, writing
	$J(\chi^\lambda):=\ep_\lambda\chi^{\Phi(\lambda)}$ for the map
	from the principal block of $\fS_9$ to that of $\fS_{11}$. We check
	that it is among the maps in Enguehard's construction
	\cite[\S8 and Theorem~11]{Enguehard90}, including the runner
	interchange in \ref{def:IA11}.

	On the abacus, removal of a rim hook of length $3k$ moves a bead
	$b$ to a vacant position $b-3k\geq0$. Its leg length $\ell$ is the
	number of beads strictly between these positions. The move
	corresponds to a rim $k$-hook in its quotient component, whose
	leg length $\ell_0$ is the number of crossed beads on the same
	runner. For a bead set $B$, let $r(B)$ be the sign of the
	permutation that reorders the list of beads from increasing
	position to increasing runner, retaining the order on each runner.
	When a bead is moved, the sign changes once for every crossed
	bead on a different runner. For a rim $3$-hook all crossed beads
	are on different runners. Therefore $\delta_3(\lambda)$ is the
	ratio of $r(B(\lambda))$ to $r(B(\gamma))$, with $\gamma$ the core.
	This proves independence of the rim $3$-hook removals. For a
	general rim $3k$-hook $\lambda\longrightarrow\eta$, it gives
	$$
 		(-1)^\ell=\delta_3(\lambda)\delta_3(\eta)(-1)^{\ell_0}.
	$$
	The bijection on quotients preserves $k$ and $\ell_0$ on matched
	moves and commutes with removal. Hence the sign of the matched
	rim $3k$-hook is the sign of the original hook times
	$\ep_\lambda\ep_\eta$. These are the hook matching
	and sign identities in Enguehard's \S8. The same rule applies to
	the lower weights with the same cores, and to higher weights
	using a sufficiently large multiple of three beads.

	For a permutation $x$, let $\tp(x)$ be the sorted list of the cycle lengths of $x$ that are
	divisible by $3$, omitting all other
	cycles. Enguehard's Theorem~11 and its proof give the following
	properties of the kernel $\mu_J(x,y)$
	\cite[pp.~166--167]{Enguehard90} :
	$$
	(\mu_J)\,\,
	\left\{
	\begin{aligned}
		 \mu_J(x,y)&=0
		   \,\,\text{ if }\,\,\tp(x)\ne\tp(y)\,,\\
 		\mu_J(x,y)&\in |C_{\fS_{11}}(x)|_3\,\CO
  	        \ \cap\ |C_{\fS_9}(y)|_3\,\CO\,.
	\end{aligned}
	\right.
	$$
	Here $|\,\cdot\,|_3$ denotes the $3$-part and $\CO$ is the coefficient ring fixed in \S2.1. 
	The vanishing
	statement uses the cycle lists of the products of the
	$3$-divisible cycles, which are the sections used in the cited
	proof. Under the identification $H\cong \fS_9$, the kernel of
	$I$ is $\mu_J$ restricted in the first variable to $\fA_{11}$.

	If $\mu_I(g,h)\ne0$, the cycle lists in ($\mu_J)$ agree.
	The $3$-part of a cycle of length $3^a u$ with $3\nmid u$
	is a product of $u$ cycles of length $3^a$. Thus $g_3$ and the
	image of $h_3$ in $\fA_{11}$ have the same cycle type on eleven
	points. In this comparison the compensating transposition for
	$h$ has trivial $3$-part. These two $3$-elements are conjugate in
	$\fA_{11}$. Each has at least two fixed points, since the number of
	moved points is a multiple of three. An odd
	conjugator in $\fS_{11}$ can be made even by composing with a
	transposition of two fixed points of the target. Conjugate $h_3$
	into $P$ in $H$ and then send $g_3$ to the same element in $G$.
	The resulting pair lies in $\Delta(P)$, hence in
	$(Q\times Q)\Delta(P)$. This proves condition~(1)(a).

	For condition~(1)(b), put $D=(Q\times Q)\Delta(P)$ and take Sylow
	$3$-subgroups $S,T$ of the two centralizers in the definition of
	$s_Q(g,h)$. They can be conjugated independently into $P$.
	The index for that choice is the order of the image of $S\times T$
	under the difference of the two quotient maps to $P/Q$, since
	$D$ is the kernel of this difference map on $P\times P$. It follows
	that $s_Q(g,h)\leq2$. By Proposition \ref{prop:eA11S9}, if $s_Q(g,h)\leq1$,
	integrality of the kernel already suffices. If $s_Q(g,h)=2$, at
	least one of $S,T$ is nontrivial. The centralizers in $\fS_{11}$
	and $\fA_{11}$ have the same $3$-part, since their index is at most
	two. The second line of $(\mu_J)$ therefore gives
	$\mu_I(g,h)\in3\CO$. In all cases
	$3^{\,e(P,Q)-s_Q(g,h)}\mu_I(g,h)\in \CO$, which proves (1)(b).
\end{proof}

\begin{theorem}\label{theo:pRQsA11}
	The map $I$ is a normalized $3$-rational $Q$-special signed isometry
	from $B_3H$ to $B_3G$.
\end{theorem}

\begin{proof}
	By what precedes (including the normalization resulting
	from Definition \ref{def:IA11}),	
	 it remains to prove that $I$ is $3$-rational
	and satisfies the degree condition (2) of Definition \ref{def:pRQs}.

\begin{lemma}\label{lem:hook}
	Let $A(\lambda)$ be the product of the hook lengths in the
	diagram of $\lambda$ that are prime to $3$. For a partition of
	$3$-core $\gamma$ and $3$-weight $w$ we have the congruence
	\begin{equation*}
		 A(\lambda)\equiv (-1)^w\delta_3(\lambda)A(\gamma)\pmod3.
	\end{equation*}
\end{lemma}

\begin{proof}[Proof of Lemma \ref{lem:hook}]
	Here is a proof using the same abacus. All hook lengths are the
	differences $b-a$ of a bead $b$ and a vacant position $0\leq a<b$,
	counted with multiplicity. For the bead set $B$, this gives
	$$
		 A(\lambda)=
		 \frac{\displaystyle\prod_{b\in B}\;
 	             \prod_{\substack{1\le j\le b\\3\nmid j}}j}
     		 {\displaystyle\prod_{\substack{b,b'\in B,\, b>b'\\
                                    3\nmid(b-b')}}(b-b')}.
	$$
	If a rim $3$-hook is removed, the numerator before the slide
	divided by the numerator after it is $-1$ modulo $3$, by the two
	units among the three consecutive integers removed from that
	bead's factors. In the denominator, differences involving the
	moved bead keep their residues up to a sign change for each bead
	crossed. Each crossed bead is on a different runner, so contributes
	a factor $-1$. The ratio of the hook products is thus $(-1)^{1+\ell}$,
	where $\ell$ is the leg length. Iterating proves the lemma.
\end{proof}

	The hook lengths divisible by $3$, after division by $3$, are
	exactly the hook lengths on the three quotient runners. This
	follows from the bead and vacancy description by taking pairs
	on the same runner. Since $\Phi$ permutes the quotient components,
	the products of the divisible hook lengths are equal for $\lambda$
	and $\Phi(\lambda)$. The hook-length formula
	\cite[Theorem~2.3.21]{JamesKerber81} therefore gives
	$$
		 \ep_\lambda\frac{\rho^{\Phi(\lambda)}(1)}{\chi^\lambda(1)}
		 =\ep_\lambda\frac{11!}{9!}\,
 		  \frac{A(\lambda)}{A(\Phi(\lambda))}.
	$$
	The expression is a $3$-adic unit. Both weights are $3$, and
	$A(\varnothing)=1$, $A((2))=2$.
	Using Lemma \ref{lem:hook} and the definition of $\ep_\lambda$,
	the ratio reduces modulo $3$ to $110/2=55\equiv1 \bmod 3$. This proves (2).
	The Murnaghan--Nakayama rule makes the ordinary symmetric-group
	characters integer-valued. The irreducibles $\rho^\lambda$ are
	restrictions of those characters, so they are integer-valued as well.
	The Galois group consequently fixes both bases pointwise.
	This completes the verification of the isometry.
\end{proof}

\section{Other cases}

	The families of examples presented in this section are candidates for
	further verification. Explicit signed correspondences and checks of
	conditions of Definition \ref{def:pRQs} will be given separately.

\subsection{The extraspecial case}\hfill
\smallskip

	The next lemma is due to Narasaki and Uno \cite[Remark 13,(ii)]{Narasaki09}.

\begin{lemma}\label{lem:nu}
	Let $p$ be an odd prime, and let $P$ be an extraspecial $p$-group of order $p^3$
	and exponent $p$. We have
	$$
		e(P,[P,P]) = 1
		\,.
	$$
\end{lemma}
	
\begin{proof}
	Put $Q=[P,P]=Z(P)$. For each nontrivial
	$\lambda\in\Irr(Q)$, the unique irreducible character
	$\chi_\lambda$ above it has degree $p$ and restriction
	$p\lambda$ to $Q$. Frobenius reciprocity gives
	$\Ind_Q^P\lambda=p\chi_\lambda$, so $\chi_\lambda$ vanishes
	off $Q$. The induction of $1_Q$ is the sum $\psi$ of
	the linear characters of $P/Q$. The characters $\psi$ and
	$\chi_\lambda$ thus have disjoint supports in the irreducible
	basis, with coefficients $1$ on their respective supports.
	The inductions span the space of rational
	linear combinations of irreducibles that vanish off $Q$ by
	$\Ind_Q^P\Res_Q^P f=|P:Q|f$, and saturating their span gives
	$$
		Z(P,Q)=\BZ\psi\oplus\!\!\bigoplus_{\lambda\ne1_Q}\BZ\chi_\lambda\,,\,\,
 		I(P,Q)=\BZ\psi\oplus\!\!\bigoplus_{\lambda\ne1_Q}\BZ p\chi_\lambda \,.
	$$
	Thus $Z(P,Q)/I(P,Q)\cong(C_p)^{p-1}$.
\end{proof}
	
	Assume that $(p,G,H,P)$ is a quadruple where
	$$
	\left\{
	\begin{aligned}
		&\text{$G$ is a nonabelian finite simple group,} \\
		&\text{$H$ is a subgroup of $G$ ($H<G$) which controls $p$-fusion,}\\
		&\text{$P$ is a Sylow $p$-subgroup of $H$, assumed extraspecial of order $p^3$
		and exponent $p$.}
	\end{aligned}
	\right.
	$$
	Then $G$ is isomorphic to one of the groups below for the indicated prime $p$
	\cite[Theorem 31]{Narasaki09}.
\smallskip

 \paragraph{\textsl{Groups of Lie type.}}
 
	Here $q$ is a prime power.
 
	 $$
	\begin{array}{|lc|c|c|}
		&p			&G						&\text{Condition}\\ 
		\hline\hline
		&p\geq 3		&\operatorname{PSL}_3(p)	&\\
		&p\geq 3		&\operatorname{PSU}_3(p)	&\\
		&3			&G_2(q) 					&q>2,\quad q\equiv \pm2,\pm4\bmod{9}\\
		&3			& {}^2F_4(2^{2m+1})			&m\geq 1,\quad 3\nmid(2m+1)\\
		&3			&{}^2F_4(2)' 				& \\
	\hline
	\end{array}
	$$

\paragraph{\textsl{Sporadic groups.}}
	$$
	\begin{array}{|c|c|}
		p & G \\ \hline\hline
		3  & M_{12},\,M_{24},\,J_2,\,J_4,\,\mathrm{He},\,\mathrm{Ru} \\
		5  & \mathrm{HS},\,\mathrm{McL},\,\mathrm{Co}_2,\,\mathrm{Co}_3,\,
 		    \mathrm{Ru},\,\mathrm{Th} \\
		7  & \mathrm{He},\,\text{O'Nan},\,\mathrm{Fi}_{24}' \\
		11 & J_4 \\
		13 & \mathbb{M}\,\text{ (the Monster).}\\
		\hline
	\end{array}
	$$

	The work of Narasaki and Uno  
	(\cite{Narasaki07}, \cite{Narasaki09}, \cite{Uno10}) gives a signed isometry satisfying
	condition (1) of Definition \ref{def:pRQs} whenever $p=3$ or $5$,
	and $P$ is an
	extraspecial group of order $p^3$ and exponent $p$
	(see Theorem \ref{theo:NaUn}).
	
	Indeed, in their account put
	$\mu_I(g,h)=\nu(g,h^{-1})$, where $\nu$ uses ordinary
	characters in the second factor. Then the inverse in his support
	test gives Definition \ref{def:pRQs} (1)(a). The centralizer is unchanged by
	inversion, so his index is the same. His exponent $c(P;Q)$
	equals $e(P,Q)$. His divisibility on the $Q\times Q$ sections
	is the scaled divisibility here, and elsewhere his full divisibility
	implies the scaled one. This yields Definition \ref{def:pRQs}(1)(b).
	
	Hence to establish the existence of a $p$-rational
	$[P,P]$-special isometry, we are left with the proof of
	the following property :

\begin{expectation}\label{prop:NaraUno}
	Let $G$ be a finite group, $H$ a subgroup of $G$ which controls $p$-fusion,
	$P$ a Sylow $p$-subgroup of $H$.
	
	Assume $P$ is an extraspecial group of order $p^3$ and exponent $p$.
	
	For $p\in\{3,5\}$, one can choose an isometry of
	\cite{Narasaki09} which sends $1_H$ to $1_G$, is $p$-rational in
	the sense of Definition \ref{def:pRQs} and satisfies
	$$
 	      \frac{\varepsilon_\zeta\chi_\zeta(1)}{\zeta(1)}
 	      \equiv 1 \pmod{p\CO}
   	    \,\,\text{ for all }\,\zeta\in\Irr(B_pH)\,,
	$$
	using the signs of the same isometry.
\end{expectation}

\virage
	The degree condition has indeed to be checked, as shown by the following
	example.
	
	Let $p$ be odd, let $H=P=p_+^{1+2}$, put $G=P\times C_2$
	and $Q=Z(P)$. Inflation identifies the two principal-block
	bases. Give sign $+1$ to the inflated linear characters and
	sign $-1$ to the inflated nonlinear characters. This map is
	normalized and commutes with Galois because its signs depend
	only on the degree. Its linear kernel is $p^2$ times the
	indicator of equality of the $P/Q$ coordinates. Its nonlinear
	kernel is supported on $Q\times Q$ in the $P$ coordinates
	and is divisible by $p^2$, since each nonlinear value there
	is $p\lambda(z)$. The Sylow centralizers already lie in their
	copies of $P$, so $p^{s_Q(g,h)}\leq |P/Q|=p^2$.
	Consequently the map satisfies $Q$-perfectness even with full
	index divisibility everywhere, but the nonlinear signed-degree
	ratio is $-1$. This proves the need to check the ratio for
	the chosen maps.
\medskip

	Apart from Narasaki--Uno's work (\cite[Theorem 5.6]{Uno10}), expectation \ref{prop:NaraUno}
	is closely related to McKay--Navarro's conjecture (\cite{Navarro04}, \cite{Navarro18})
	and it leans on the work of many people (such as \cite{NSV20}, \cite{Ruh21}). 
	
	Of course, human mathematicians or Artificial Intelligence will have to use
	indispensable tools in this area :
	GAP (\cite{GAP}) and the ATLAS (\cite{Wils}).

\subsection{Final comment}\hfill
\smallskip

	We return to Question \ref{ques:ques}, which is motivated by
	\cite[Conjecture 28]{Narasaki09} and \cite[Conjecture 3]{Uno10}.

\begin{fact}
	ChatGPT and I have been unable to find an example of 
	a quadruple $(p,G,H,P)$ where 
	$$
	\left\{
	\begin{aligned}
		&\text{$p$ is a prime number},\\
		&\text{$G$ is a finite group,} \\
		&\text{$H$ is a subgroup of $G$ ($H<G$) which controls $p$-fusion,}\\
		&\text{$P$ is a Sylow $p$-subgroup of $H$},
	\end{aligned}
	\right.
	$$	
	for which there is no normalized $p$-rational $[P,P]$-special isometry
	from $B_pH$ to $B_pG$.	
\end{fact}
	
\appendix

\section{Generalities about extensions of $\BQ_p$}

	For $p$ a prime number, let us recall some elementary facts of the general theory of $p$-adic fields.
	
	Let $K$ be a finite extension of $\BQ_p$ and let $\CO$ be the corresponding discrete valuation ring. 
	Let us denote by $\fp$ its maximal ideal. We denote the residue field by $k := \CO/\fp$.
\begin{itemize}
	\item		
	The \emph{ramification index} $e$ of the extension $K/\BQ_p$ is defined by
	$$
		p\CO = \fp^e
		\,.
	$$
	\item
		The \emph{residue degree} $f$ is by definition the degree of the residue field $k = \CO/\fp$ 
		over $\BF_p$.	
\end{itemize}
	We have 
	$
		ef = [K:\BQ_p]
		\,.
	$
	Then
	\begin{itemize}
		\item
			if the extension is \emph{totally ramified} (that is, if $f = 1$), then $e= [K:\BQ_p]$ and $k = \BF_p$,
		\item
			if the extension is \emph{unramified} (that is, $e=1$), then $f = [K:\BQ_p]$ and
			$k$ is a field with $p^f$ elements.
	\end{itemize}

	Now we turn our attention to \emph{cyclotomic} extensions of $\BQ_p$ (see for example
	\cite[chap. IV, \S 4]{Serre62}).

	Let $n\geq1 $ be a natural integer, let $\ze_n$ be a primitive $n$th root of unity, 
	and let $K := \BQ_p(\ze_n)$.
	
	Write $n = mp^r$ where $m$ is prime to $p$.
\subsubsection{The unramified part}
\begin{itemize}
	\item
		The extension $\BQ_p(\ze_m)/\BQ_p$ is unramified, and its degree $f$ is
		the multiplicative order of $p$ modulo $m$, that is, the least positive integer such
		that $p^f\equiv 1 \!\!\pmod m$, denoted by $\operatorname{ord}_{m}(p)$. We
		note $\operatorname{ord}_{1}(p) := 1$.
	\item		
		Its Galois group $\Gal(\BQ_p(\ze_m)/\BQ_p)$ is cyclic and generated by the
		Frobenius automorphism $F_p : \zeta_m \mapsto \zeta_m^p$.
	\item
		The residue field of $\BQ_p(\ze_m)$ is $\BF_{p^f}$.
\end{itemize}

\begin{theorem}
	For every integer $m\geq1$, there is a
	unique unramified extension of $\BQ_p$ of degree $m$ in
	(in a given algebraically closed extension $\bar\BQ_p$ of $\BQ_p)$.
\end{theorem}

	Let $\ze_{p^m-1}$ be a primitive $(p^m-1)$st root of
	unity. Then the field $\BQ_p(\ze_{p^m-1})$
	is unramified over $\BQ_p$ and its degree is the multiplicative order of $p$ modulo $p^m-1$,
	that is $m$.

\subsubsection{The totally ramified part}
\hfill\smallskip

	Assume $r \geq 1$. Let $\CO_r$ denote the ring of integers of  $\BQ_p(\zeta_{p^r})$
	and  $\fp_r$ denote its maximal ideal.
\begin{itemize}
	\item
		The extension $\BQ_p(\zeta_{p^r})/\BQ_p$ is totally ramified,
		$$
			e_r : = [\BQ_p(\zeta_{p^r}):\BQ_p] =\varphi(p^r)=p^{r-1}(p-1)
			\,,
		$$
		and the residue field of $\BQ_p(\zeta_{p^r})$ is $\BF_p$.
	\item
		Its Galois group
		$\Gal\bigl(\BQ_p(\zeta_{p^r})/\BQ_p\bigr)$ is isomorphic to $(\BZ/p^r\BZ)^\times$.
	\item
		$\pi_r=\zeta_{p^r}-1$
		is a uniformizer of the field $\BQ_p(\zeta_{p^r})$, that is
		$\fp_r = \pi_r\CO\,,$
	\item
		$p\CO_r = \fp^{\varphi(p^r)}$.
\end{itemize}

\subsubsection{The whole cyclotomic extension}\hfill\smallskip
\begin{itemize}
	\item
	$\BQ_p(\ze_m)$ is the maximal unramified extension contained in $\BQ_p(\ze_n)$.
	\item
	$\BQ_p(\ze_{p^r})$ is the totally ramified part.
\end{itemize}
	We have 
	$$
 		e_r =
		\begin{cases}1	&\,\,\text{ if }\,r=0
						\\p^{r-1}(p-1)
						&\,\,\text{ if }\,r\ge1
		\end{cases}
		\,\,,\,\,
		f_r = \operatorname{ord}_m(p)
	$$
	and restriction induces the isomorphism
	$$
		\Gal(\BQ_p(\ze_n)/\BQ_p) \cong \Gal(\BQ_p(\ze_{p^r})/\BQ_p) \times \Gal(\BQ_p(\ze_m)/\BQ_p) 
		\cong
		(\BZ/p^r\BZ)^\times \times \genby{F_p} 
		\,,
	$$
	(where the first factor is trivial if $r=0$).

\subsubsection{About some quadratic extensions of $\BQ_2$}\hfill
\medskip

	The polynomial $X^2+X+1$ has no root in $\BF_2$, hence is irreducible in $\BF_2[X]$
	and $k := \BF_2[X]/(X^2+X+1)$ is a field with 4 elements. The polynomial $X^2+X+1$
	is also irreducible in $\BZ_2[X]$, hence in $\BQ_2[X]$.
	Set $K := \BQ_2[X]/(X^2+X+1)$. We denote by $\CO$ the ring of integers of $K$
	with maximal ideal $\fp = 2\CO$.
	The extension $K /\BQ_2$ is unramified and 
	quadratic ; the sign ' denotes the nontrivial
	Galois automorphism of that extension.

	All polynomials of $\BZ_2[X]$
	$$
	\begin{aligned}
		&X^2+X+1\,,\,X^2-X-1\,,\,X^2-X+1\,,X^2+X-1\,,\\
		&X^2 - X \pm\dfrac{q-1}{4}\,\text{ if }\,q \equiv 5\mod 8\,\,,\,\,
		X^2 - X \pm\dfrac{q+1}{4}\,\text{ if }\,q \equiv 3\mod 8\,,\\
	\end{aligned}
	$$
	reduce to $X^2+X+1$ modulo 2. That polynomial has two simple roots in
	$\BF_4$, which lift to $\CO$ by Hensel's lemma.
	Let us denote by 
\begin{itemize}
	\item
		$\ze$ and $\ze'$ the roots of $X^2+X+1$ in $\CO$, which are the two primitive third roots of 1,
		namely (with abuse of notation) 
		$$
			\{\ze,\ze'\} = \{\frac{-1\pm\sqrt{-3}}{2}\}
			\,,
		$$
	\item
		$\vp$ and $\vp'$ the roots of $X^2-X-1$ in $\CO$, so $2\vp-1= \vp-\vp'$ and
		$2\vp'-1= \vp'-\vp$ are the two square roots of 5 in $\CO$, and (with abuse of notation)
		$$
			\{\vp,\vp'\} = \{\frac{1\pm\sqrt{5}}{2}\}
		$$ 
{\small{(recall that
		$2\cos(2\pi/5)=\frac{\sqrt5-1}{2}=\varphi-1\,$ in the complex embedding),
}}
\smallskip

	\item
		if $q \equiv 5 \mod 8$,
		$$
		 	\{\vp_q,\vp'_{q}\} = \{\frac{1\pm\sqrt{q}}{2}\}
		$$
		are the two roots of $X^2 - X - \dfrac{q-1}{4}\,,$
	\item
		if $q \equiv 3 \mod 8$,
		$$
		 	\{\om_q,\om'_{q}\} = \{\frac{1\pm\sqrt{-q}}{2}\}
		$$
		are the two roots of $X^2 - X + \dfrac{q+1}{4}$.
\end{itemize}
	
	Finally, notice that, defining  $\omega=-\zeta$ and $\omega'=-\zeta'$, we have
	$$
	\begin{aligned}
		K 	&= \BQ_2[X]/(X^2+X+1) = \BQ_2[\vp] = \BQ_2[\om]  \\%= \BQ_2[\ze] \\
			&= \BQ_2[\vp_q]=\BQ_2[\sqrt{q}], \text{ if }\,q \equiv 5 \mod 8 \\
			&= \BQ_2[\om_q]=\BQ_2[\sqrt{-q}]\, \text{ if }\,q \equiv 3 \mod 8 \,.
	\end{aligned}	
	$$
		
\section{The principal 3-block of $\fA_6$}

	We have $|\fA_6| = 2^3\cdot3^2\cdot5$.
	
	The group $\fA_6$ has one character of 3-defect zero, of degree 9, and 6 other
	characters of degrees \{1,5,5,8,8,10\}, all in its principal 3-block.
\smallskip

\subsubsection{A quadratic extension of $\BQ_3$}\hfill
\smallskip

	The two characters of degree 8 of $\fA_6$ are realizable 
	(see for example the degree-eight realizations $8a$ and $8b$ in the ATLAS \cite{Wils})
	over the field 
	$$
		K := \BQ_3[X]/(X^2-X-1)
		\,.
	$$

	Notice that, in $\BF_3[X]$, we have
	$$
		X^2-X-1 = X^2-X+2 = X^2+2X-1 =  X^2+2X+2
		\,,
	$$
	an irreducible separable polynomial.
	The four displayed integral lifts have complex roots
	$$
	 	\{\vp,\vp'\}\,,\, \{\frac{1\pm\sqrt{-7}}{2}\}\,,\,
		 \{-1\pm\sqrt{2}\}\,,\, \{-1\pm\sqrt{-1}\}
		 \,.
	$$
	The four monic lifts have the same irreducible reduction,
	so their roots generate the unique unramified quadratic extension
		of $\BQ_3$ in $\overline{\BQ}_3$. Viewing the resulting fields
	inside this closure gives the following identities :
	$$
		K = \BQ_3[\sqrt{5}] = \BQ_3[\sqrt{-7}] = \BQ_3[\sqrt{2}] = \BQ_3[\sqrt{-1}]
		\,.
	$$

\subsubsection{Characters of a 3-Sylow normalizer}\hfill
\smallskip

	The subgroup of order 9 defined by
	$$
		S := \langle (1,2,3),(4,5,6)\rangle
		= \langle (1,2,3)\rangle \times \langle (4,5,6)\rangle
	$$
	is a 3-Sylow subgroup of $\fA_6$.
	
	Let us set $a:= (1,2,3)$ and $b := (4,5,6)$.
	
	Let us set $c := (1,4)(2,5,3,6)$, and 
	$$
		C :	= \langle c\rangle =
			 \{\Id,(1,4)(2,5,3,6),(2,3)(5,6), (1,4)(6,3,5,2)\}
			\,,
	$$
	a cyclic group of order 4.
	The normalizer of $S$ is
	$
		H := S \rtimes C
		\,,
	$
	with 
	$$
	\begin{aligned}
		&cac\inv = b\,\,,\,\, cbc\inv = a^2 \\
		&c^2ac^{-2} = a^2\,\,,\,\, c^2bc^{-2} = b^2 \\
		&c^3ac^{-3} = b^2\,\,,\,\, c^3bc^{-3} = a
		\,.
		\end{aligned}
	$$
\smallskip

\textbf{Characters of $S$}\hfill
\smallskip
		
	Let us denote by $\ze$ and $\ze'$ the two roots of $X^2+X+1$ in a quadratic extension
	of $\BQ_3$,
	so that $\BQ_3[X]/(X^2+X+1) = \BQ_3[\ze] = \BQ_3[\ze']$, and
	$$
		\ze' =\ze^2\,,\,\ze = (\ze')^2\,,\, \ze +\ze' = -1\,,\,  \ze\ze' = 1
		\,.
	$$
	The extension $\BQ_3[\ze]/\BQ_3$ is totally ramified :
		If $\fp$ is the maximal ideal of the ring of integers $\BZ_3[\ze]$,
		we have
		$
			3\BZ_3[\ze] = \fp^2
			\,.
		$

	Let us denote by $\al$ and $\be$ the characters of $S$ defined by
	$$
		\al : \left\{ \begin{aligned} &a\mapsto \ze \\ &b\mapsto 1 \end{aligned}\right.
		\,\,\text{ and }\,\,
		\be : \left\{ \begin{aligned} &a\mapsto 1 \\ &b\mapsto \ze \end{aligned} \right.
	$$
	so that the group of linear characters of $S$ over $\BQ_3[\ze]$ is
	$$
		\{1,\al,\al^2,\be,\be^2,\al\be,\al^2\be^2,\al\be^2,\al^2\be\}
		\,.
	$$
	The character table of $S$ is
	
\begin{center}
\begin{tabular}{|c|ccccccccc|}
	\hline
  				&$\Id$	&$a$ 	&$a^2$ 	&$b$ 	&$b^2$ 	&$ab$ 	&$(ab)^2$&$ab^2$ 		&$a^2b$ 	\\
	\hline\hline
	1 			&1 		&1 		&1 		&1 		&1 		&1 		&1 		&1			&1 		\\
	\hline\hline
  	$\al$ 		&1		&$ \ze$ 	&$\ze^2$	&1 		&1		&$ \ze$	&$\ze^2$	&$ \ze$ 		&$\ze^2$ 	 \\
  	\hline
	$\be$		&1		&1		&1 		&$ \ze$	&$\ze^2$	&$ \ze$ 	&$\ze^2$	&$\ze^2$ 		&$ \ze$ 	\\
	\hline
 	$\al^2$		&1		&$\ze^2$	&$ \ze$ 	&1 		&1 		&$\ze^2$ 	&$ \ze$	&$\ze^2$		&$ \ze$ 	\\
  	\hline
  	$\be^2$		&1		&1 		&1 		&$\ze^2	$&$ \ze$ 	&$\ze^2$	&$ \ze$ 	&$ \ze$ 		&$\ze^2$ 	\\
	\hline\hline
	$\al\be$		&1		&$ \ze$	&$\ze^2$	&$ \ze$	&$\ze^2$	&$\ze^2$ 	&$ \ze$	&1 			&1		\\
	\hline
	$\al^2\be^2$	&1		&$\ze^2$	&$ \ze$		&$\ze^2$	&$ \ze$ 	&$ \ze$ 	&$\ze^2$ 	&1 		&1		\\	
 	\hline
	$\al^2\be$		&1		&$\ze^2$	&$ \ze$ 	&$ \ze$ 	&$\ze^2$ 	&1 		&1 		&$ \ze$		&$\ze^2$	\\
 	\hline
	$\al\be^2$		&1		&$ \ze$	&$\ze^2$	&$\ze^2$ 	&$ \ze$	&1		&1 		&$\ze^2$ 		&$ \ze$ 	\\
 	\hline\hline
\end{tabular}
\end{center}
\smallskip

\noindent
	and the 3 orbits of $C$ on the group of characters of $S$ are
	$$
		\{1\}\,,\,\{\al,\be^2,\al^2,\be\}\,,\,\{\al\be\,,\,\al^2\be^2,\al^2\be,\al\be^2\}
		\,.
	$$
\smallskip

\textbf{Characters of $S \rtimes C$}\hfill
\smallskip

	Each of these orbits gives rise to irreducible characters of $S\rtimes C$. 
\begin{itemize}

	\item
		The trivial orbit gives the $4$ linear characters inflated from C.
	\item
		Each orbit of size $4$ gives one degree $4$ character, induced from any one of its members.
\end{itemize}
	Hence the degrees of characters of $S\rtimes C$ 
	(denoted $1,\ga,\ga^3,\ga^2,(\al),(\al\be)$ after the orbits which define them)
	are respectively
	$$
		1\,,\,1\,,\,1\,,\,1\,,\,4\,,\,4
		\,.
	$$
	In particular, $S\rtimes C$ has 6 irreducible characters.
\smallskip

\textbf{Conjugacy classes and character table of $S\rtimes C$}\hfill
\smallskip

\bul
	We have the 3 conjugacy classes contained in $S$ : 
	$$
		\{1\}\,,\,\{a,b,a^2,b^2\}\,,\,\{ab,a^2b,a^2b^2,ab^2\}
		\,,
	$$
	composed of elements with order 1 or 3, which together comprise 9
	elements

\bul	
	and the conjugacy classes of the remaining 27 elements, namely
	3 conjugacy classes each comprising 9 elements
	$$
		\{c\,,\,ac\,,\,bc\,,\,a^2c\,,\,b^2c\,,\,
		abc\,,\,a^2bc\,,\,a^2b^2c\,,ab^2c\}
		\,,	
	$$
	$$
		\{c^3\,,\,ac^3\,,\,b^2c^3\,,\,a^2c^3\,,\,bc^3\,,\,
		abc^3\,,\,ab^2c^3\,,\,a^2b^2c^3\,,\,a^2bc^3\},
	$$
	$$
		\{c^2\,,\,ac^2\,,\,bc^2\,,\,a^2c^2\,,\,b^2c^2\,,\, 
		abc^2\,,\,a^2bc^2\,,\,a^2b^2c^2\,,\,ab^2c^2\}.
	$$	
	Thus $S\rtimes C$ has 6 conjugacy classes. 
	Defining
	$(\alpha) := \Ind_S^{S\rtimes C}\alpha$ and
	$(\alpha\beta) :=\Ind_S^{S\rtimes C}(\alpha\beta)$, 
	as well as $\ga$ by $\gamma(c)=i$,
	we get its character table :
\medskip

\begin{center}
\begin{tabular}{|c|cccccc|}
	\hline
  					&$\Id$	&$a_{(4)}$ 	&$ab_{(4)}$ 	&$c_{(9)}$ 	&$c^3_{(9)}$ 	&$c^2_{(9)}$  	\\
	\hline\hline
	1 				&1 		&1 				&1 				&1 				&1 					&1 		\\
	\hline
  	$\ga$ 		&1		&1 				&1				&$i$ 				&$-i$	 				&-1 	 \\
  	\hline
	 	$\ga^3$	&1		&1				&1 				&$-i$				&$i$ 					&-1	\\
	\hline
		$\ga^2$	&1		&1				&1 				&-1				&-1					&1 	\\
  	\hline
  	$(\al)$		&4		&-2 				&1 				&0				&0 					&0	\\
	\hline
	$(\al\be)$	&4		&1				&-2				&0				&0					&0 	\\
 	\hline\hline
\end{tabular}
\end{center}
\smallskip

\textbf{Conjugacy classes and signed character table of $\fA_6$}\hfill
\medskip

	The possible cycle decompositions of elements of $\fA_6$ are
	$$
		1\,,\,(1,2)(3,4)\,,\,(1,2)(3,4,5,6)\,,\,(1,2,3)\,,\,(1,2,3)(4,5,6)\,,\,(1,2,3,4,5)
		\,,
	$$
	and of the $S_6$-classes contained in $A_6$, only the class of
	$5$-cycles splits.	
	Thus $\fA_6$ has 7 conjugacy classes :
	$$
		(\Id)_1\,,\,((123))_{40}\,,\,((123)(456))_{40}\,,\,((12345))_{72}\,,\,((13524))_{72}\,,\,((12)(34))_{45}\,,\,((12)(3456))_{90}
		\,,
	$$	
	hence 7 irreducible characters, of degrees respectively \{1,5,5,8,8,9,10\}, and among them
\begin{itemize}
	\item
		two characters of degree 8 (2-defect 0) hence vanishing on 2-singular elements,
	\item
		one character of degree 9 (3-defect 0) hence vanishing on 3-singular elements,
	\item
		two characters of degree 5 and one character of degree 10 (5-defect 0) hence 
		vanishing on 5-singular elements.
\end{itemize}

	Here is the signed character table of $\fA_6$
\medskip

\begin{center}
\begin{tabular}{|c|ccccccc|}
	\hline
  			&$\Id$	&$(123)_{40}$ 	&$(123)(456)_{40}$	&$(12345)_{72}$&$(13524)_{72}$			&$((12)(34))_{45}$	&$((12)(3456))_{90}$  \\
	\hline\hline
	1 		&1 		&1 			&1 				&1 					&1 				&1 				&1\\
	\hline
  	$-\chi_8$ 	&-8		&1 			&1				&$-\frac{1+\sqrt{5}}{2}$ 	&$-\frac{1-\sqrt{5}}{2}$&0 				&0 \\
  	\hline
	$-\chi_8'$	&-8		&1			&1 				&$-\frac{1-\sqrt{5}}{2}$	&$-\frac{1+\sqrt{5}}{2}$&0 				&0\\
	\hline
 	$\chi_{10}$&10		&1			&1 				&0					&0 				&-2				&0\\
  	\hline
  	$-\chi_5$	&-5		&-2 			&1 				&0					&0 				&-1				&1\\
	\hline
	$-\chi_5'$	&-5		&1			&-2				&0					&0				&-1 				&1\\
 	\hline\hline
	$\chi_9$	&9		&0			&0				&-1					&-1				&1 				&1\\
	\hline\hline
\end{tabular}
\end{center}
%\smallskip

\section{About relative projectivity}

\subsection{Generalities on products of groups and bimodules}\hfill
\smallskip

	Let $G$ and $H$ be finite groups. We denote by $\pi_G : G\times H \ra G$ and
	$\pi_H : G\times H \ra H$ the obvious projections.
	
	If $P$ is a subgroup of both finite groups $G$ and $H$, we set
	$
		\De(P) := \{(x,x)\mid x\in P\}
		\,.
	$	
	
	From now on, we use the standard convention
	$
	(g,h)\cdot m=g\,m\,h^{-1}\,,
	$
	so that any $\CO(G\times H)$-module $M$ is a left $\CO G$-module and a right $\CO H$-module
	with actions of $G$ and $H$ commuting --- which we often denote by
	$\CO G$-module-$\CO H$.

	With this convention, $G\times G$ acts transitively on the
	basis $G$ of $\CO G$, with stabilizer $\Delta(G)$ at $1$.
	Thus $\CO G\cong\Ind_{\Delta(G)}^{G\times G}\CO$.

	If $P\in\Syl_p(G)$, $[\Delta(G):\Delta(P)]=[G:P]$
	is a unit in $\CO$. The augmentation
	$\Ind_{\Delta(P)}^{\Delta(G)}\CO\to\CO$ splits by the
	normalized sum of the cosets. Inducing the splitting to
	$G\times G$ proves that $\CO G$ is relatively
	$\Delta(P)$-projective.

\subsubsection*{More notation}

\begin{itemize}
	\item
		For $Q$ a subgroup of $G$, $U$ an $\CO(Q\times H)$-module, 
		$Y$ an $\CO (G\times H)$ module, it is sometimes convenient to use the
		following notation :
		$$
			\indu{G}{Q}(U) := \Ind_{Q\times H}^{G\times H}(U)
			\,\,\text{ and }\,\,
			\rest{G}{Q}(Y) := \Res_{Q\times H}^{G\times H}(Y)
			\,,
		$$
		viewed respectively as $\CO G$-module-$\CO H$ 
		and $\CO Q$-module-$\CO H$.
	\item	
		Similarly, for $R$ a subgroup of $H$, $V$ an $\CO(G\times R)$-module, 
		$X$ an $\CO (G\times H)$ module, we set
		$$
			(V)\indu{H}{R}:= \Ind_{G\times R}^{G\times H}(V)
			\,\,\text{ and }\,\,
			(X)\rest{H}{R}:= \Res_{G\times R}^{G\times H}(X)
			\,,
		$$
		viewed respectively as $\CO G$-module-$\CO H$ and $\CO G$-module-$\CO R$.
	\item	
		Finally, for $Q\subseteq G$, $R\subseteq H$, $N$ an $\CO(Q\times R)$-module, 
		and $M$ an $\CO(G\times H)$-module we set
		$$
			\indu{G}{Q}(N)\indu{H}{R}:= \Ind_{Q\times R}^{G\times H}(N)
			\,\,\text{ and }\,\,
			\rest{G}{Q}(M)\rest{H}{R}:= \Res_{Q\times R}^{G\times H}(M)
			\,.
		$$
\end{itemize}
	
\begin{lemma}\label{lem:tecbimod}
	Let $G$ and $H$ be finite groups, let $R\leq H$,
	and let $A$ be an $(\CO G,\CO H)$-bimodule.
	For every left $\CO R$-module $W$, there is a
	natural isomorphism of left $\CO G$-modules
	$$
		A\otimes_{\CO H}\Ind_R^H(W)
		\cong
		(A)\rest{H}{R} \otimes_{\CO R} W \,.
	$$
\end{lemma}

\begin{proof}
	Since
	$$
		\Ind_R^H(W) =\CO H\otimes_{\CO R}W\,,
	$$
	the associativity of tensor products yields
	$$
	%\begin{aligned}
		A\otimes_{\CO H}\Ind_R^H(W)
		=A\otimes_{\CO H}(\CO H\otimes_{\CO R}W)\\
		=(A\otimes_{\CO H}\CO H)\otimes_{\CO R}W\\
		\cong A\otimes_{\CO R}W\,.
	%\end{aligned}
	$$
	Indeed, the isomorphism is given explicitly by
	$
		a\otimes(h\otimes w)\longmapsto ah\otimes w,
	$
	with inverse
	$
		a\otimes w\longmapsto a\otimes(1\otimes w)
	$
	and both maps are well-defined and $\CO G$-linear.
\end{proof}

\subsection{Induction by relatively $(Q\times Q) \De(P)$-projective modules}\hfill
\smallskip
	
	We choose the following hypotheses which are slightly more general than
	what we have been assuming so far :
	 
\begin{itemize}
	\item
		$P$ is a Sylow $p$-subgroup of both $G$ and $H$, and $G$ and $H$
		have equivalent $p$-fusion category,
	\item
		$Q$ is a normal subgroup of $P$,
	\item
		the $\CO(G\times H)$-module $M$ is relatively $(Q\times Q) \De(P)$-projective.		
\end{itemize}
	
%	The next definition is a particular case of Definition \ref{def:sQg}.
%
%\begin{definition}\label{def:sQQgh}
%		For $(g,h)\in G\times H$, we define $s_Q(g,h)$ by
%		$$
%			p^{s_Q(g,h)} := 
%			\min	\{
%				\bigm |\!\!
%					  (S\times T):(S\times T)\cap ((Q\times Q)\Delta(P))^{(x,y)}
%			\bigm |\!\!
%			\,\,\mid (x,y)\in G \times H
%			\}
%			\,.
%		$$
%		where $S,T$ are $p$-Sylow subgroups of $C_G(g),C_H(h)$ respectively.
%\end{definition}
%
%	The next definition comes from Prop. \ref{prop:s&relproj}.
%	
%\begin{definition}\label{def:murelproj}
%	We say that a generalized character $\mu$ of $G \times H$ is $(Q \times Q )\Delta(P)$-perfect 
%	if it satisfies the following 
%	condition :	 for every $(g,h) \in G \times H$, 
%	\begin{enumerate}
%		\item 
%			$\mu(g,h)/p^{s_Q(g,h)} \in \CO$,
%		\item 
%			if $(g_p,h_p) $ is not $G\times H$ conjugate to an element of $(Q \times Q )\Delta(P)$,
%			then $\mu(g,h) = 0$.
%	\end{enumerate}
%\end{definition}
	The integers $s_Q(g,h)$ are defined by
	$$
 		s_Q(g,h) :=s^{G\times H}_{(Q\times Q)\Delta(P)}((g,h))
	$$
	(see Definition \ref{def:sQg}).
	
	The following proposition follows from Proposition \ref{prop:s&relproj}(2)--(3) and
	linearity.
	
\begin{proposition}\label{prop:obvious}
	If $\mu$ is a linear combination (with coefficients in $\BZ$) of characters
	of $(Q\times Q)\De(P)$-projective $\CO(G\times H)$-modules, then
	 for every $(g,h) \in G \times H$, 
	\begin{enumerate}
		\item 
			$\mu(g,h)/p^{s_Q(g,h)} \in \CO$,
		\item 
			if $(g_p,h_p) $ is not $G\times H$ conjugate to an element of $(Q \times Q )\Delta(P)$,
			then $\mu(g,h) = 0$.
	\end{enumerate}
\end{proposition}

	The main result of this section is the following theorem.

\begin{theorem}\label{theo:indgen}
	Let $M$ be an $\CO G$-module-$\CO H$ which is $(Q\times Q)\De(P)$-projective.
	
	Let $Y$ be an $\CO H$-module and let $R$ be a subgroup of $P$.
	Assume that $Y$ is relatively $R$-projective,
	and let us set 
	$$ X : = M\otimes_{\CO H}Y\,. $$
	Let $\CCD$ be a complete set of representatives of the double cosets
	 $P\backslash H/R$. For each $h\in\CCD$, let us set
	$$ S_h :=Q\bigl(P\cap{}^hR\bigr). $$
	There exists a family $(Z_h)_{h\in\CCD}$ of $\CO S_h$-modules such
	that 
	$$
		X\mid \bigoplus_{h\in\CCD} \Ind_{S_h}^{G}(Z_h) 
		\,.
	$$
\end{theorem}

\begin{proof}
	Let us set $$ K :=(Q\times Q)\Delta(P). $$
	By hypothesis, there exists an $\CO K$-module $U$ such that
	$ M\mid\Ind_K^{G\times H}U\,,$ and  an $\CO R$-module $W$ such that
	$ Y\mid\Ind_R^H W\,. $ Thus it suffices to check that the $\CO G$-module
	$$T:= (\Ind_K^{G\times H}U) \otimes_{\CO H} (\Ind_R^H W )$$
	can be decomposed into a sum of modules induced from some $S_h$.
	We shall use three lemmas to prove that.

	By Lemma \ref{lem:tecbimod}, we have
	$
		T = \Res_{G\times R}^{G\times H} \left(\Ind_K^{G\times H}U\right) \otimes_{\CO R}W
		\,,
	$
	and we shall apply Mackey's formula to  
	$\Res_{G\times R}^{G\times H} \left(\Ind_K^{G\times H}U\right)$.
	The set of appropriate double cosets for Mackey's formula is
	$$ (G\times R)\backslash(G\times H)/K\,.$$

	Since $Q\leq P$, the projection of $K$ onto $H$
	is $\pi_H(K)=P\,.$

\begin{lemma}\label{lem:doublecoset}
	Let $G$ and $H$ be finite groups, let
	$K$ be a subgroup of $G\times H$, and set
	$
		P = \pi_H(K)\,.
	$
	For every subgroup $R\leq H$, the map
	$$
	\de: \left\{
	\begin{aligned}		
		&(G\times R)\backslash(G\times H)/K
			\longrightarrow R\backslash H/P,\\
		&(G\times R)(g,h)K \longmapsto RhP
	\end{aligned}
	\right.
	$$
	is a bijection.
\end{lemma}

\begin{proof}
	We prove successively that $\de$ is	well-defined, surjective, and injective.

	\smallskip
	\noindent
	\emph{Well-definedness.}

	Suppose that
	$(g',h')=(x,r)(g,h)(a,b)\,,$
	where
	$x\in G, r\in R,(a,b)\in K.$
	Taking the second components, we obtain
	$h'=rhb.$
	Since $b\in\pi_H(K)=P$, it follows that
	$Rh'P=RhP.$
	Thus $\de$ is well defined.

\smallskip
\noindent
\emph{Surjectivity.}

	Every double coset in $R\backslash H/P$
	is of the form $RhP$ for some $h\in H$.
	Moreover,
	$$
		\de((G\times R)(1,h)K)=RhP\,.
	$$
	Hence $\de$ is surjective.

\smallskip
\noindent
\emph{Injectivity.}

	Suppose that
	$$
		\de((G\times R)(g_1,h_1)K)
		=
		\de((G\times R)(g_2,h_2)K)\,.
	$$
	Then
	$Rh_1P=Rh_2P\,.$
	Consequently, there exist $r\in R$	and $b\in P$ such that
	$h_2=rh_1b.$
	Since $P=\pi_H(K)$, there exists
	$a\in G$ such that $(a,b)\in K\,.$
	Therefore,
	$$
		(g_2,h_2) = (g_2a^{-1}g_1^{-1},r)(g_1,h_1)(a,b).
	$$
	The first factor belongs to $G\times R$, whereas the last factor belongs to $K$.
	It follows that
	$$
		(G\times R)(g_2,h_2)K
		=
		(G\times R)(g_1,h_1)K.
	$$
	Thus $\de$ is injective.
\end{proof}

\begin {remark}
	We shall apply the preceding lemma to the case where $K = (Q\times Q)\De(P)$.
	The bijection in Lemma C.4 requires only that $K$ be a subgroup and that
	$P=\pi_H(K)$. In the present application, $Q\trianglelefteq P$ ensures
	that $(Q\times Q)\Delta(P)$ is such a subgroup.
\end{remark}
	
	Since $\CCD\subseteq H$ is by assumption a full set of representatives of $P\backslash H/R$, we have
	 $
	 	H=\coprod_{h\in\CCD}PhR\,.
	$
	The elements $h^{-1}$, with $h\in\CCD$, represent the double cosets
	in $R\backslash H/P$, and the elements
	$d_h=(1,h^{-1})\,(h\in\CCD)\,,$
	form a set of representatives of $(G\times R)\backslash(G\times H)/K\,.$

	For each $h\in\CCD$, Mackey's decomposition	formula involves the subgroup
	$$
		L_h := (G\times R)\cap d_hKd_h^{-1}\,.
	$$
	Since $d_h=(1,h^{-1})$, we have
	$$
		d_hKd_h^{-1}
		=
		\left\{
		(q_1u,h^{-1}q_2uh)
		\ \middle|\
		q_1,q_2\in Q,\ u\in P
		\right\}\,.
	$$
	An element of this subgroup belongs to
	$G\times R$ if and only if
	$h^{-1}q_2uh\in R\,,$
	or equivalently,
	$q_2u\in{}^hR\,.$
	Thus
	$$
		L_h=
		\left\{
		(q_1u,h^{-1}q_2uh)
		\ \middle|\
		\begin{array}{l}
		q_1,q_2\in Q,\ u\in P,\\ 
		q_2u\in{}^hR
		\end{array}
		\right\}.
	$$
	Since $q_2u\in P$, the last condition is equivalent to 
	$q_2u\in P\cap{}^hR\,.$
	We therefore obtain
	$$
		L_h=
		\left\{
			(q_1u,h^{-1}q_2uh)
			\ \middle|\
		\begin{array}{l}
			q_1,q_2\in Q,\ u\in P,\\
			q_2u\in P\cap{}^hR
		\end{array}
		\right\}.
	$$

	We now determine the projection $\pi_G(L_h)$ of $L_h$ onto the first factor.

\begin{lemma}\label{lem:Sh}
	We have
	$\pi_G(L_h) = S_h\,.$
%	$$
%		S_h=Q(P\cap{}^hR)\,.
%	$$
\end{lemma}

\begin{proof}
	Let $(x,r)\in L_h$. 
	Then we may write $x=q_1u\,,\,r = h\inv q_2uh$
	for suitable $q_1,q_2\in Q$, $u\in P$, $q_2u \in P\cap\lexp{h}R$.
	Since
	$
		x=q_1q_2^{-1}q_2u\,,
	$
	we obtain
	$
		x\in Q(P\cap{}^hR).
	$
	Hence
	$
		\pi_G(L_h) \subseteq S_h\,.
	$

	Conversely, let
	$
		x \in S_h (=Q(P\cap\lexp h R))
	$
	so we may write $x = qr$ where
	$
		q\in Q\,,\, r\in P\cap{}^hR\,.
	$
	Then
	$
		(qr,h^{-1}rh)\in d_hKd_h^{-1}.
	$
	Moreover, since $r\in{}^hR$, we have $h^{-1}rh\in R$.
	Consequently,
	$
		(qr,h^{-1}rh)\in L_h = (G\times R)\cap d_hKd_h^{-1}\,,
	$
	which shows that $x\in \pi_G(L_h)$.
\end{proof}
	
	Mackey's decomposition formula gives
	$$
		\Res_{G\times R}^{G\times H}\Ind_K^{G\times H} U
		\cong
		\bigoplus_{d\in[(G\times R)\backslash (G\times H)/K]}
		\Ind^{G\times R}_{(G\times R)\cap dKd^{-1}}
		%\left(
		\Res_{(G\times R)\cap dKd^{-1}}^{dKd^{-1}}({}^dU)
		%\right)
		\,,
	$$
	where $[(G\times R)\backslash (G\times H)/K]$ denotes a
	chosen set of double coset representatives.
	Here ${}^dU$ denotes the conjugate module, that is ${}^dU$ is a module for
	the group $dKd^{-1}$, with action defined by
	$
		(dkd^{-1})\cdot u := k u\,,\,(k\in K),(u\in U)\,.
	$

	For each $h\in\mathcal D$, take
	$d_h=(1,h^{-1})$ and define	
	$$
		U_h:=\Res_{L_h}^{d_hKd_h^{-1}}({}^{d_h}U).
	$$
	Thus $U_h$ is an $\CO L_h$-module, and
	Mackey's decomposition formula yields an isomorphism of
	$\CO(G\times R)$-modules :
	$$
		\Res_{G\times R}^{G\times H}
		\Ind_K^{G\times H}U
		\cong
		\bigoplus_{h\in\CCD}
		\Ind_{L_h}^{G\times R}U_h.
	$$

	Recall (see \ref{lem:tecbimod}) that
	$$
		T=
		\left(\Ind_K^{G\times H}U\right)
		\otimes_{\CO H}\Ind_R^H W =
		\left(
		\Res_{G\times R}^{G\times H}
		\Ind_K^{G\times H}U
		\right)
		\otimes_{\CO R}W.
	$$

	Substituting the Mackey decomposition, we obtain
	$$
		T =
		\left(
			\bigoplus_{h\in\CCD}
			\Ind_{L_h}^{G\times R}U_h
		\right)
		\otimes_{\CO R}W
		=
		\bigoplus_{h\in\CCD}
		%\left(
			\Ind_{L_h}^{G\times R}U_h
			\otimes_{\CO R}W
		%\right)
		\,,
	$$
	an isomorphism of left $\CO G$-modules.

\begin{lemma}\label{lem:last}
	Let $G$ and $R$ be finite groups, let
	$L\leq G\times R$ and 
	$S:=\pi_G(L)\,.$
	Let $U$ be an $\CO L$-module and let $W$ be an $\CO R$-module.

	Let us set
	$
		Z := \left(\Ind_L^{S\times R}U\right) \otimes_{\CO R}W\,.
	$
	Then
	$$
		\left(\Ind_L^{G\times R}U\right)\otimes_{\CO R}W
		\cong
		\Ind_S^G Z
		$$
		as left $\CO G$-modules.
\end{lemma}

\begin{proof}
	Since $S=\pi_G(L)$, we have
	$L\subseteq S\times R\subseteq G\times R\,.$

	Set	$V := \Ind_L^{S\times R}U\,,$  and regard $V$ as an
	$(\CO S,\CO R)$-bimodule, with the usual convention.
	Define
	$$
		Z=V\otimes_{\CO R}W.
	$$
	Since the left action of $S$ commutes with the right action of $R$ on $V$,
	the module $Z$ carries a natural left $\CO S$-module structure, and
	there is a natural isomorphism of $(\CO G,\CO R)$-bimodules
	$$
		\Ind_{S\times R}^{G\times R}V
		\cong
		\CO G\otimes_{\CO S}V\,,
		\,\text{ and so }\,
		\Ind_L^{G\times R}U
		\cong
		\CO G\otimes_{\CO S}V.
	$$

	Tensoring over $\CO R$ with $W$, we obtain the following series of
	isomorphisms of left $\CO G$-modules :
	$$
	\begin{aligned}
		&\left(\Ind_L^{G\times R}U\right) \otimes_{\CO R}W
			=
			\left(\CO G\otimes_{\CO S}V\right)
	 		\otimes_{\CO R}W
			=
			\CO G\otimes_{\CO S}
			\left(V\otimes_{\CO R}W\right)\\
		&=
			\CO G\otimes_{\CO S}Z
			=
			\Ind_S^G Z\,.
	\end{aligned}
	$$
	\end{proof}
	
	For each $h\in\mathcal D$, set
	$$
		Z_h=\bigl(\Ind_{L_h}^{S_h\times R} U_h\bigr)\otimes_{\CO R}W.
	$$
	By Lemmas \ref{lem:Sh} and \ref{lem:last},
	$T\cong\bigoplus_{h\in\mathcal D}\Ind_{S_h}^{G}Z_h$.
	The direct-summand splittings for $M$ and $Y$ induce a
	splitting exhibiting $X=M\otimes_{\CO H}Y$ as a direct summand
	of $T$.

\end{proof}

%\section{Principal 2-blocks of $\PSL_2(q)$}
%
%	We shall consider some isotypies between
%	\begin{itemize}
%		\item
%			the principal 2-block of $\PSL_2(q)$ for $q \equiv 3\text{ or }5 \mod 8$,
%		\item
%			and the principal 2-block of $\PSL_2(3)$, normalizer of the Sylow 2-subgroup.
%	\end{itemize}
%	
%	The complex characters of the principal 2-block of $\PSL_2(q)$ are all defined over 
%\begin{itemize}
%	\item
%		$\BQ(\sqrt{q})$ if $q \equiv 5\mod 8$, that is $\dfrac{q-1}{4} \equiv 1 \mod 2$,
%	\item
%		$\BQ(\sqrt{-q})$ if $q \equiv 3 \mod 8$,  that is $\dfrac{q+1}{4} \equiv 1 \mod 2$.
%\end{itemize}
%
%	Hence the corresponding 2-local fields are either $\BQ_2(\sqrt{q})$ or $\BQ_2(\sqrt{-q})$ :
%\begin{itemize}
%	\item	
%		(Case $q \equiv 5\mod 8$) the field $\BQ_2(\sqrt{q})$ is the splitting field of $X^2 + X - \dfrac{q-1}{4}$,
%	\item
%		(Case $q \equiv 3\mod 8$) the field $\BQ_2(\sqrt{-q})$ is the splitting field of $X^2 + X +\dfrac{q+1}{4}$.
%\end{itemize}

%\newpage
%
\bibliography{mbbibli}
\bibliographystyle{alpha}
%\newpage
\printindex
\end{document}